\documentclass[11pt,reqno]{amsart}
\usepackage[T1]{fontenc}
\usepackage{lmodern}
\usepackage{amsmath,amssymb,amsthm,mathtools}
\usepackage{tikz-cd}
\usetikzlibrary{decorations.markings}
\tikzcdset{proarrow/.style={
  /tikz/postaction={decorate},
  /tikz/decoration={markings,mark=at position 0.5 with {
    \draw[-] (0,-2pt) -- (0,2pt);
  }}
}}
\tikzcdset{unary cell/.style={
  column sep=4em,
  row sep={3.6em,between origins}
}}
\tikzcdset{multicell/.style={
  column sep=normal,
  row sep={1.8em,between origins}
}}
\tikzcdset{
  cofork/.style={column sep=5em},
  cofork upper/.style={shift left=0.75ex},
  cofork lower/.style={shift right=0.75ex}
}
\usepackage{hyperref}
\usepackage[margin=1.1in]{geometry}
\makeatletter
\renewcommand{\paragraph}{\@startsection{paragraph}{4}{\z@}%
  {.5\linespacing \@plus .2\linespacing}{-.5em}{\normalfont\bfseries}}
\makeatother
\numberwithin{equation}{section}
\newtheorem{theorem}{Theorem}[section]
\newtheorem{proposition}[theorem]{Proposition}
\newtheorem{lemma}[theorem]{Lemma}
\theoremstyle{definition}
\newtheorem{remark}[theorem]{Remark}
\newtheorem{definition}[theorem]{Definition}
\newtheorem{example}[theorem]{Example}
\newcommand{\E}{\mathcal E}
\renewcommand{\O}{\overline{0}}
\newcommand{\cc}{\mathcal C}
\newcommand{\ce}{\mathcal E}
\newcommand{\cf}{\mathcal F}
\newcommand{\cx}{\mathcal X}
\newcommand{\bbn}{\mathbb{N}}
\newcommand{\Cat}{\mathbf{Cat}}
\newcommand{\Set}{\mathbf{Set}}
\newcommand{\Gph}{\mathbf{Gph}}
\newcommand{\x}{\times}
\newcommand{\Span}{\mathcal{S}\mathrm{pan}}
\newcommand{\VSpan}{\mathbb{S}\mathbf{pan}}
\newcommand{\Prof}{\mathbb{P}\mathbf{rof}}
\newcommand{\Coll}{\operatorname{Coll}}
\newcommand{\Fam}{\mathbf{Fam}}
\newcommand{\Pow}{\mathrm{Pow}}
\newcommand{\GC}{\mathrm{GC}}
\newcommand{\Opc}{\mathrm{Opc}}
\newcommand{\N}{\mathrm N}

\newcommand{\proarrow}{\mathrel{\mathpalette\proarrowaux\relax}}
\newcommand{\proarrowaux}[2]{\ooalign{\hfil$#1\mkern-3mu\mapstochar\mkern3mu$\hfil\cr$#1\to$\cr}}

\renewcommand{\>}{\rangle}
\renewcommand{\phi}{\varphi}

\title{A Giraud--Conduch\'e condition for generalized multicategories}
\author{Soichiro Fujii}
\address{National Institute of Informatics, Tokyo 101-8430, Japan}
\email{\href{mailto:s.fujii.math@gmail.com}{s.fujii.math@gmail.com}}
\author{Stephen Lack}
\address{School of Mathematical and Physical Sciences, Macquarie University, NSW 2109, Australia}
\email{\href{mailto:steve.lack@mq.edu.au}{steve.lack@mq.edu.au}}
\date{\today}
\begin{document}
\begin{abstract}
Burroni's $T$-categories, also called generalized multicategories, provide a common framework for internal categories, multicategories, and virtual double categories. We introduce a Giraud--Conduch\'e (GC) condition for $T$-categories and $T$-functors, generalizing the classical factorization condition characterizing powerful (exponentiable) functors between small categories. Let $T$ be a cartesian monad on a locally cartesian closed category $\mathcal E$. We prove that any $T$-category $X$ satisfying the GC condition is powerful, in the sense that $X\times(-)$ has a right adjoint $[X,-]$ on the category of $T$-categories. The proof constructs $[X,-]$ using $T$-simplicial objects. We also characterize the GC condition by opcartesianness of the binary multicell induced by composition in $X$. If the coproduct $1+1$ of the terminal object $1$ with itself exists in $\mathcal E$, the GC condition is also necessary for powerfulness. Applying these results to slice monads yields a corresponding criterion for powerful $T$-functors, whose pullback functors have right adjoints.
\end{abstract}
\maketitle

\section{Introduction}
The category $\Cat$ of small categories is cartesian closed, but it is not locally cartesian closed; equivalently, not every slice category of $\Cat$ is cartesian closed. A functor $f\colon X\to Y$ is called \emph{powerful} (or \emph{exponentiable}) if the pullback functor $f^*\colon \Cat/Y\to\Cat/X$ has a right adjoint; local cartesian closedness would require this for every $f$. Giraud~\cite[Theorem~4.4]{giraud} and Conduch\'e~\cite[Section~3]{conduche} show that $f$ is powerful if and only if two conditions hold for every morphism $u$ of $X$. First, every factorization of $f(u)$ in $Y$ lifts to a factorization of $u$. Second, any two liftings of the same factorization are related by a zigzag of moves, each transferring a morphism sent to an identity by $f$ between the two factors. Together, these conditions say that a certain category of liftings is (nonempty and) connected; this is known as the Giraud--Conduch\'e (or GC) condition. See Subsection~\ref{subsec:relative-gc} for details.

We extend this characterization to Burroni's $T$-categories~\cite{burroni}, also known as generalized multicategories. Let $\E$ be a category with pullbacks and $T=(T,m,i)$ be a cartesian monad on $\E$, meaning that the functor $T$ preserves pullbacks and the naturality squares of $m$ and $i$ are pullbacks. A $T$-category $X$ has an object of objects $X_0$ and an object of morphisms $X_1$ in $\E$, with target $d_0\colon X_1\to X_0$ but with source $d_1\colon X_1\to TX_0$ in place of the source map $X_1\to X_0$ of an internal category. Taking $T$ to be the identity monad gives internal categories, the monoid monad on sets gives (nonsymmetric) multicategories, and the category monad on directed graphs gives virtual double categories. We write $\Cat_T(\E)$ for the category of $T$-categories and $T$-functors.
Once again, we define a $T$-functor $f\colon X\to Y$ to be {\em powerful} when the pullback functor $f^{*}\colon \Cat_T(\ce)/Y\to \Cat_T(\ce)/X$ has a right adjoint; we write $\Pow(f)$ for this condition.

For a $T$-functor $f\colon X\to Y$, we introduce a coequalizer condition $\GC(f)$ in the slice category $\E/Y_0$, generalizing the connectedness of the classical lifting categories; see Definition~\ref{def:relative-gc}. Thus, when $\E=\Set$ and $T$ is the identity monad, we recover the classical GC condition.

In this paper, we say that a category with pullbacks is {\em semi-locally cartesian closed} if every slice category is cartesian closed. We reserve the term \emph{locally cartesian closed} for the case where the category moreover has a terminal object and so all finite limits. Every locally cartesian closed category is cartesian closed; every slice of a semi-locally cartesian closed category is not just cartesian closed but locally cartesian closed. We formulate some conditions without resort to a terminal object not just for the sake of greater generality, but because some of our arguments require us to move between $\ce$ and a full subcategory $\ce_P$ not containing the terminal object: see for example Proposition~\ref{prop:fibre-reduction} and Remark~\ref{rmk:1neq1}.
Our main result is the following.

\begin{theorem}\label{thm:functors}
Let $\E$ be a semi-locally cartesian closed category and $T$ be a cartesian monad on $\E$. Then every $T$-functor $f\colon X\to Y$ satisfying the GC condition is powerful.
Conversely, if the slice $\E/Y_0$ has the coproduct of its terminal object $1_{Y_0}\colon Y_0\to Y_0$ with itself, then every powerful $T$-functor with codomain $Y$ satisfies the GC condition. In particular, if $\E$ has a terminal object $1$ and the coproduct $1+1$, then a $T$-functor satisfies the GC condition if and only if it is powerful.
\end{theorem}

We deduce Theorem~\ref{thm:functors} from a result about powerfulness of $T$-categories. This is possible because the framework of $T$-categories is ``closed under slicing'' in the following sense. For any cartesian monad $T$ on a category $\E$ with pullbacks and any $T$-category $Y$, there is a cartesian monad $T_Y$ on $\E/Y_0$ and an equivalence
\begin{equation*}
\Cat_T(\E)/Y\simeq\Cat_{T_Y}(\E/Y_0);
\end{equation*}
see \cite[Corollary~6.2.5]{leinster}. Under this equivalence, a $T$-functor $f\colon X\to Y$ is powerful if and only if the corresponding $T_Y$-category is powerful in the sense defined below. 

For a cartesian monad $T$ on a category $\E$ with finite limits, $\Cat_T(\E)$ has finite products (Lemma~\ref{lem:terminal-products}). A $T$-category $X$ is \emph{powerful} if the functor $X\times(-)\colon\Cat_T(\E)\to\Cat_T(\E)$ has a right adjoint $[X,-]$, or equivalently if the unique $T$-functor from $X$ to the terminal $T$-category is powerful; we write $\Pow(X)$ for this condition. We also consider the GC condition $\GC(X)$ for $X$, which is equivalent to the GC condition for the unique $T$-functor to the terminal $T$-category.

This illustrates an important difference between the case of $T$-categories and internal categories. Whereas every internal category in a locally cartesian closed category $\ce$ is powerful, this is not necessarily the case for $T$-categories; indeed since not every functor is powerful, not every $T_Y$-category is powerful when $T$ is the identity monad on $\Set$ and $Y$ is a suitable ordinary category.

The monoid monad on sets gives another example of this failure: even the discrete one-object multicategory is not powerful (Example~\ref{ex:discrete-not-powerful}). Pisani~\cite[Proposition~2.8]{pisani} characterizes the powerful multicategories as those arising from promonoidal categories. For the category monad on directed graphs, Carlson and Thompson~\cite[Theorem~4.14]{carlson-thompson} characterize powerful virtual double categories by the existence of multicell decompositions that are unique up to the equivalence generated by transferring unary multicells between adjacent layers. 

We also define a condition $\Opc(X)$ asserting that a certain multicell induced by composition in $X$ is opcartesian in the virtual double category $\Prof(\E)$ of internal profunctors in $\E$; see Definition~\ref{def:opc} for the precise definition. For multicategories, $\Opc(X)$ is precisely the promonoidality condition in Pisani's characterization; see Proposition~\ref{prop:promonoidal}.

The following theorem identifies the GC condition with the opcartesian composition condition. Either condition implies powerfulness, while the converse holds as soon as the coproduct $1+1$ exists.

\begin{theorem}\label{thm:main}
Let $\E$ be a locally cartesian closed category and $T$ be a cartesian monad on $\E$.
Then, for any $T$-category $X$, we have 
\[
\GC(X)\iff\Opc(X)\implies\Pow(X).
\]
If, in addition, $\E$ has the coproduct $1+1$ of its terminal object $1$ with itself, then all three conditions are equivalent.
\end{theorem}

Applying Theorem~\ref{thm:main} to the slice monad $T_Y$ on $\E/Y_0$ gives Theorem~\ref{thm:functors}. 

Note that virtual double categories play two roles in this paper: they are examples of $T$-categories to which our results apply, and they provide the framework for formulating $\Opc(X)$ in terms of internal profunctors and for proving the implication $\Pow(X)\implies\GC(X)$ when the coproduct $1+1$ exists.\footnote{Parallels to these two roles appear in earlier work on virtual double categories such as \cite{burroni,leinster,cruttwell-shulman}, although those works address different questions from ours.}

We now outline the proof of Theorem~\ref{thm:main}. 
In Subsection~\ref{subsec:gc-opc} we identify the coequalizer defining $\GC(X)$ with the universal property of the multicell defining $\Opc(X)$.
To prove $\GC(X)\implies\Pow(X)$, we construct the right adjoint $[X,-]$ to $X\times(-)$ on $\Cat_T(\E)$ using the theory of $T$-simplicial objects developed in our earlier work~\cite{fujii-lack-nerves}. The classical nerve embeds $\Cat$ into the locally cartesian closed category $s\mathbf{Set}$ of simplicial sets. Analogously, the $3$-truncated nerve embeds $\Cat_T(\E)$ into the locally cartesian closed category of 3-truncated $T$-simplicial objects, and $\GC(X)$ ensures that the exponential of any nerve by the nerve of $X$ is again a nerve. With finite coproducts we prove this by extending maps from horns in degrees two and three. Over a general locally cartesian closed base we apply that construction in a finite-family completion and show that the resulting exponential lives in $\E$.

To prove $\Pow(X)\implies\GC(X)$, we use the existence of $1+1$ to reduce to the case of an extensive base. In this case, we use collages of $T$-profunctors to construct a certain pushout of $T$-categories. Since $X$ is powerful, $X\times(-)$ preserves this pushout, and the universal property of the resulting pushout yields the GC coequalizer for $X$.

\subsection*{Organization.}
In Section~\ref{sec:definitions} we introduce $T$-categories, $T$-functors, and the GC conditions for them, then in Section~\ref{sec:ordinary-exponentials} we construct exponentials using nerves and horns, and prove $\GC(X)\implies\Pow(X)$. In Section~\ref{sec:profunctors} we develop the profunctor framework and prove $\GC(X)\iff\Opc(X)$. In Section~\ref{sec:collages} we construct the collages used in Section~\ref{sec:necessity} to prove $\Pow(X)\implies\GC(X)$ when the coproduct $1+1$ exists, completing the proof of Theorem~\ref{thm:main}. In Section~\ref{sec:consequences} we apply this result in slices to prove Theorem~\ref{thm:functors}. Section~\ref{sec:examples} contains examples and consequences.

\subsection*{Conventions and notation.}
Throughout the paper, for morphisms $f\colon A\to C$ and $g\colon B\to C$ in a category $\E$ with pullbacks, we write $A\times_{f,C,g}B$ for their pullback, sometimes omitting the labels $f$ and $g$ where no confusion seems likely. In the pullback square, we place the first factor $A$ at the lower left and the second factor $B$ at the upper right. Given maps $a\colon W\to A$ and $b\colon W\to B$ with $fa=gb$, we write $\langle a,b\rangle$ for the unique map satisfying $\pi_1\langle a,b\rangle=a$ and $\pi_2\langle a,b\rangle=b$.
\[
\begin{tikzcd}[column sep=1.8em,row sep=1.2em]
W \arrow[rdd,bend right=22,"a"'] \arrow[rrd,bend left=22,"b"] \arrow[rd,dashed,"{\langle a,b\rangle}"{pos=0.65,inner sep=1pt}] &  & \\
 & A\times_{f,C,g}B \arrow[d,"\pi_1"'] \arrow[r,"\pi_2"] \arrow[rd,phantom,"\lrcorner"{description},very near start] & B \arrow[d,"g"] \\
 & A \arrow[r,"f"] & C
\end{tikzcd}
\]

For a morphism $f\colon A\to B$ in a category $\E$ with pullbacks, we write $f^*\colon\E/B\to\E/A$ for pullback and $\Sigma_f\colon\E/A\to\E/B$ for its left adjoint, which sends $a\colon Z\to A$ to $fa\colon Z\to B$. If $f^*$ has a right adjoint, we denote it by $\Pi_f\colon\E/A\to\E/B$ and call it the dependent product along $f$. Thus
\[
\Sigma_f\dashv f^*\dashv\Pi_f,
\]
where the first adjunction requires only pullbacks and the second exists whenever $\E$ is semi-locally cartesian closed, in particular when it is locally cartesian closed.

For a natural transformation $\alpha\colon F\Rightarrow G$ and an object $A$ in the domain of $F$ and $G$, we write $\alpha A\colon FA\to GA$ for its component at $A$. For example, the components of the unit $i$ and multiplication $m$ of a monad $T$ at the terminal object $1$ are $i1\colon 1\to T1$ and $m1\colon T^21\to T1$. We retain subscripts for simplicial degrees, as in $X_n$ and $f_n$.

For composable morphisms $f\colon A\to B$ and $g\colon B\to C$ in a category, we write $gf$, inserting a dot as in $g.f$ when it helps distinguish the two factors. We use $\circ$ for substitution of multicells in a virtual double category.

For morphisms $f\colon A\to C$ and $g\colon B\to C$, we write $(f~g)\colon A+B\to C$ for the unique morphism whose restrictions to $A$ and $B$ are $f$ and $g$, respectively. 

We generally use blackboard bold for names of virtual double categories, and cursive fonts for categories and bicategories.

\subsection*{History of the paper and AI use.}
We began this work during the Australian winter of 2024, near the end of Soichiro Fujii's two-year visit to Stephen Lack at Macquarie University as a JSPS Overseas Research Fellow. In our previous work~\cite[Proposition~5.5]{fujii-lack-families}, we used the fact that every discrete opfibration of virtual double categories is powerful. This led us to ask more generally which $T$-functors are powerful. Already in 2024 we knew that, under assumptions on the category $\ce$ and monad $T$ which included the virtual double category case, the GC condition implied powerfulness, although at that stage we did not know whether the converse held. This was what we had in mind when in that July 2025 preprint we announced that we would describe a wider class of powerful virtual double functors in the more general setting of $T$-categories, and we cited the present paper as ``in preparation''~\cite[end of Section~5 and reference FL25a]{fujii-lack-families}. Our approach involved embedding the category of $T$-categories into the category of $T$-simplicial objects~\cite[Theorem~3.7]{fujii-lack-nerves}.
Around the same time, and independently of our work, Arkor~\cite[Section~8.1]{arkor-exponentiable-vdc} and Carlson and Thompson~\cite[Theorem~4.14]{carlson-thompson} used methods different from ours to study the related question of which virtual double categories are powerful.

We have given several talks on this work. At the Australian Category Seminar in July 2024 and the Kyoto Category Theory Meeting in February 2025, Fujii presented a nerve-based proof that an ordinary functor satisfies the GC condition if and only if it is powerful. In August 2025, Lack spoke at the Australian Category Seminar about the GC condition for $T$-categories implying powerfulness. In May 2026, Fujii discussed the application to powerful $T$-functors at the Online ALT Seminar in Coimbra. In July 2026, Lack presented our work at the International Category Theory Conference. At that stage our proof of the equivalence for $T$-functors assumed, in particular, that the base category $\mathcal E$ was extensive in addition to being locally cartesian closed and that the underlying functor of $T$ was a parametric right adjoint. Up to that point, we had carried out the work without using AI.

Beginning in August 2026, we used several generative AI models (including GPT-6 Astra and GPT-6.2 Astra) to help develop the mathematical arguments that allowed us to weaken these hypotheses. We also used these tools to generate a draft of the manuscript, which we then substantially revised ourselves. We take full responsibility for the mathematical content of the paper and for its final wording.

\subsection*{Acknowledgments.}
Soichiro Fujii is supported by JST ASPIRE Grant No.~\mbox{JPMJAP2301}.\par

\section{\texorpdfstring{$T$}{T}-categories and the Giraud--Conduch\'e condition}\label{sec:definitions}
Throughout this section, $\E$ is a category with pullbacks and $T=(T,m,i)$ is a cartesian monad on $\E$. We recall $T$-categories and their limits, then formulate the GC condition as a coequalizer condition. The existence of a terminal object $1$ in $\E$ and local cartesian closedness of $\E$ are assumed only where stated.

\subsection{\texorpdfstring{$T$}{T}-categories and \texorpdfstring{$T$}{T}-functors}\label{subsec:tcat}\label{subsec:products}

A \emph{$T$-span} from an object $A$ to an object $B$ of $\E$ is a diagram in $\E$ of the form
\[
\begin{tikzcd}[column sep=normal]
TA & M \arrow[l,"s_M"'] \arrow[r,"t_M"] & B.
\end{tikzcd}
\]
We denote this $T$-span by $M\colon A\proarrow B$, and call $s_M$ and $t_M$ the \emph{source} and \emph{target} maps of the $T$-span $M$, respectively. To describe composition of $T$-spans, let $C$ be another object of $\E$ and $N\colon B\proarrow C$ be a $T$-span. The composite $T$-span $M\odot_T N\colon A\proarrow C$ is defined using the pullback indicated in the following diagram; the paths from $M\odot_T N$ to $TA$ and $C$ are its source and target maps, respectively.
\begin{equation}\label{eq:tspan-composition}
\begin{tikzcd}[column sep={1.0cm,between origins},row sep={1.0cm,between origins}]
& & & M\odot_T N \arrow[dl] \arrow[dr]
\arrow[dd,phantom,"\lrcorner"{description,rotate=-45},very near start] & & \\
& & TM \arrow[dl,"Ts_M"'] \arrow[dr,"Tt_M"'] & &
N \arrow[dl,"s_N"] \arrow[dr,"t_N"] & \\
& T^2A \arrow[dl,"mA"'] & & TB & & C \\
TA & & & & &
\end{tikzcd}
\end{equation} The identity $T$-span at $A$ is $I_A=(TA\xleftarrow{iA}A\xrightarrow{1_A}A)$. For $T$-spans $M,M'\colon A\proarrow B$, a map $M\to M'$ is a morphism $\alpha\colon M\to M'$ in $\E$ such that $s_{M'}\alpha=s_M$ and $t_{M'}\alpha=t_M$. Since $T$ is cartesian, the canonical associativity and unit comparison maps for this composition are invertible. Thus the objects of $\E$, $T$-spans, and maps of $T$-spans form a bicategory, denoted by $\Span_T(\E)$; see \cite[Propositions~II.2.13--II.2.14]{burroni} and \cite[Definition~4.2.1]{leinster}. Throughout the paper, $\odot_T$ denotes composition of $T$-spans, while $\odot$ denotes composition of ordinary spans in $\E$.

An internal category in $\E$ is a monad in the bicategory $\Span(\E)$ of ordinary spans in $\E$~\cite[Section~5.4.3]{benabou}. Replacing ordinary spans by $T$-spans gives the following generalization.

\begin{definition}\label{def:tcat}
Let $\E$ be a category with pullbacks and $T=(T,m,i)$ be a cartesian monad on $\E$.
A \emph{$T$-category} $X$ is a monad in the bicategory $\Span_T(\E)$ of $T$-spans \cite[Definition~4.2.2]{leinster}. It consists of an object $X_0$ of $\E$, a $T$-span $X_1\colon X_0\proarrow X_0$, and maps of $T$-spans
\begin{equation}\label{eq:tcat-unit-composition}
s_0\colon I_{X_0}\to X_1,\qquad
d_1\colon X_1\odot_T X_1\to X_1
\end{equation}
giving identities and composition and satisfying the identity and associativity laws of a monad.
\end{definition}

When $T$ is the identity monad, $\Span_T(\E)=\Span(\E)$, so this definition recovers internal categories in $\E$. We now unpack Definition~\ref{def:tcat} by describing the structure maps and axioms of a $T$-category explicitly in $\E$. We use simplicial notation, anticipating the $T$-simplicial nerve introduced in \cite{fujii-lack-nerves} and recalled in Subsection~\ref{subsec:nerves}. Let $X$ be a $T$-category and write its underlying $T$-span as
\[
\begin{tikzcd}[column sep=normal]
TX_0 & X_1 \arrow[l,"d_1"'] \arrow[r,"d_0"] & X_0.
\end{tikzcd}
\]
We call $X_0$ the \emph{object of objects} and the apex $X_1$ the \emph{object of morphisms}, following \cite[Section~I.1]{burroni}. Here $d_0\colon X_1\to X_0$ is the target map and $d_1\colon X_1\to TX_0$ is the source map. We use $X_1$ for both the $T$-span and its apex, and use the same notation for a map of $T$-spans and its underlying morphism in $\E$. Thus identities are given by $s_0\colon X_0\to X_1$.

To describe composition, denote the apex of $X_1\odot_T X_1$ by $X_2$. It is defined by the pullback
\begingroup
\postdisplaypenalty=10000
\begin{equation}\label{eq:tcat-composition-pullback}
\begin{tikzcd}[column sep=normal,row sep=normal]
X_2 \arrow[d,"d_2"'] \arrow[r,"d_0"] \arrow[rd,phantom,"\lrcorner"{description},very near start] & X_1 \arrow[d,"d_1"] \\
TX_1 \arrow[r,"Td_0"] & TX_0
\end{tikzcd}
\end{equation}
\endgroup
in $\E$. Composition is therefore given by $d_1\colon X_2\to X_1$; its type distinguishes it from the source map $d_1\colon X_1\to TX_0$. The requirement that the morphisms in \eqref{eq:tcat-unit-composition} are maps of $T$-spans is expressed by the commutative diagrams
\begin{equation}\label{eq:cat-endpoints}
\begin{gathered}
\begin{tikzcd}[column sep=normal,row sep=normal]
& X_0 \arrow[d,"s_0"] \arrow[dl,"iX_0"'] \arrow[dr,"1_{X_0}"] &\\
TX_0 & X_1 \arrow[l,"d_1"'] \arrow[r,"d_0"] & X_0
\end{tikzcd}
\qquad
\begin{tikzcd}[column sep=normal,row sep=normal]
T^2X_0 \arrow[d,"mX_0"'] & TX_1 \arrow[l,"Td_1"'] &
X_2 \arrow[l,"d_2"'] \arrow[r,"d_0"] \arrow[d,"d_1"] & X_1 \arrow[d,"d_0"]\\
TX_0 & & X_1 \arrow[ll,"d_1"'] \arrow[r,"d_0"] & X_0.
\end{tikzcd}
\end{gathered}
\end{equation}
To express the identity laws, we define the degree-one degeneracies $s_0,s_1\colon X_1\to X_2$ as the morphisms uniquely determined by the following diagrams and the pullback \eqref{eq:tcat-composition-pullback}:
\begin{equation}\label{eq:degree-one-degeneracies}
\begin{tikzcd}[column sep=normal,row sep=normal]
TX_0 \arrow[d,"Ts_0"'] & X_1 \arrow[l,"d_1"'] \arrow[d,"s_0"] \arrow[dr,"1_{X_1}"] &\\
TX_1 & X_2 \arrow[l,"d_2"'] \arrow[r,"d_0"] & X_1
\end{tikzcd}
\qquad
\begin{tikzcd}[column sep=normal,row sep=normal]
& X_1 \arrow[r,"d_0"] \arrow[d,"s_1"] \arrow[dl,"iX_1"'] & X_0 \arrow[d,"s_0"]\\
TX_1 & X_2 \arrow[l,"d_2"'] \arrow[r,"d_0"] & X_1.
\end{tikzcd}
\end{equation}
The identity laws are expressed by the commutativity of the following diagram:
\begin{equation*}
\begin{tikzcd}[column sep=normal,row sep=normal]
X_1 \arrow[r,"s_0"] \arrow[d,"s_1"'] \arrow[dr,"1_{X_1}"{description}] & X_2 \arrow[d,"d_1"]\\
X_2 \arrow[r,"d_1"] & X_1.
\end{tikzcd}
\end{equation*}
Associativity compares the two ways of composing three layers. Their common domain is the apex $X_3$ of $X_1\odot_T X_1\odot_T X_1$, where $X_1\colon X_0\proarrow X_0$ is the underlying $T$-span of $X$. We use the following pullback to define $X_3$ and its projections $d_3\colon X_3\to TX_2$ and $d_0\colon X_3\to X_2$:
\begin{equation}\label{eq:tcat-triple-pullback}
\begin{tikzcd}[column sep=normal,row sep=normal]
X_3 \arrow[d,"d_3"'] \arrow[r,"d_0"] \arrow[rd,phantom,"\lrcorner"{description},very near start] & X_2 \arrow[d,"d_2"] \\
TX_2 \arrow[r,"Td_0"] & TX_1.
\end{tikzcd}
\end{equation}
The two partial compositions $d_1,d_2\colon X_3\to X_2$ are uniquely determined by the commutative diagrams
\begin{equation}\label{eq:partial-compositions}
\begin{gathered}
\begin{tikzcd}[column sep=normal,row sep=normal]
TX_2 \arrow[d,"Td_1"'] & X_3 \arrow[l,"d_3"'] \arrow[r,"d_0"] \arrow[d,"d_1"] & X_2 \arrow[d,"d_0"]\\
TX_1 & X_2 \arrow[l,"d_2"'] \arrow[r,"d_0"] & X_1
\end{tikzcd}
\quad
\begin{tikzcd}[column sep=normal,row sep=normal]
T^2X_1 \arrow[d,"mX_1"'] & TX_2 \arrow[l,"Td_2"'] &
X_3 \arrow[l,"d_3"'] \arrow[r,"d_0"] \arrow[d,"d_2"] & X_2 \arrow[d,"d_1"]\\
TX_1 & & X_2 \arrow[ll,"d_2"'] \arrow[r,"d_0"] & X_1.
\end{tikzcd}
\end{gathered}
\end{equation}
The commutativity of \eqref{eq:cat-endpoints} and naturality of $m$ ensure that these morphisms are well defined. The associativity law is expressed by the commutativity of
\[
\begin{tikzcd}[column sep=normal,row sep=normal]
X_3 \arrow[r,"d_1"] \arrow[d,"d_2"'] & X_2 \arrow[d,"d_1"]\\
X_2 \arrow[r,"d_1"] & X_1.
\end{tikzcd}
\]

This completes the explicit description of a $T$-category. The following easy result will be useful later on.

\begin{proposition}\label{prop:otherSegal}
  For a $T$-category $X$, the following squares are pullbacks.
  \[
    \begin{tikzcd}
      X_3 \rar["d_2"] \dar["d_0" '] & X_2 \dar["d_0"] \\
      X_2 \rar["d_1"] & X_1
    \end{tikzcd} \quad
    \begin{tikzcd}
      X_3 \rar["d_1"] \dar["d_3" '] & X_2 \dar["d_2"] \\
      TX_2 \rar["Td_1"] & TX_1
    \end{tikzcd}
    \]
\end{proposition}

\begin{proof}
  We prove the first; the second is similar. In the following diagrams 
\[
  \begin{tikzcd}
    X_3 \rar["d_2"] \dar["d_0"''] & X_2 \rar["d_2"] \dar["d_0"] & TX_1 \dar["Td_0"] \\
    X_2 \rar["d_1"] & X_1 \rar["d_1"] & TX_0
  \end{tikzcd}\quad
  \begin{tikzcd}
    X_3 \rar["d_3"] \dar["d_0" '] & TX_2 \rar["Td_2"] \dar["Td_0"] & T^2X_1 \rar["mX_1"] \dar["T^2d_0"] & TX_1 \dar["Td_0"] \\
    X_2 \rar["d_2"] & TX_1 \rar["Td_1"] & T^2X_0 \rar["mX_0"] & TX_0
  \end{tikzcd}
\]
the two outer rectangles coincide by~\eqref{eq:cat-endpoints} and~\eqref{eq:partial-compositions}. Since every square except the leftmost one is a pullback, so too is the leftmost one.
\end{proof}

We now describe the morphisms between $T$-categories.
\begin{definition}\label{def:tfunctor}
Let $\E$ be a category with pullbacks, $T$ be a cartesian monad on $\E$, and $X,Y$ be $T$-categories. A \emph{$T$-functor} $f\colon X\to Y$ is determined by a pair of morphisms $f_0\colon X_0\to Y_0$, $f_1\colon X_1\to Y_1$ in $\E$ preserving sources and targets, so that the following diagram commutes:
\[
\begin{tikzcd}[column sep=normal,row sep=normal]
TX_0 \arrow[d,"Tf_0"'] & X_1 \arrow[l,"d_1"'] \arrow[r,"d_0"] \arrow[d,"f_1"] & X_0 \arrow[d,"f_0"]\\
TY_0 & Y_1 \arrow[l,"d_1"'] \arrow[r,"d_0"] & Y_0.
\end{tikzcd}
\]
By the universal property of the pullbacks~\eqref{eq:tcat-composition-pullback} for $X$ and $Y$, there is a unique morphism $f_2\colon X_2\to Y_2$ for which the left-hand diagram in~\eqref{eq:tfunctor-induced-f2} commutes.
The pair $(f_0,f_1)$ must also preserve identities and composition, in the sense that the right-hand diagram in~\eqref{eq:tfunctor-induced-f2} commutes.
\begin{equation}\label{eq:tfunctor-induced-f2}
\begin{tikzcd}[column sep=normal,row sep=normal]
TX_1 \arrow[d,"Tf_1"'] & X_2 \arrow[l,"d_2"'] \arrow[r,"d_0"] \arrow[d,"f_2"] & X_1 \arrow[d,"f_1"]\\
TY_1 & Y_2 \arrow[l,"d_2"'] \arrow[r,"d_0"] & Y_1
\end{tikzcd}\qquad
\begin{tikzcd}[column sep=normal,row sep=normal]
X_0 \arrow[r,"s_0"] \arrow[d,"f_0"'] & X_1 \arrow[d,"f_1"] & X_2 \arrow[l,"d_1"'] \arrow[d,"f_2"]\\
Y_0 \arrow[r,"s_0"] & Y_1 & Y_2 \arrow[l,"d_1"']
\end{tikzcd}
\end{equation}
For later use, note that the pullback~\eqref{eq:tcat-triple-pullback} also induces a morphism $f_3\colon X_3\to Y_3$, uniquely characterized by the commutativity of the following diagram:
\begin{equation}\label{eq:tfunctor-induced-f3}
\begin{tikzcd}[column sep=normal,row sep=normal]
TX_2 \arrow[d,"Tf_2"'] & X_3 \arrow[l,"d_3"'] \arrow[r,"d_0"] \arrow[d,"f_3"] & X_2 \arrow[d,"f_2"]\\
TY_2 & Y_3 \arrow[l,"d_3"'] \arrow[r,"d_0"] & Y_2.
\end{tikzcd}
\end{equation}
\end{definition}
We write $\Cat_T(\ce)$ for the category of $T$-categories and $T$-functors.

We next record the pullbacks in $\Cat_T(\E)$ needed to define powerful $T$-functors.
\begin{lemma}\label{lem:tcat-pullbacks}
Let $\E$ be a category with pullbacks and $T$ be a cartesian monad on $\E$. Then $\Cat_T(\E)$ has pullbacks. If the square on the left is a pullback in $\Cat_T(\E)$, then the square on the right is a pullback in $\E$ for each $0\leq n\leq 3$.
\[
\begin{tikzcd}[column sep=normal,row sep=normal]
P \arrow[d,"p"'] \arrow[r,"q"] & Y \arrow[d,"g"] \\
X \arrow[r,"f"] & Z
\end{tikzcd}
\qquad
\begin{tikzcd}[column sep=normal,row sep=normal]
P_n \arrow[d,"p_n"'] \arrow[r,"q_n"] & Y_n \arrow[d,"g_n"] \\
X_n \arrow[r,"f_n"] & Z_n
\end{tikzcd}
\]
\end{lemma}
\begin{proof}
The construction in the proof of \cite[Corollary~4.11(2)]{tholen-yeganeh} gives pullbacks in $\Cat_T(\E)$ and computes them in $\E$ in degrees zero and one. Since $T$ preserves pullbacks, the cospan defining $P_2$ in \eqref{eq:tcat-composition-pullback} is the pointwise pullback of the corresponding cospans for $X$ and $Y$ over that for $Z$. Taking its limit gives $P_2\cong X_2\times_{Z_2}Y_2$, since pullbacks commute with pullbacks. Applying the same argument to \eqref{eq:tcat-triple-pullback}, now using degrees one and two, gives $P_3\cong X_3\times_{Z_3}Y_3$.
\end{proof}

\begin{definition}
Let $\E$ be a category with pullbacks and $T$ be a cartesian monad on $\E$. We say that a $T$-functor $f\colon X\to Y$ is \emph{powerful} if the pullback functor $f^{*}\colon \Cat_T(\E)/Y\to\Cat_T(\E)/X$ has a right adjoint. We denote this condition by $\Pow(f)$. 
\end{definition}

For the rest of this subsection, assume in addition that $\E$ has a terminal object $1$, and so has all finite limits. Since $\Cat_T(\E)$ already has pullbacks, constructing its terminal object will give finite limits there as well. Every $T$-algebra $a\colon TA\to A$ determines a $T$-category with object of objects $A$, object of morphisms $TA$, source $1_{TA}$, and target $a$~\cite[Proposition~I.2.3]{burroni}. Applying this construction to the terminal $T$-algebra $(1,{!}_{T1})$ gives the following terminal $T$-category.
\begin{lemma}\label{lem:terminal-category}\label{lem:terminal-products}
Let $\E$ be a category with finite limits and $T$ be a cartesian monad on $\E$. The terminal $T$-category $\mathbf1_T$ has object of objects $1$, object of morphisms $T1$, source $1_{T1}$, target ${!}_{T1}$, identity $i1$, and composition $m1$~\cite[Corollary~4.11(1)]{tholen-yeganeh}. The defining pullbacks \eqref{eq:tcat-composition-pullback} and~\eqref{eq:tcat-triple-pullback} identify $(\mathbf1_T)_2$ with $T^21$ and $(\mathbf1_T)_3$ with $T^31$. For any $T$-category $X$, let $\mathrm{ar}^X\colon X\to\mathbf1_T$ be the unique $T$-functor. Explicitly, we have
\[
\mathrm{ar}_0^X={!}_{X_0},\quad
\mathrm{ar}_1^X=(T\mathrm{ar}_0^X)d_1,\quad
\mathrm{ar}_2^X=(T\mathrm{ar}_1^X)d_2,\quad
\mathrm{ar}_3^X=(T\mathrm{ar}_2^X)d_3.
\]
For $T$-categories $X,Y$ and each $0\leq n\leq 3$, the degree-$n$ object of the product $X\times Y$ is given by the following pullback in $\E$
\[
\begin{tikzcd}[column sep=normal,row sep=normal]
(X\times Y)_n \arrow[d] \arrow[r] \arrow[rd,phantom,"\lrcorner"{description},very near start] & Y_n\arrow[d,"\mathrm{ar}_n^Y"] \\
X_n\arrow[r,"\mathrm{ar}_n^X"] & T^n1.
\end{tikzcd}
\]
\end{lemma}
The description of binary products follows from Lemma~\ref{lem:tcat-pullbacks}, since binary products are pullbacks over the terminal $T$-category $\mathbf1_T$.
Note that the terminal object and binary products in $\Cat_T(\E)$ are computed componentwise in $\E$ at the level of objects of objects, but not in general at the level of objects of morphisms.

We call $\mathrm{ar}^X$ the \emph{arity map} for $X$, omitting the superscript when unambiguous. For the monoid monad on $\mathbf{Set}$, a $T$-category $X$ is a multicategory, and we call its morphisms \emph{multimorphisms}. In this case, $T1=\mathbb N$ and $\mathrm{ar}^X_1$ sends each multimorphism to its arity (the number of its inputs).

These products allow us to define powerful $T$-categories.
\begin{definition}
Let $\E$ be a category with finite limits and $T$ be a cartesian monad on $\E$. We say that a $T$-category $X$ is \emph{powerful} if $X\times(-)\colon \Cat_T(\E)\to\Cat_T(\E)$ has a right adjoint. We denote this condition by $\Pow(X)$. When this right adjoint exists, we denote it by $[X,-]$ and write $[X,Y]$ for its value at a $T$-category $Y$.
\end{definition}

Of course, a $T$-category $X$ is powerful if and only if the unique $T$-functor $\mathrm{ar}^X\colon X\to\mathbf1_T$ to the terminal $T$-category is powerful (see Lemma~\ref{lem:powerful-slice}).

\subsection{The Giraud--Conduch\'e condition for \texorpdfstring{$T$}{T}-functors}\label{subsec:relative-gc}
We first recall the classical Giraud--Conduch\'e condition for functors, then express it as a coequalizer condition. Let $f\colon X\to Y$ be a functor between small categories. Fix a morphism $u\colon a\to b$ in $X$ and morphisms $f(a)\xrightarrow{v_1}y\xrightarrow{v_2}f(b)$ in $Y$ such that $f(u)=v_2v_1$. We define the category $\mathbf{Lift}_f(u;v_1,v_2)$ of \emph{liftings of the factorization $(v_1,v_2)$ of $f(u)$} as follows.
An object of $\mathbf{Lift}_f(u;v_1,v_2)$ is a triple $(c,u_1,u_2)$, where $c$ is an object of $X$ and $u_1\colon a\to c$ and $u_2\colon c\to b$ are morphisms of $X$ such that $u=u_2u_1$, $f(c)=y$, and $f(u_i)=v_i$ for $i=1,2$.
A morphism in $\mathbf{Lift}_f(u;v_1,v_2)$ from $(c,u_1,u_2)$ to $(c',u'_1,u'_2)$ is a morphism $h\colon c\to c'$ in $X$ with $f(h)=1_y$ making the following diagram commute:
\[
\begin{tikzcd}[column sep=normal,row sep=0.4em]
&c\arrow[dd,"h"]\arrow[dr,"u_2"]&\\
a\arrow[ur,"u_1"]\arrow[dr,"u'_1"']&&b.\\
&c'\arrow[ur,"u'_2"']&
\end{tikzcd}
\]

The Giraud--Conduch\'e condition requires this category to be (nonempty and) connected for every choice of $u,v_1,v_2$ as above; see \cite[Theorem~4.4]{giraud} and \cite[Section~3]{conduche}. To express this condition by a coequalizer, let $K_f$ be the set of triples $(u;v_1,v_2)\in X_1\times Y_1\times Y_1$ such that $v_1,v_2$ are composable in $Y$ and $f(u)=v_2v_1$. Define $q_f\colon X_2\to K_f$ by
\[
q_f(u_1,u_2)=(u_2u_1;f(u_1),f(u_2))
\]
for every composable pair $a\xrightarrow{u_1}c\xrightarrow{u_2}b$ in $X$. The fibre of $q_f$ over $(u;v_1,v_2)$ is the object set of $\mathbf{Lift}_f(u;v_1,v_2)$. To describe the morphisms of all these lifting categories, let $L_f$ be the set of composable triples $(u_1,h,u'_2)$ in $X$ of the form $a\xrightarrow{u_1}c\xrightarrow{h}c'\xrightarrow{u'_2}b$ for which $f(h)$ is an identity. Such a triple represents the morphism $h$ in $\mathbf{Lift}_f(u'_2hu_1;f(u_1),f(u'_2))$. The source and target maps $s_f,t_f\colon L_f\to X_2$ are given by
\[
s_f(u_1,h,u'_2)=(u_1,u'_2h),\qquad
t_f(u_1,h,u'_2)=(hu_1,u'_2).
\]
Identifying the source and target of each such morphism gives one equivalence class in $X_2$ for each connected component of each lifting category. Thus $f$ satisfies the classical Giraud--Conduch\'e condition if and only if the diagram
\[
\begin{tikzcd}[cofork]
L_f\arrow[r,cofork upper,"t_f"]\arrow[r,cofork lower,"s_f"']&X_2\arrow[r,"q_f"]&K_f
\end{tikzcd}
\]
is a coequalizer in $\mathbf{Set}$.

We now construct the same diagram for a $T$-functor. Let $\E$ be a category with pullbacks, $T$ be a cartesian monad on $\E$, and $f\colon X\to Y$ be a $T$-functor. Using the induced morphisms $f_2\colon X_2\to Y_2$ and $f_3\colon X_3\to Y_3$ from Definition~\ref{def:tfunctor}, define
\[
\begin{tikzcd}[column sep=normal,row sep=normal]
X_1\x_{f_1,Y_1,d_1}Y_2\arrow[d,"\pi_1"']\arrow[r]\arrow[rd,phantom,"\lrcorner"{description},very near start] & Y_2\arrow[d,"d_1"] & X_3\x_{f_3,Y_3,s_1}Y_2\arrow[d,"\pi_1"']\arrow[r]\arrow[rd,phantom,"\lrcorner"{description},very near start] & Y_2\arrow[d,"s_1"] \\
X_1\arrow[r,"f_1"] & Y_1 & X_3\arrow[r,"f_3"] & Y_3
\end{tikzcd}
\]
by pullbacks, where the middle identity insertion $s_1\colon Y_2\to Y_3$ is characterized by
\[
\begin{tikzcd}[column sep=normal,row sep=normal]
TY_1\arrow[d,"Ts_1"']&Y_2\arrow[l,"d_2"']\arrow[d,"s_1"]\arrow[r,"d_0"]&Y_1\arrow[d,"s_0"]\\
TY_2&Y_3\arrow[l,"d_3"']\arrow[r,"d_0"]&Y_2,
\end{tikzcd}
\]
using the degree-one degeneracies $s_0,s_1\colon Y_1\to Y_2$ of $Y$ defined by \eqref{eq:degree-one-degeneracies}. The partial compositions $d_1,d_2\colon X_3\to X_2$ and the composition $d_1\colon X_2\to X_1$ give the following cofork in $\ce$:
\begin{equation}\label{eq:relative-fork}
\begin{tikzcd}[cofork]
X_3\x_{f_3,Y_3,s_1}Y_2\arrow[r,cofork upper,"d_1\pi_1"]\arrow[r,cofork lower,"d_2\pi_1"']&X_2\arrow[r,"{\<d_1,f_2\>}"]& X_1\x_{f_1,Y_1,d_1}Y_2.
\end{tikzcd}
\end{equation}
The cofork equation follows from associativity in $X$ and the equalities $f_2d_j\pi_1=d_js_1\pi_2=\pi_2$ for $j=1,2$, using preservation of composition by $f$ and the identity laws in $Y$.
We formulate the GC condition for the $T$-functor $f\colon X\to Y$ by lifting the diagram \eqref{eq:relative-fork} to the slice category $\E/Y_0$. This formulation identifies $\GC(f)$ with the GC condition for the corresponding $T_Y$-category, as shown in Subsection~\ref{subsec:gc-transport}. Observe that $f_0d_0\pi_1\<d_1,f_2\>=f_0d_0d_1\colon X_2\to Y_0$. There is then a cofork
\begin{equation}\label{eq:relative-fork-slice}
\begin{tikzcd}[cofork, column sep=large]
(X_3\x_{f_3,Y_3,s_1}Y_2,f_0d_0d_1d_1\pi_1)\arrow[r,cofork upper,"d_1\pi_1"]\arrow[r,cofork lower,"d_2\pi_1"']&(X_2,f_0d_0d_1)\arrow[r,"{\<d_1,f_2\>}"]&(X_1\x_{f_1,Y_1,d_1}Y_2,f_0d_0\pi_1)
\end{tikzcd}
\end{equation}
in $\ce/Y_0$. Both coforks \eqref{eq:relative-fork} and \eqref{eq:relative-fork-slice} are reflexive via the map $\<s_1,f_2\>\colon X_2\to X_3\x_{f_3,Y_3,s_1}Y_2$. 

\begin{definition}\label{def:relative-gc}
Let $\E$ be a category with pullbacks and $T$ be a cartesian monad on $\E$. We say that a $T$-functor $f\colon X\to Y$ satisfies the \emph{Giraud--Conduch\'e (GC) condition} if \eqref{eq:relative-fork-slice} is a coequalizer in $\E/Y_0$. We denote this condition by $\GC(f)$.
\end{definition}

\begin{proposition}\label{prop:relative-gc-base}
Let $\E$ be a category with pullbacks, $T$ be a cartesian monad on $\E$, and $f\colon X\to Y$ be a $T$-functor. If \eqref{eq:relative-fork} is a coequalizer in $\E$, then $f$ satisfies the GC condition. The converse holds if the parallel pair in \eqref{eq:relative-fork} has a coequalizer in $\E$ or if $Y_0\times Z$ exists for every object $Z$ of $\E$.
\end{proposition}
\begin{proof}
The forgetful functor $U\colon\E/Y_0\to\E$ creates coequalizers that exist in $\E$, so the two coequalizer conditions agree whenever the underlying pair has a coequalizer. If all products with $Y_0$ exist, then $U$ has right adjoint $Z\mapsto(\pi_1\colon Y_0\times Z\to Y_0)$ and hence preserves coequalizers.
\end{proof}

In particular, for $\E=\mathbf{Set}$ and $T$ the identity monad, this recovers the classical Giraud--Conduch\'e condition.

\subsection{The Giraud--Conduch\'e condition for \texorpdfstring{$T$}{T}-categories}
Let $\E$ be a category with pullbacks, $T$ be a cartesian monad on $\E$, and $X$ be a $T$-category. Write $a_1=d_1\colon X_1\to TX_0$ and $a_{n+1}=(Ta_n)d_{n+1}\colon X_{n+1}\to T^{n+1}X_0$ for $n=1,2$. Consider the diagram
\begin{equation}\label{eq:gc-without-terminal}
\begin{tikzcd}[cofork]
X_3\x_{a_3,T^3X_0,TiTX_0}T^2X_0
  \arrow[r,cofork upper,"d_1\pi_1"] \arrow[r,cofork lower,"d_2\pi_1"'] &
X_2 \arrow[r,"{\langle d_1,a_2\rangle}"] & X_1\x_{a_1,TX_0,mX_0}T^2X_0 .
\end{tikzcd}
\end{equation}
This is a reflexive cofork in $\E$. The source law~\eqref{eq:cat-endpoints} defines $\langle d_1,a_2\rangle$, and the first components agree by associativity. For the second components, substituting $a_3\pi_1=(TiTX_0)\pi_2$ in~\eqref{eq:partial-compositions} gives $a_2d_1\pi_1=a_2d_2\pi_1=\pi_2$ by the unit laws. As in~\eqref{eq:relative-fork}, inserting identities in the middle gives the common section $\langle s_1,a_2\rangle$.

\begin{definition}\label{def:gc}
We say that $X$ satisfies the \emph{Giraud--Conduch\'e (GC) condition} if \eqref{eq:gc-without-terminal} is a coequalizer in $\E$. We denote this condition by $\GC(X)$.
\end{definition}

We now show that, when $\E$ has a terminal object, the GC condition for $X$ is equivalent to the GC condition of Definition~\ref{def:relative-gc} for the unique $T$-functor $\mathrm{ar}^X\colon X\to\mathbf1_T$ of Lemma~\ref{lem:terminal-category}.
The cofork \eqref{eq:relative-fork} for $f=\mathrm{ar}^X$ is
\begin{equation}\label{eq:arity-fork}
\begin{tikzcd}[cofork]
X_3\x_{\mathrm{ar}_3^X,T^31,TiT1}T^21 \arrow[r,cofork upper,"d_1\pi_1"] \arrow[r,cofork lower,"d_2\pi_1"'] &
X_2 \arrow[r,"{\<d_1,\mathrm{ar}_2^X\>}"] & X_1\x_{\mathrm{ar}_1^X,T1,m1}T^21.
\end{tikzcd}
\end{equation}

\begin{proposition}\label{prop:gc-without-terminal}
If $\E$ has a terminal object, the coforks \eqref{eq:gc-without-terminal} and \eqref{eq:arity-fork} are canonically isomorphic. Consequently, $\GC(X)$ holds if and only if $\GC(\mathrm{ar}^X)$ holds.
\end{proposition}
\begin{proof}
To compare~\eqref{eq:gc-without-terminal} with~\eqref{eq:arity-fork}, let $\mathord{!}\colon X_0\to1$ be the unique morphism to the terminal object. By Lemma~\ref{lem:terminal-category}, the arity maps are given by
\begin{equation}\label{eq:arity-from-input-objects}
\mathrm{ar}_n^X=(T^n{!})a_n \qquad (n=1,2,3).
\end{equation}
Now consider the following diagrams.
\[
\begin{tikzcd}[column sep=1.2em,row sep=normal]
X_3\x_{a_3,T^3X_0,TiTX_0}T^2X_0 \arrow[d,"\pi_1"'] \arrow[r,"\pi_2"] \arrow[rd,phantom,"\lrcorner"{description},very near start] & T^2X_0 \arrow[d,"TiTX_0"'] \arrow[r,"T^2{!}"] \arrow[rd,phantom,"\lrcorner"{description},very near start] & T^21 \arrow[d,"TiT1"] \\
X_3 \arrow[r,"a_3"] & T^3X_0 \arrow[r,"T^3{!}"] & T^31
\end{tikzcd}
\qquad
\begin{tikzcd}[column sep=1.2em,row sep=normal]
X_1\x_{a_1,TX_0,mX_0}T^2X_0 \arrow[d] \arrow[r] \arrow[rd,phantom,"\lrcorner"{description},very near start] & T^2X_0 \arrow[d,"mX_0"'] \arrow[r,"T^2{!}"] \arrow[rd,phantom,"\lrcorner"{description},very near start] & T^21 \arrow[d,"m1"] \\
X_1 \arrow[r,"a_1"] & TX_0 \arrow[r,"T{!}"] & T1
\end{tikzcd}
\]
The left-hand squares are the pullbacks in~\eqref{eq:gc-without-terminal}. The right-hand squares are also pullbacks by the cartesianness of $T$. By~\eqref{eq:arity-from-input-objects}, the outer rectangles therefore give the two pullbacks in~\eqref{eq:arity-fork}.
These identifications preserve the projections to $X_3$ and $X_1$, and $\mathrm{ar}_2^X=(T^2{!})a_2$, so they identify the parallel maps and the last map of the two coforks. Since $\E/1\cong\E$, the two coequalizer conditions agree.
\end{proof}

For the monoid monad on $\mathbf{Set}$, an element of $X_1\times_{\mathrm{ar}_1^X,T1,m1}T^21$ consists of a multimorphism of $X$ together with a finite list of natural numbers whose sum is its arity. We may think of an element of $X_2$ as a multimorphism equipped with a ``two-layer decomposition'' into the substitution of a suitable number of multimorphisms into a given multimorphism. The function $\langle d_1,\mathrm{ar}^X_2\rangle$ records the result of this substitution under $d_1\colon X_2\to X_1$ (the original multimorphism), and the arities of the substituted multimorphisms.
The elements of $X_3\times_{\mathrm{ar}_3^X,T^31,TiT1}T^21$ are three-layer decompositions whose middle-layer multimorphisms are unary. The faces $d_1,d_2\colon X_3\to X_2$ compose this layer with either adjacent layer.
Thus $\GC(X)$ holds precisely when every multimorphism of $X$ admits a decomposition with any prescribed two-level arity, and any two such decompositions are related by transferring unary multimorphisms between the two levels.

The GC condition is not automatic, even for discrete $T$-categories: Example~\ref{ex:discrete-not-powerful} shows that the discrete one-object multicategory for the monoid monad on $\mathbf{Set}$ does not satisfy the GC condition. On the other hand it is automatic when $T$ is an identity monad; indeed in that case $X_1\x_{X_0}X_0\cong X_1$, $X_3\x_{X_0}X_0\cong X_3$, and the diagram \eqref{eq:gc-without-terminal} is a split coequalizer.

\section{Exponentials via nerves and horns}\label{sec:ordinary-exponentials}
For a cartesian monad $T$ on a locally cartesian closed category $\E$, we construct the exponential $[X,Y]$ for $T$-categories $X,Y$ with $\GC(X)$ by taking an exponential of $3$-truncated nerves and proving that it is again a nerve. We use brackets $[X,Y]$ for exponentials of $T$-categories and superscripts $W^V$ for exponentials of $T$-simplicial objects.

\subsection{\texorpdfstring{$T$}{T}-simplicial objects}\label{subsec:t-simplicial}
Let $\E$ be a category and $T=(T,m,i)$ be a monad on $\E$.
The $T$-simplicial objects defined in~\cite[Section~3]{fujii-lack-nerves} generalize simplicial objects in $\E$. The face maps $d_j$ of a $T$-category in Subsection~\ref{subsec:tcat} already indicate the required modification: the codomain of each last face map is obtained by applying $T$ to the object in the preceding degree. Accordingly, a $T$-simplicial object has objects $X_n$ of $\E$, for integers $n\geq0$, and morphisms in $\E$ of types
\[
\begin{gathered}
d_j\colon X_n\to X_{n-1}\quad(0\leq j<n),\qquad
d_n\colon X_n\to TX_{n-1}\quad(n\geq1),\\
s_j\colon X_n\to X_{n+1}\quad(0\leq j\leq n).
\end{gathered}
\]
The exceptional type of the last face maps changes the simplicial identities, as the source equations for the identity and composition maps in \eqref{eq:cat-endpoints} already illustrate. We use composition in the Kleisli category to express these identities, while retaining the face maps other than the last in each degree and all degeneracy maps as morphisms in $\E$, as we now recall.

Let $\Delta$ be the category of finite nonempty ordinals $[n]=\{0,\ldots,n\}$, for integers $n\geq0$, and monotone maps. We write $\delta_j\colon[n-1]\to[n]$ for the monotone injection omitting $j$ ($n\geq1$, $0\leq j\leq n$), and $\sigma_j\colon[n+1]\to[n]$ for the monotone surjection identifying $j$ and $j+1$ ($0\leq j\leq n$). Let $\Delta_r$ be its subcategory with the same objects and only the maps $\phi\colon [m]\to[n]$ satisfying $\phi m=n$. Write $F_R\colon \Delta_r^{\mathrm{op}}\to\Delta^{\mathrm{op}}$ for the inclusion. Let $\E_T$ be the Kleisli category of $T$: a morphism $A\to B$ in $\E_T$ is a morphism $A\to TB$ in $\E$, and composition uses $m$. The free functor $F_T\colon \E\to\E_T$ is the identity on objects and sends $f\colon A\to B$ to $iB.f\colon A\to TB$.

\begin{definition}\label{def:t-simplicial}
Let $\E$ be a category and $T$ be a monad on $\E$. A \emph{$T$-simplicial object} is a pair of functors $X\colon \Delta_r^{\mathrm{op}}\to\E$ and $\widehat X\colon \Delta^{\mathrm{op}}\to\E_T$ making the following square commute:
\begin{equation}\label{eq:t-simplicial-definition}
\begin{tikzcd}[column sep=normal,row sep=normal]
\Delta_r^{\mathrm{op}} \arrow[r,"F_R"] \arrow[d,"X"'] &
\Delta^{\mathrm{op}} \arrow[d,"\widehat X"]\\
\E \arrow[r,"F_T"] & \E_T.
\end{tikzcd}
\end{equation}
A \emph{$T$-simplicial map} from $(X,\widehat X)$ to $(Y,\widehat Y)$ is a pair of natural transformations $a\colon X\Rightarrow Y$ and $\widehat a\colon \widehat X\Rightarrow\widehat Y$ satisfying $F_Ta=\widehat aF_R$. We write $s_T\E$ for the resulting category.
\end{definition}

Write $X_n=X[n]=\widehat X[n]$ for $n\geq0$. 
For a map $\theta\colon[m]\to[n]$ in $\Delta_r$, write $\theta^*=X\theta\colon X_n\to X_m$.
In particular, we have the face maps $d_j=\delta_j^*\colon X_n\to X_{n-1}$ for $0\leq j<n$ and the degeneracy maps $s_j=\sigma_j^*\colon X_n\to X_{n+1}$ for $0\leq j\leq n$.
For $n\geq 1$, the morphism $\widehat X\delta_n\colon X_n\to X_{n-1}$ in $\E_T$ is represented in $\E$ by a morphism $d_n\colon X_n\to TX_{n-1}$, which we call the \emph{last face map in degree $n$}.
When $T$ is the identity monad on $\E$, a $T$-simplicial object is precisely an ordinary simplicial object in $\E$.

We will construct the exponential using $3$-truncated nerves. Let $\Delta_{\leq3}$ and $\Delta_{r,\leq3}$ be the full subcategories of $\Delta$ and $\Delta_r$, respectively, on $[0],[1],[2],[3]$. A \emph{$3$-truncated $T$-simplicial object} is defined by the square \eqref{eq:t-simplicial-definition}, with $\Delta$ and $\Delta_r$ replaced by $\Delta_{\leq3}$ and $\Delta_{r,\leq3}$, respectively. We write $s'_T\E$ for the category of these 3-truncated $T$-simplicial objects and $\operatorname{tr}_3\colon s_T\E\to s'_T\E$ for the functor given by restriction to the $[n]$ with $n\le3$.

\label{subsec:nerves}
For the remainder of this subsection, assume that $\E$ has pullbacks and that $T$ is cartesian.
The nerve construction for $T$-categories generalizes the relationship between categories and simplicial sets. For a $T$-category $X$, its \emph{nerve} $\N X$ is the $T$-simplicial object with $(\N X)_0=X_0$ and, for every integer $n\geq1$, $(\N X)_n$ the apex of the $n$-fold composite of its underlying $T$-span $X_1\colon X_0\proarrow X_0$. The faces are induced by source, target, and composition, and the degeneracies insert identities. In degrees zero through three, these are precisely the objects and structure maps constructed in Subsection~\ref{subsec:tcat}. The resulting nerve functor $\N\colon\Cat_T(\E)\to s_T\E$ is fully faithful, and its image is characterized by the corresponding Segal pullback squares in every degree; see \cite[Theorem~3.7 and Definition~3.8]{fujii-lack-nerves}. We use the following 3-truncated variant of these.

\begin{proposition}\label{prop:nerve}
Let $\E$ be a category with pullbacks and $T$ be a cartesian monad on $\E$. The $3$-truncated nerve $\N_3=\operatorname{tr}_3\N\colon \Cat_T(\E)\to s'_T\E$ is fully faithful and preserves pullbacks; if $\ce$ has a terminal object and so all finite limits then $\N_3$ preserves these too. A $3$-truncated $T$-simplicial object $X$ is in the essential image of $\N_3$ if and only if both squares below are pullbacks:
\begin{equation}\label{eq:truncated-segal}
\begin{tikzcd}[column sep=normal,row sep=normal]
X_2 \arrow[d,"d_2"'] \arrow[r,"d_0"] & X_1 \arrow[d,"d_1"] & X_3 \arrow[d,"d_3"'] \arrow[r,"d_0"] & X_2 \arrow[d,"d_2"] \\
TX_1 \arrow[r,"Td_0"] & TX_0 & TX_2 \arrow[r,"Td_0"] & TX_1.
\end{tikzcd}
\end{equation}
\end{proposition}
\begin{proof}
  Pullbacks in $s'_T\E$ are computed degreewise because $T$ preserves pullbacks. It follows from Lemma~\ref{lem:tcat-pullbacks} that $\N_3$ preserves pullbacks.

  Suppose that $\E$ has a terminal object $1$. By Lemma~\ref{lem:terminal-category}, the degree-$n$ object of $\N_3\mathbf1_T$ can be identified with $T^n1$, and each last face with the identity. For any $W\in s'_T\E$, compatibility with the last faces therefore forces the components $a_n\colon W_n\to T^n1$ of a map $W\to\N_3\mathbf1_T$ to be $a_0={!}_{W_0}$ and $a_n=(Ta_{n-1})d_n^W$ for $1\leq n\leq3$. The $T$-simplicial identities give compatibility with the remaining faces and the degeneracies. Thus $\N_3\mathbf1_T$ is terminal, and $\N_3$ preserves all finite limits.

  The definition of $T$-functor only involves the values of $X_n$ and $Y_n$ for $n\le 2$ and the $T$-simplicial operators between these degrees, and so $\operatorname{tr}_3\N$ is still fully faithful. By definition of the nerve, the squares in \eqref{eq:truncated-segal} are pullbacks for any $T$-category $X$; conversely if they are pullbacks for a 3-truncated $T$-simplicial object $X$ then $X_2$ and $X_3$ will be the objects of composable pairs and composable triples, respectively, and we can read off the $T$-category structure with $d_1\colon X_2\to X_1$ as composition and so on.
\end{proof}

\begin{proposition}\label{prop:map-into-nerve}
Let $X$ be a $T$-category and $W\in s'_T\ce$ be a $3$-truncated $T$-simplicial object. To give a $T$-simplicial map $W\to\N_3X$ is equivalent to giving a morphism of reflexive $T$-graphs with components $f_0\colon W_0\to X_0$ and $f_1\colon W_1\to X_1$ such that the unique morphism $f_2\colon W_2\to X_2$ making the diagram on the left commute also makes the diagram on the right commute:
\[
\begin{tikzcd}
TW_1 \arrow[d,"Tf_1"'] & W_2 \arrow[l,"d_2^W"'] \arrow[r,"d_0^W"] \arrow[d,"f_2"] & W_1 \arrow[d,"f_1"]\\
TX_1 & X_2 \arrow[l,"d_2^X"'] \arrow[r,"d_0^X"] & X_1
\end{tikzcd}
\qquad
\begin{tikzcd}
W_2 \arrow[r,"d_1^W"] \arrow[d,"f_2"'] & W_1 \arrow[d,"f_1"]\\
X_2 \arrow[r,"d_1^X"] & X_1.
\end{tikzcd}
\]
\end{proposition}
\begin{proof}
The two Segal pullbacks in \eqref{eq:truncated-segal} uniquely determine $f_2$ and $f_3$ so that they commute with the outer face maps. Compatibility with the middle face in degree two is precisely the condition in the statement. All remaining face and degeneracy equations follow by composing with the projections of the appropriate Segal pullback and using the $T$-simplicial identities and naturality of $i$ and $m$.
\end{proof}

\subsection{Exponentials in \texorpdfstring{$s'_T\E$}{the truncated simplicial category} and the Segal conditions}
Let $\E$ be a category with finite products and $T$ be a monad on $\E$.
We recall the fact that the forgetful functor 
$s'_T\E\to[\Delta_{r,\leq3}^{\mathrm{op}},\E]$,
sending each $3$-truncated $T$-simplicial object $(X,\widehat X)$ to its first component $X$, is comonadic.
The induced comonad $K$ on $[\Delta_{r,\leq3}^{\mathrm{op}},\E]$ is given by
\begin{equation}\label{eq:truncated-comonad}
(KX)_0=X_0,\qquad
(KX)_n=X_n\times T((KX)_{n-1})\quad(1\leq n\leq3).
\end{equation}
This is the finite-degree restriction of~\cite[Proposition~4.1 and Theorem~4.3]{fujii-lack-nerves}. The last face maps of a $T$-simplicial object determine the coalgebra structure $\gamma\colon X\to KX$ recursively by $\gamma_0=1_{X_0}$ and $\gamma_n=\langle1_{X_n},(T\gamma_{n-1})d_n\rangle$. Naturality and the coalgebra equations express exactly their compatibility with the remaining operators, giving an isomorphism between the category of $K$-coalgebras and $s'_T\E$.

\begin{proposition}\label{prop:truncated-lcc}
Let $\E$ be a locally cartesian closed category and $T$ be a monad on $\E$ whose underlying endofunctor preserves pullbacks. Then $s'_T\E$ is locally cartesian closed.
\end{proposition}
\begin{proof}
  The finite diagram category $[\Delta_{r,\leq3}^{\mathrm{op}},\E]$ is locally cartesian closed: dependent products are constructed from those in $\E$ and finite limits. The recursion \eqref{eq:truncated-comonad} shows that $K$ preserves pullbacks. The result now follows by \cite[Theorem~A4.2.1 and Remark~A4.2.3]{elephant1}.
\end{proof}

\begin{proposition}\label{prop:power-via-nerve}
  Let $\ce$ be a locally cartesian closed category, $T$ be a cartesian monad on $\ce$, and $X$ be a $T$-category. If for every $T$-category $Y$ the exponential $\N_3Y^{\N_3X}$ in $s'_T\ce$ is isomorphic to the $3$-truncated nerve of a $T$-category, then $X$ is powerful.
\end{proposition}

\begin{proof}
  If $\N_3Y^{\N_3X}=\N_3H$ then for any $T$-category $W$ we have natural bijections
  \begin{align*}
    \Cat_T(\ce)(X\x W,Y)&\cong s'_T\ce(\N_3(X\x W),\N_3Y)\cong s'_T\ce(\N_3X\x\N_3W,\N_3Y) \\ &\cong s'_T\ce(\N_3W,\N_3Y^{\N_3X})\cong\Cat_T(\ce)(W,H).\qedhere 
  \end{align*}
\end{proof}

For a locally cartesian closed category $\E$, a cartesian monad $T$ on $\E$, and a $T$-category $X$, it therefore remains to show that $\GC(X)$ implies that $\N_3Y^{\N_3X}$ satisfies the pullback conditions in \eqref{eq:truncated-segal} for every $T$-category $Y$.
We prove these conditions in Subsection~\ref{subsec:horns} under the additional assumption that $\E$ has finite coproducts, and then in Subsection~\ref{subsec:families} remove this assumption using an embedding of $\E$ into a suitable completion.

\subsection{The GC condition and product-horn extensions}\label{subsec:horns}
For this subsection, let $\E$ be a locally cartesian closed category with finite coproducts and $T$ be a cartesian monad on $\E$. We introduce simplices and horns associated with Kleisli chains to formulate extension problems that test the Segal conditions of \eqref{eq:truncated-segal}.

\begin{definition}\label{def:chain-simplex}
Let $n\geq0$ be an integer. A \emph{length-$n$ Kleisli chain} $C$ consists of objects $C_0,\ldots,C_n$ of $\E$ and morphisms $c_j\colon C_j\to TC_{j-1}$ in $\E$, for $1\leq j\leq n$. For $0\leq j\leq k\leq n$, write $c_{k,j}\colon C_k\to TC_j$ for the composite Kleisli morphism, with $c_{j,j}=iC_j$.

The \emph{simplex associated with $C$} is the $T$-simplicial object $\Delta_C[n]$ defined as follows. For every integer $m\geq0$, put
\[
\Delta_C[n]_m=\coprod_{\phi\colon[m]\to[n]}C_{\phi m},
\qquad
\iota_\phi\colon C_{\phi m}\to\Delta_C[n]_m,
\]
where the coproduct is indexed by monotone maps and $\iota_\phi$ is the corresponding coproduct injection. For integers $\ell,m\geq0$ and a monotone map $\theta\colon[\ell]\to[m]$ preserving the greatest element, the corresponding simplicial operator $\theta^\ast$ is specified by
\begin{equation}\label{eq:chain-simplex-ordinary-operator}
\begin{tikzcd}[column sep=normal,row sep=normal]
C_{\phi m}\arrow[r,equal]\arrow[d,"\iota_\phi"'] & C_{\phi\theta\ell}\arrow[d,"\iota_{\phi\theta}"]\\
\Delta_C[n]_m\arrow[r,"\theta^*"] & \Delta_C[n]_\ell.
\end{tikzcd}
\end{equation}
For $m\geq1$, the last face map $d_m$ corresponding to $\delta_m\colon[m-1]\to[m]$ is specified by
\begin{equation*}
\begin{tikzcd}[column sep=normal,row sep=normal]
C_{\phi m}\arrow[r,"c_{\phi m,\phi(m-1)}"]\arrow[d,"\iota_\phi"'] & TC_{\phi(m-1)}\arrow[d,"T\iota_{\phi\delta_m}"]\\
\Delta_C[n]_m\arrow[r,"d_m"] & T\Delta_C[n]_{m-1}.
\end{tikzcd}
\end{equation*}
The chain composition equations and the monad laws give the $T$-simplicial identities. 
\end{definition}

The following correspondence describes maps from these simplices in terms of their defining chains.
\begin{proposition}\label{prop:chain-simplex-maps}
  Let $n$ be an integer with $0\leq n\leq3$, $C$ be a length-$n$ Kleisli chain, and $X$ be a $3$-truncated $T$-simplicial object. $T$-simplicial maps $\operatorname{tr}_3\Delta_C[n]\to X$ correspond bijectively to families of morphisms $f_j\colon C_j\to X_j$ in $\E$, for $0\leq j\leq n$, making the diagram
\begin{equation}\label{eq:chain-simplex-maps}
  \begin{tikzcd}
    C_j \rar["f_j"] \dar["c_j"'] & X_j \dar["d_j"] \\
    TC_{j-1} \rar["Tf_{j-1}"] & TX_{j-1}
  \end{tikzcd}
\end{equation}
commute for $1\le j\le n$.
\end{proposition}
\begin{proof}
  Given such a family, factor each monotone map $\phi\colon[m]\to[n]$ with $0\leq m\leq3$ as in the following commutative diagram.
  \begin{equation}\label{eq:monotone-map-factorization}
  \begin{tikzcd}[column sep=small,row sep=tiny]
    {[m]} \arrow[rr,"\phi"] \arrow[dr,"\overline\phi"'] && {[n]} \\
    & {[\phi m]} \arrow[ur,"\kappa"'] &
  \end{tikzcd}
  \end{equation}
  Here $\overline\phi$ preserves the greatest element, and $\kappa$ is the inclusion of $[\phi m]$ into $[n]$ as an initial segment. Define $a_m\colon \Delta_C[n]_m=\coprod_{\phi\colon[m]\to[n]}C_{\phi m}\to X_m$ to act on the $\phi$-summand by
\begin{equation}\label{eq:chain-simplex-map-summand}
\begin{tikzcd}[column sep=normal,row sep=normal]
C_{\phi m}\arrow[r,"f_{\phi m}"]\arrow[d,"\iota_\phi"'] & X_{\phi m}\arrow[d,"\overline\phi^{\,*}"]\\
\Delta_C[n]_m\arrow[r,"a_m"] & X_m.
\end{tikzcd}
\end{equation}
Let $\theta\colon[\ell]\to[m]$ be a map in $\Delta_{r,\leq3}$. Since $\theta\ell=m$, we have $\overline{\phi\theta}=\overline\phi\theta$, so functoriality of $X\colon \Delta_{r,\leq3}^{\mathrm{op}}\to \E$ gives $(\overline{\phi\theta})^*=\theta^*\overline\phi^{\,*}$. Applying \eqref{eq:chain-simplex-ordinary-operator} and~\eqref{eq:chain-simplex-map-summand} on each summand gives $a_\ell\theta^*=\theta^*a_m$. Equation~\eqref{eq:chain-simplex-maps} and its Kleisli composites give compatibility with the last face. Conversely, for $0\leq j\leq n$, let $\kappa_j\colon[j]\hookrightarrow[n]$ be the initial-segment inclusion, given by $\kappa_j(k)=k$. A $T$-simplicial map $a\colon\operatorname{tr}_3\Delta_C[n]\to X$ determines $f_j=a_j\iota_{\kappa_j}\colon C_j\to X_j$. Compatibility with the last face on the $\kappa_j$-summand gives \eqref{eq:chain-simplex-maps}. Compatibility with $\overline\phi^{\,*}$ gives \eqref{eq:chain-simplex-map-summand}, so the $f_j$ determine $a$. These constructions are inverse. (The same proof, allowing all $m\geq0$, gives the corresponding bijection for untruncated $T$-simplicial objects.)
\end{proof}

We next define the inner horns associated with Kleisli chains.
The standard $n$-simplex $\Delta[n]\in s\mathbf{Set}$ has $\Delta[n]_m=\Delta([m],[n])$. Let $C$ be a length-$n$ Kleisli chain and $S\subseteq\Delta[n]$ be a simplicial subset. Define a $T$-simplicial object $S_C$ by
\[
(S_C)_m=\coprod_{\phi\in S_m}C_{\phi m}
\qquad(m\geq0).
\]
Its simplicial operators are given by the diagrams in Definition~\ref{def:chain-simplex}, using the coproduct injections for $S_C$. This is well defined because $S$ is closed under precomposition. The coproduct injections into the various $\Delta_C[n]_m$ define a canonical $T$-simplicial map $S_C\to\Delta_C[n]$.

Let $C$ be a length-two Kleisli chain. Its \emph{inner horn} $\Lambda_C^1[2]$ is obtained by applying the preceding construction to the ordinary inner horn $\Lambda^1[2]\subseteq\Delta[2]$. Explicitly,
\[
\Lambda_C^1[2]_m=
\coprod_{\substack{\phi\colon[m]\to[2]\\
\{0,2\}\nsubseteq\operatorname{im}\phi}}
C_{\phi m}
\qquad(m\geq0).
\]
Write $j_C^{(2)}\colon\Lambda_C^1[2]\to\Delta_C[2]$ for the canonical map given by this construction.

For a length-three Kleisli chain $C$, applying the same construction to the ordinary inner horn $\Lambda^2[3]\subseteq\Delta[3]$ gives the inner horn $\Lambda_C^2[3]$, with
\[
\Lambda_C^2[3]_m=
\coprod_{\substack{\phi\colon[m]\to[3]\\
\{0,1,3\}\nsubseteq\operatorname{im}\phi}}
C_{\phi m}
\qquad(m\geq0).
\]
Write $j_C^{(3)}\colon\Lambda_C^2[3]\to\Delta_C[3]$ for the canonical map given by this construction.

For a length-two Kleisli chain $C$, we have the following pushout square in $s_T\E$:
\begin{equation}\label{eq:inner-horn-pushout}
\begin{tikzcd}[column sep=normal,row sep=normal]
\Delta_{(C_1)}[0]\arrow[r]\arrow[d] & \Delta_{(C_1,C_2;c_2)}[1]\arrow[d]\\
\Delta_{(C_0,C_1;c_1)}[1]\arrow[r] & \Lambda_C^1[2]\arrow[ul,phantom,"\ulcorner"{description},very near start].
\end{tikzcd}
\end{equation}
Here the subscripts indicate the Kleisli chains from which the three simplices are constructed, and the arrows are induced by the inclusions of the corresponding coproduct summands. In each degree $m$, the summands of $\Lambda_C^1[2]_m$ are indexed by maps $\phi\colon[m]\to[2]$ whose images are contained in either $\{0,1\}$ or $\{1,2\}$. The only map satisfying both conditions is the constant map with value $1$. Thus \eqref{eq:inner-horn-pushout} is a pushout in each degree in $\E$. Compatibility with the simplicial operators can be checked on each summand, proving the pushout property in $s_T\E$. The same argument gives a pushout of $3$-truncated $T$-simplicial objects after truncation.

\begin{proposition}
Let $C$ be a length-two Kleisli chain and $X$ be a $T$-simplicial object. To give a $T$-simplicial map $\Lambda_C^1[2]\to X$ is equivalent to giving morphisms $f_0\colon C_0\to X_0$, $f_1\colon C_1\to X_1$, and $g_1\colon C_2\to X_1$ in $\E$ making the following diagrams commute:
\begin{equation}\label{eq:2horn-map}
  \begin{tikzcd}
    C_2 \rar["g_1"] \dar["c_2"'] & X_1 \dar["d_1"] \\
    TC_1 \rar["T(d_0f_1)"] & TX_0
  \end{tikzcd} \quad
  \begin{tikzcd}
    C_1 \rar["f_1"] \dar["c_1"'] & X_1 \dar["d_1"] \\
    TC_0 \rar["Tf_0"] & TX_0.
  \end{tikzcd} 
\end{equation}  
\end{proposition}

\begin{proof}
Apply \eqref{eq:inner-horn-pushout} and Proposition~\ref{prop:chain-simplex-maps}. The maps from $\Delta_{(C_0,C_1;c_1)}[1]$ and $\Delta_{(C_1,C_2;c_2)}[1]$ to $X$ are specified by pairs $(f_0,f_1)$ and $(g_0,g_1)$, respectively, where $g_0\colon C_1\to X_0$. Agreement of their restrictions to $\Delta_{(C_1)}[0]$ is equivalent to $g_0=d_0f_1$. The diagrams in \eqref{eq:2horn-map} are precisely the conditions on these pairs given by Proposition~\ref{prop:chain-simplex-maps}.
\end{proof}

The same description \eqref{eq:2horn-map} applies to maps into a $3$-truncated $T$-simplicial object, using the truncated pushout \eqref{eq:inner-horn-pushout} and Proposition~\ref{prop:chain-simplex-maps}. Henceforth, we use the same notation $\Delta_C[n]$, $\Lambda_C^{n-1}[n]$, and $j_C^{(n)}$ for their $3$-truncations.

\begin{definition}\label{def:product-horn}
Let $X$ be a $T$-category and $n$ be 2 or 3. We say that $X$ satisfies the \emph{product-horn condition} $\mathrm{PH}_n(X)$ if, for every length-$n$ Kleisli chain $C$ and every $T$-category $Y$, precomposition with $1_{\N_3X}\times j_C^{(n)}$ induces a bijection
\begin{equation*}
s'_T\E(\N_3X\times\Delta_C[n],\N_3Y)
\to
s'_T\E(\N_3X\times\Lambda_C^{n-1}[n],\N_3Y).
\end{equation*}
\end{definition}
By the exponential adjunction, a map $\N_3X\times W\to\N_3Y$ corresponds naturally to a map $W\to\N_3Y^{\N_3X}$. We will use this correspondence when $W$ is a horn or a simplex.

To describe the components used in the extension proof, let $C$ be a length-$n$ Kleisli chain, with $n=2$ or $n=3$. For a monotone map $\phi\colon[m]\to[n]$, define $\mathrm{ar}_\phi^C\colon C_{\phi m}\to T^m1$ recursively by
\begin{equation}\label{eq:chain-word-arity}
\mathrm{ar}_\phi^C={!}_{C_{\phi 0}}\quad(m=0),\qquad
\mathrm{ar}_\phi^C=(T\mathrm{ar}_{\phi\delta_m}^C)c_{\phi m,\phi(m-1)}\quad(m\geq1).
\end{equation}
As in Lemma~\ref{lem:terminal-category}, we call the unique $T$-simplicial map from a $T$-simplicial object $X$ to the terminal $T$-simplicial object $\N\mathbf1_T$ its \emph{arity map}; see the proof of Proposition~\ref{prop:nerve}. For $X=\Delta_C[n]$, the map $\mathrm{ar}_\phi^C$ is the restriction of the degree-$m$ component of this arity map to the $\phi$-summand.

For each monotone map $\phi\colon[m]\to[n]$ with $0\leq m\leq3$, define $D_\phi$ by the following pullback:
\begin{equation*}
\begin{tikzcd}[column sep=normal,row sep=normal]
D_\phi\arrow[d,"\pi_1"']\arrow[r,"\pi_2"]\arrow[rd,phantom,"\lrcorner"{description},very near start] & C_{\phi m}\arrow[d,"\mathrm{ar}_\phi^C"] \\
X_m\arrow[r,"\mathrm{ar}_m^X"] & T^m1.
\end{tikzcd}
\end{equation*}
Then $D_\phi$ is the summand of $(\N_3X\times\Delta_C[n])_m$ indexed by $\phi$. Indeed, products of $T$-simplicial objects in degree $m$ are pullbacks over $T^m1$, and base change preserves coproducts in the locally cartesian closed category $\E$. Hence
\begin{equation*}
(\N_3X\times\Delta_C[n])_m
\cong\coprod_{\phi\colon[m]\to[n]}D_\phi,
\qquad
(\N_3X\times\Lambda_C^{n-1}[n])_m
\cong\coprod_{\substack{\phi\colon[m]\to[n]\\
\operatorname{im}\phi\cup\{n-1\}\ne[n]}}D_\phi.
\end{equation*}
All the degeneracies and the faces other than the last restrict to maps between the corresponding summands. For $m\geq1$, the last face arises from the maps $d_m\colon D_\phi\to TD_{\phi\delta_m}$ making
\[
  \begin{tikzcd}
    D_{\phi} \dar["\pi_1"'] \rar["\pi_2"] \ar[rd,"d_m"] & C_{\phi m} \ar[rd,"c_{\phi m,\phi(m-1)}"] & \\
    X_m \ar[rd,"d_m"'] & TD_{\phi\delta_m} \rar["T\pi_2"] \dar["T\pi_1"'] \ar[rd,phantom,"\lrcorner"{description},very near start] & TC_{\phi(m-1)} \dar["T\mathrm{ar}^C_{\phi\delta_m}"] \\
     & TX_{m-1} \rar["T\mathrm{ar}_{m-1}^X"] & T^m1
  \end{tikzcd}
\]
commute.

We identify $\phi\colon[m]\to[n]$ with the nondecreasing \emph{word} $\phi 0\ldots\phi m$, writing, for example, $012$ for the identity $1\colon[2]\to[2]$ and $0112$ for $\sigma_1\colon[3]\to[2]$. We also write $D_{\phi 0\cdots\phi m}$ for $D_\phi$.
For $n=2$, the horn retains the words whose image does not contain both $0$ and $2$; for $n=3$, it retains those whose image does not contain all of $0,1,3$. 

\begin{proposition}
  \label{prop:gc-horn}
Let $\E$ be a locally cartesian closed category with finite coproducts, $T$ be a cartesian monad on $\E$, and $X$ be a $T$-category. Then $\GC(X)$ implies $\mathrm{PH}_2(X)$ and $\mathrm{PH}_3(X)$.
\end{proposition}
\begin{proof}
  First consider $\mathrm{PH}_2(X)$.
  Fix a length-two Kleisli chain $C$, a $T$-category $Y$, and a $T$-simplicial map $h\colon\N_3X\times\Lambda_C^1[2]\to\N_3Y$.
  This involves suitably compatible maps $h_{\phi}\colon D_{\phi}\to Y_n$ for $\phi\colon[n]\to[2]$ and $n\le 3$ with image not containing both $0$ and $2$. We need to show that there is a unique way to deal with those $\phi$ for which the image does contain both $0$ and $2$.

  First consider the words containing $0$, $1$, and $2$. For the word $012$, the diagram on the left commutes by a $T$-simplicial identity and the face equations for $h$. The first pullback in \eqref{eq:truncated-segal}, applied to $Y$, therefore gives a unique map $h_{012}\colon D_{012}\to Y_2$ making the diagram on the right commute.
\begin{equation*}
\begin{tikzcd}[column sep={4em,between origins},row sep={2.6em,between origins}]
  & D_{012} \arrow[dl,"d_2"'] \arrow[dr,"d_0"] & \\
TD_{01} \arrow[dr,"Td_0"] \arrow[d,"Th_{01}"'] & &
  D_{12} \arrow[dl,"d_1"'] \arrow[d,"h_{12}"] \\
TY_1 \arrow[dr,"Td_0"'] & TD_1 \arrow[d,"Th_1"{pos=0.22}] & Y_1 \arrow[dl,"d_1"] \\
  & TY_0 &
\end{tikzcd}
\qquad
\begin{tikzcd}[column sep={4em,between origins},row sep={2.6em,between origins}]
  & D_{012} \arrow[dl,"d_2"'] \arrow[dr,"d_0"] \arrow[d,dashed,"h_{012}"] & \\
TD_{01} \arrow[d,"Th_{01}"'] &
  Y_2 \arrow[dl,"d_2"] \arrow[dr,"d_0"'] \arrow[dd,phantom,"\lrcorner"{description,rotate=-45},very near start] &
  D_{12} \arrow[d,"h_{12}"] \\
TY_1 \arrow[dr,"Td_0"'] & & Y_1 \arrow[dl,"d_1"] \\
  & TY_0 &
\end{tikzcd}
\end{equation*}
For each of the words $\phi=0112,0012,0122$, the maps $h_{\phi\delta_0}$ and $h_{\phi\delta_3}$ have already been defined; by the face equations, the second pullback in \eqref{eq:truncated-segal} determines a unique map $h_\phi\colon D_\phi\to Y_3$ making the following diagram commute:
\[
\begin{tikzcd}[column sep=normal,row sep=normal]
TD_{\phi\delta_3} \arrow[d,"Th_{\phi\delta_3}"'] & D_\phi \arrow[l,"d_3"'] \arrow[r,"d_0"] \arrow[d,"h_\phi"] & D_{\phi\delta_0} \arrow[d,"h_{\phi\delta_0}"] \\
TY_2 & Y_3 \arrow[l,"d_3"'] \arrow[r,"d_0"] & Y_2.
\end{tikzcd}
\]
For $j\in\{1,2\}$ with $\phi\delta_j=012$, the universal property of the pullback $Y_2$ gives $d_jh_\phi=h_{012}d_j$.

In degrees at most two, the components still to be constructed are $h_{02},h_{002},h_{022}$.
For $h_{02}$, observe that the solid part of the diagram
\[
  \begin{tikzcd}[cofork]
    D_{0112} \rar[cofork upper,"d_1"] \rar[cofork lower,"d_2"'] \dar["h_{0112}"'] & D_{012} \rar["d_1"] \dar["h_{012}"] & D_{02} \dar[dashed,"h_{02}"] \\
    Y_3 \rar[cofork upper,"d_1"] \rar[cofork lower,"d_2"'] & Y_2 \rar["d_1"] & Y_1
  \end{tikzcd}
\]
commutes for each of the parallel arrows. Proposition~\ref{prop:the-coequalizer} identifies the top row as a pullback of the GC coequalizer, thus there is a unique $h_{02}\colon D_{02}\to Y_1$ with $h_{02}d_1=d_1h_{012}$.

To check that $d_0h_{02}=h_2d_0$ and $d_1h_{02}=(Th_0)d_1$, it suffices to precompose both sides of each equation with the epimorphism $d_1\colon D_{012}\to D_{02}$. By Proposition~\ref{prop:map-into-nerve}, it will now suffice to show that the induced maps $h_{002}$ and $h_{022}$ make the squares labelled (b) commute. 
\[
  \begin{tikzcd}
    D_{0012} \rar["h_{0012}"] \dar["d_2"'] \drar[phantom,"(a)"] & Y_3 \dar["d_2"] \\
    D_{002} \rar["h_{002}"] \dar["d_1"'] \drar[phantom,"(b)"]& Y_2 \dar["d_1"] \\
    D_{02} \rar["h_{02}"] & Y_1
  \end{tikzcd} \quad
  \begin{tikzcd}
    D_{0012} \rar["h_{0012}"] \dar["d_1"'] \drar[phantom,"(c)"] & Y_3 \dar["d_1"] \\
    {D_{012}} \rar["h_{012}"] \dar["d_1"'] \drar[phantom,"(d)"] & Y_2 \dar["d_1"] \\
    D_{02} \rar["h_{02}"] & Y_1
  \end{tikzcd} \quad
  \begin{tikzcd}
    D_{0122} \rar["h_{0122}"] \dar["d_1"'] \drar[phantom,"(a)"] & Y_3 \dar["d_1"] \\
    D_{022} \rar["h_{022}"] \dar["d_1"'] \drar[phantom,"(b)"] & Y_2 \dar["d_1"] \\
    D_{02} \rar["h_{02}"] & Y_1
  \end{tikzcd}\quad
  \begin{tikzcd}
    D_{0122} \rar["h_{0122}"] \dar["d_2"'] \drar[phantom,"(c)"] & Y_3 \dar["d_2"] \\
    {D_{012}} \rar["h_{012}"] \dar["d_1"'] \drar[phantom,"(d)"] & Y_2 \dar["d_1"] \\
    D_{02} \rar["h_{02}"] & Y_1
  \end{tikzcd}
\]
The squares labelled (c) and (d) are known to commute, and a straightforward calculation shows that the squares labelled (a) do so too. In each pair of diagrams, the two outer rectangles coincide by the face identity $d_1d_2=d_1d_1$. Hence the squares labelled (b) commute provided that the maps $d_2\colon D_{0012}\to D_{002}$ and $d_1\colon D_{0122}\to D_{022}$ are epimorphisms. This is indeed the case by 
Proposition~\ref{prop:D0012-D0122}, since they are pullbacks of the coequalizer $d_1\colon D_{012}\to D_{02}$ in the locally cartesian closed category $\E$.

Now consider $\mathrm{PH}_3(X)$. A horn map $h\colon \N_3X\times\Lambda^2_C[3]\to\N_3Y$ involves maps $h_{\phi}\colon D_{\phi}\to Y_n$ for $n\le 3$ and $\phi\colon [n]\to [3]$ with image not containing $0$, 1, and 3. The only missing summands are $013$, $0013$, $0113$, $0133$, and $0123$. Since $\N_3Y$ is a nerve, there is a unique way to define these compatibly with the first and last face maps; the only thing that we need to check is that the diagram
\[
  \begin{tikzcd}
    D_{013} \rar["h_{013}"] \dar["d_1"'] & Y_2 \dar["d_1"] \\
    D_{03} \rar["h_{03}"] & Y_1
  \end{tikzcd}
\]
commutes; all the remaining compatibility conditions then follow by Proposition~\ref{prop:map-into-nerve}.

Thus we are to show that the lower square in the diagram on the left in
  \[
    \begin{tikzcd}
      D_{0123} \rar["h_{0123}"] \dar["d_2"'] & Y_3 \dar["d_2"] \\
      D_{013} \rar["h_{013}"] \dar["d_1"'] & Y_2 \dar["d_1"] \\
      D_{03} \rar["h_{03}"] & Y_1
    \end{tikzcd}\quad
    \begin{tikzcd}
      D_{0123} \rar["h_{0123}"] \dar["d_1"'] & Y_3 \dar["d_1"] \\
      D_{023} \rar["h_{023}"] \dar["d_1"'] & Y_2 \dar["d_1"] \\
      D_{03} \rar["h_{03}"] & Y_1
    \end{tikzcd}
  \]
  commutes. The lower square on the right commutes because $023$ belongs to the horn. The upper squares commute after comparison with the two projections of $Y_2$. By the face identity $d_1d_2=d_1d_1$ in the domain and in the nerve of $Y$, the lower square on the left therefore commutes after precomposition with $d_2\colon D_{0123}\to D_{013}$. This map is an epimorphism by Proposition~\ref{prop:D0123D013}, so the square commutes.
\end{proof}

We now apply the two product-horn conditions to the exponential $R=\N_3Y^{\N_3X}$. By the exponential adjunction, each condition gives a unique extension of a horn map into $R$. We use these extensions to verify the two Segal pullbacks in \eqref{eq:truncated-segal}, first in degree two and then in degree three.

\begin{proposition}\label{prop:H2impliesS2}
Let $X,Y$ be $T$-categories. The condition $\mathrm{PH}_2(X)$ implies the $n=2$ Segal condition for $\N_3Y^{\N_3X}$.
\end{proposition}

\begin{proof}
  Let $R=\N_3Y^{\N_3X}$ and suppose given a commutative square
  \[
    \begin{tikzcd}
      E \dar["b"'] \rar["a"] & R_1 \dar["d_1"] \\
      TR_1 \rar["Td_0"] & TR_0.
    \end{tikzcd}
  \]
  Define a length-two Kleisli chain $C$ agreeing with $R$ for $n\le 1$ and with $C_2=E$ and $c_2\colon C_2\to TC_1$ given by $b$.
  The given square determines a horn map $\Lambda^1_C[2]\to R$ by taking $g_1=a$, $f_1=1_{R_1}$, and $f_0=1_{R_0}$ in \eqref{eq:2horn-map}. By Proposition~\ref{prop:chain-simplex-maps}, its extensions to $\Delta_C[2]$ correspond to triples $(1_{R_0},1_{R_1},z)$, where $z\colon E\to R_2$ satisfies $d_2z=b$ by \eqref{eq:chain-simplex-maps} and $d_0z=a$ by restriction to the edge $12$. By $\mathrm{PH}_2(X)$ there is exactly one such extension and hence exactly one such $z$. This is the required pullback property.
\end{proof}

\begin{proposition}\label{H3impliesS3}
Let $X,Y$ be $T$-categories. Suppose that $\N_3Y^{\N_3X}$ satisfies the $n=2$ Segal condition. Then $\mathrm{PH}_3(X)$ implies the $n=3$ Segal condition.
\end{proposition}

\begin{proof}
  Let $R=\N_3Y^{\N_3X}$ and suppose given a commutative square
  \[
    \begin{tikzcd}
      E \dar["b"'] \rar["a"] & R_2 \dar["d_2"] \\
      TR_2 \rar["Td_0"] & TR_1.
    \end{tikzcd}
  \]
  Define a length-three Kleisli chain $C$ agreeing with $R$ for $n\le 2$ and with $C_3=E$ and $c_3\colon C_3\to TC_2$ given by $b$. In order to define a map $\Lambda^2_C[3]\to R$ we should give suitably compatible $f_{\phi}\colon C_{\phi n}\to R_n$ for each $\phi\colon[n]\to[3]$ with $n\le 3$ and $\mathrm{im}(\phi)\cup\{2\}\neq[3]$.

  If $\phi n<3$, factor $\phi$ as in \eqref{eq:monotone-map-factorization}, with $\overline\phi\colon[n]\to[\phi n]$. Since $C_{\phi n}=R_{\phi n}$, we may define $f_{\phi}=\overline\phi^{\,*}$.

  If $\phi n=3$ but $0$ is not in the image, so that $\phi=\delta_0\psi$ for $\psi\colon[n]\to[2]$, we have $C_{\phi n}=C_3=E$ and we may define $f_{\phi}=\psi^{*}a\colon E\to R_n$.

  Finally if $\phi n=3$ and $0$ is in the image then $1$ is not in the image and so $\phi=\delta_1\theta$ for $\theta\colon[n]\to[2]$. Since $Td_0.Td_1.b=Td_0.Td_0.b=Td_0.d_2a=d_1d_0a$, the $n=2$ Segal condition gives a unique $t\colon E\to R_2$ with $d_2t=(Td_1)b$ and $d_0t=d_0a$. We define $f_{\phi}=\theta^{*}t\colon E\to R_n$.

  These prescriptions define a map $f$ on the horn. Indeed, the last-face conditions on $123$ and $023$ are $d_2a=(Td_0)b$ and $d_2t=(Td_1)b$, respectively. The restrictions to their common edge $23$ agree because $d_0a=d_0t$, and the restrictions to the edges $12$ and $02$ agree with those from $012$ by construction.

  By $\mathrm{PH}_3(X)$ there is now a unique extension of $f$ to $\overline{f}\colon \Delta_C[3]\to R$. Its component $\overline{f}_{0123}\colon E\to R_3$ satisfies $d_0\overline{f}_{0123}=a$ and $d_3\overline{f}_{0123}=b$. To prove uniqueness with these two prescribed faces, let $z\colon E\to R_3$ satisfy $d_0z=a$ and $d_3z=b$. The simplicial identities give
  \[
    d_0d_1z=d_0d_0z=d_0a,\qquad d_2d_1z=(Td_1)d_3z=(Td_1)b.
  \]
  The $n=2$ Segal pullback therefore gives $d_1z=t$. By Proposition~\ref{prop:chain-simplex-maps}, the components $1_{R_0},1_{R_1},1_{R_2},z$ define a map $\Delta_C[3]\to R$. Its restrictions to $012$, $123$, and $023$ agree with $f$ by construction, since the components there are $1_{R_2}$, $a$, and $t$, respectively, with the prescribed lower components. It thus extends the same horn map, so $\mathrm{PH}_3(X)$ gives $z=\overline f_{0123}$.
\end{proof}

Combining Propositions~\ref{prop:power-via-nerve}, \ref{prop:gc-horn}, \ref{prop:H2impliesS2}, and \ref{H3impliesS3} we now obtain:

\begin{proposition}\label{prop:sufficient-with-coproducts}
  Let $\ce$ be a locally cartesian closed category with finite coproducts, $T$ be a cartesian monad on $\ce$, and $X$ be a $T$-category. Then $\GC(X)$ implies that $X$ is powerful.
\end{proposition}

\subsection{Removing coproduct assumptions by finite families}\label{subsec:families}
Let $\E$ be a locally cartesian closed category and $T$ be a cartesian monad on $\E$.
We now remove the finite-coproduct assumption from Proposition~\ref{prop:sufficient-with-coproducts}. We embed the locally cartesian closed category $\E$ in an extensive locally cartesian closed category $\mathcal F$, construct exponentials there, and show that the required exponentials come from $\E$. We first recall the notion of extensivity, which will also be needed for the collage constructions in Subsection~\ref{subsec:extensive-collages}.

A category $\mathcal B$ with finite coproducts is \emph{extensive} \cite{ext} if, for every finite family $(B_i)_{i\in I}$ of objects of $\mathcal B$, the functor
\[
\prod_{i\in I}\mathcal B/B_i\to\mathcal B/\Bigl(\coprod_{i\in I}B_i\Bigr),
\qquad (V_i\to B_i)_i\mapsto
\Bigl(\coprod_{i\in I} V_i\to\coprod_{i\in I} B_i\Bigr)
\]
is an equivalence. In the presence of pullbacks, this is equivalent to the condition that coproducts be disjoint and stable under pullback.
In particular, a pullback over a coproduct can be calculated separately over its summands. A locally cartesian closed category already has pullback-stable coproducts whenever the coproducts exist; extensivity adds their existence and disjointness.

To obtain such a category $\mathcal F$, we first adjoin a strict initial object to $\E$ and then take finite families. (Adding the strict initial object first makes it easier to show that the exponential we construct lies in $\ce$ rather than $\mathcal F$.)

Let $\E_+$ be the category obtained from $\E$ by adjoining a new strict initial object $\bot$: there is one morphism from $\bot$ to every object, no morphism from an object of $\E$ to $\bot$, and the morphisms between objects of $\E$ are unchanged. Extend $T$ to a monad $T_+$ on $\E_+$ by $T_+\bot=\bot$, with the unique structure maps at $\bot$ and the original monad structure on $\E$.

For any category $\mathcal C$, let $\Fam_{\mathrm{fin}}(\mathcal C)$ be the category of finite families of objects of $\mathcal C$. Its objects are families $(A_i)_{i\in I}$, where $I$ is a finite set and $A_i$ is an object of $\mathcal C$ for each $i\in I$. A morphism to $(B_j)_{j\in J}$ consists of a function $f\colon I\to J$ and morphisms $A_i\to B_{f(i)}$ in $\mathcal C$. Put
\[
\mathcal F=\Fam_{\mathrm{fin}}(\E_+),\qquad
\overline T=\Fam_{\mathrm{fin}}(T_+),
\]
where $\overline T$ applies $T_+$ to each component and leaves the indexing set fixed. Write $\mathbf{FinSet}$ for the category of finite sets and functions. The \emph{index functor} $\mathcal F\to\mathbf{FinSet}$ sends $(A_i)_{i\in I}$ to $I$ and a morphism to its indexing function $f$. Write $F\colon\E\to\E_+$ for the inclusion and $ G\colon\E_+\to\mathcal F$ for the singleton-family inclusion. We also write $F\colon\Cat_T(\E)\to\Cat_{T_+}(\E_+)$ and $G\colon\Cat_{T_+}(\E_+)\to\Cat_{\overline T}(\mathcal F)$ for the induced functors, and write $\overline X=GFX$ for the $\overline T$-category arising from a $T$-category $X$.

\begin{lemma}\label{lem:family-completion}
With the above definitions, $\mathcal F$ is extensive and locally cartesian closed, $\overline T$ is a cartesian monad preserving finite coproducts, and the base-category functors $F\colon\E\to\E_+$ and $G\colon\E_+\to\mathcal F$ are fully faithful and preserve finite limits. They commute with the respective monads and preserve any existing coequalizers. In particular, $\GC(X)$ implies $\GC(\overline X)$ for every $T$-category $X$.
\end{lemma}
\begin{proof}
We give the limit and exponential constructions explicitly. First, $\E_+$ has the same terminal object and pullbacks as $\E$ on objects of $\E$; a pullback with a $\bot$ leg is $\bot$. More generally, if a category $\mathcal C$ is cartesian closed, then so is $\mathcal C_+$. Products with $\bot$ are $\bot$, exponentials between objects of $\mathcal C$ are unchanged, and the remaining exponentials are
\[
B^\bot=1\quad(B\in\mathcal C_+),\qquad
\bot^A=\bot\quad(A\in\mathcal C).
\]
Their representing bijections follow by testing separately on objects of $\mathcal C$ and on $\bot$. For $A\in\E$ we have $\E_+/A\simeq(\E/A)_+$, while $\E_+/\bot$ is terminal. Hence $\E_+$ is locally cartesian closed. The description of pullbacks in $\E_+$ above also shows that $T_+$ is cartesian.

For a category $\mathcal C$ with finite limits, finite limits in $\Fam_{\mathrm{fin}}(\mathcal C)$ are obtained by taking the limit of the finite indexing sets and then the corresponding limits of components. Coproducts concatenate families. A morphism to a coproduct separates uniquely according to the preimages of its summand indexing sets. This gives the equivalence in the definition of extensivity, including the empty case, so $\Fam_{\mathrm{fin}}(\mathcal C)$ is extensive.

If $\mathcal C$ is cartesian closed, the exponential of $(B_j)_{j\in J}$ by $(A_i)_{i\in I}$ in $\Fam_{\mathrm{fin}}(\mathcal C)$ is
\begin{equation}\label{eq:finite-family-exponential}
\left(\prod_{i\in I}B_{\phi(i)}^{A_i}\right)_{\phi\in J^I}.
\end{equation}
Indeed, a map from $(C_k)_{k\in K}$ to this family consists of a function $k\mapsto\phi_k\in J^I$ and morphisms $A_i\times C_k\to B_{\phi_k(i)}$ for all $k,i$. These are exactly the data of a map $(A_i)_{i\in I}\times(C_k)_{k\in K}\to(B_j)_{j\in J}$. All indexing sets and products are finite, including when an indexing set is empty. Moreover,
\[
\Fam_{\mathrm{fin}}(\mathcal C)/(A_i)_{i\in I}
\simeq\prod_{i\in I}\Fam_{\mathrm{fin}}(\mathcal C/A_i),
\]
since a morphism to $(A_i)_{i\in I}$ separates into families over each $A_i$. Applying \eqref{eq:finite-family-exponential} in these slices shows that $\mathcal F$ is locally cartesian closed.

The monad $\overline T$ fixes indexing sets and acts componentwise. Its pullback, unit, and multiplication squares therefore reduce to those for $T_+$, and concatenation of families shows that it preserves finite coproducts. Full faithfulness and finite-limit preservation of $F,G$ follow from the same descriptions. For $F$, the coequalizer universal property is unchanged when tested against objects of $\E$, and is vacuous when tested against $\bot$. For $G$, a map from a singleton family chooses one target component; any coequalizer factorization is unique in that same component. Thus both inclusions preserve existing coequalizers. Since they also commute with the monads, they carry the GC cofork \eqref{eq:gc-without-terminal} to the corresponding cofork over $\mathcal F$ and preserve its coequalizer property.
\end{proof}

\begin{lemma}\label{lem:family-descent}
Let $X,Y$ be $T$-categories. If the exponential $[\overline X,\overline Y]$ exists in $\Cat_{\overline T}(\mathcal F)$, it is isomorphic to $GFH$ for a $T$-category $H$, and $H$ is an exponential $[X,Y]$. In particular, $\Pow(\overline X)$ implies $\Pow(X)$.
\end{lemma}
\begin{proof}
We first describe the two inclusions through which the exponential must be brought back. A $T_+$-category with object of objects $\bot$ also has object of morphisms $\bot$, by its target map. We call it the \emph{empty $T_+$-category}. If the object of objects of a $T_+$-category belongs to $\E$, its identity map forces its object of morphisms to belong to $\E$ as well. Its structure is then that of a $T$-category. There is a unique $T_+$-functor from the empty $T_+$-category to every $T_+$-category, and none from a $T$-category to the empty one. Thus
\[
\Cat_{T_+}(\E_+)\simeq(\Cat_T(\E))_+.
\]

Next, the indexing sets of the object and morphism families of a $\overline T$-category $W$ form a finite category $PW$. Its source, target, identities, and composition are the indexing functions of the corresponding structure maps of $W$. This defines a functor
\[
P\colon\Cat_{\overline T}(\mathcal F)\to\Cat_{\mathrm f},
\]
where $\Cat_{\mathrm f}$ is the category of finite categories and functors: the index functor preserves pullbacks and sends $\overline T$ to the identity, so the $\overline T$-category laws give the ordinary category laws for $PW$. The functor $P$ has a left adjoint $Z$ that puts $\bot$ in every component indexed by a finite category $D$. A $\overline T$-functor $ZD\to W$ is uniquely specified by its indexing functor $D\to PW$. Strict initiality of $\bot$ also gives the Frobenius isomorphism $Z(PW\times D)\cong W\times ZD$ for the adjunction $Z\dashv P$. We adjoined $\bot$ to $\E$ to ensure the existence of this adjunction and isomorphism.

Let $R=[\overline X,\overline Y]$. Since $P\overline X=P\overline Y=\mathbf1$, the adjunctions give natural bijections
\[
\begin{aligned}
\Cat_{\mathrm f}(D,PR)
&\cong\Cat_{\overline T}(\mathcal F)(ZD,R)\\
&\cong\Cat_{\overline T}(\mathcal F)(\overline X\times ZD,\overline Y)\\
&\cong\Cat_{\overline T}(\mathcal F)(Z(P\overline X\times D),\overline Y)\\
&\cong\Cat_{\mathrm f}(P\overline X\times D,P\overline Y)\\
&\cong\Cat_{\mathrm f}(D,\mathbf1).
\end{aligned}
\]
Thus $PR\cong\mathbf1$ by Yoneda. Its object and morphism indexing sets are singletons, so $R\cong GR_+$ for a $T_+$-category $R_+$. Since $G$ is fully faithful and preserves finite products, $R_+$ represents $[FX,FY]$ in $\Cat_{T_+}(\E_+)$. The transpose of the projection $FX\times FY\to FY$ gives a $T_+$-functor $FY\to R_+$, so $R_+$ cannot be the added empty $T_+$-category. By the characterization above, $R_+\cong FH$ for a $T$-category $H$. Restricting its representing property along the fully faithful product-preserving functor $F$ shows that $H=[X,Y]$.
\end{proof}

\begin{theorem}\label{thm:sufficient}
  Let $\ce$ be a locally cartesian closed category and $T$ be a cartesian monad on $\ce$. If a $T$-category satisfies the GC condition, it is powerful.
\end{theorem}

\begin{proof}
This follows from Lemma~\ref{lem:family-completion}, Proposition~\ref{prop:sufficient-with-coproducts}, and Lemma~\ref{lem:family-descent}.
\end{proof}

\begin{remark}
Under the hypotheses of Theorem~\ref{thm:sufficient}, let $X$ be a $T$-category satisfying $\GC(X)$ and $Y$ be any $T$-category. Then
\[
  \N_3[X,Y]\cong(\N_3Y)^{\N_3X}\qquad\text{in }s'_T\E.
\]
Indeed, the construction leading to Proposition~\ref{prop:sufficient-with-coproducts}, applied in $\mathcal F$, identifies $\N_3[\overline X,\overline Y]$ with $(\N_3\overline Y)^{\N_3\overline X}$, and Lemma~\ref{lem:family-descent} identifies $[\overline X,\overline Y]$ with $GF[X,Y]$. Applying $GF$ degreewise gives a fully faithful functor on $3$-truncated simplicial objects for the respective monads. It commutes with the nerve and preserves products since $GF$ preserves finite limits and commutes with the monads. Thus for each $W\in s'_T\E$ we have bijections natural in $W$,
\[
\begin{aligned}
s'_T\E(W,\N_3[X,Y])
 &\cong s'_{\overline T}\cf(GFW,\N_3[\overline X,\overline Y])\\
 &\cong s'_{\overline T}\cf(\N_3\overline X\times GFW,\N_3\overline Y)\\
 &\cong s'_T\E(\N_3X\times W,\N_3Y),
\end{aligned}
\]
as required.
\end{remark}

\section{Profunctors and opcartesian composition}\label{sec:profunctors}
In this section we prove that a $T$-category $X$ satisfies the GC condition if and only if a certain binary multicell $\alpha_X$, induced by composition in $X$, is opcartesian in the virtual double category $\Prof(\E)$ of internal profunctors in $\E$. We first recall virtual double categories and describe $\Prof_T(\E)$, the virtual double category of $T$-profunctors. We then use the unary part of $X$ to construct $\alpha_X$ and prove the equivalence.

\subsection{Virtual double categories}\label{subsec:virtual-double-categories}
We collect the general structures and facts needed to work with $T$-profunctors. We follow~\cite[Sections~2, 3, 5, and~7]{cruttwell-shulman}; the definitions and results needed here are recalled below.

A \emph{virtual double category} $\mathbb V$ has a category $\mathbb V_{\mathrm v}$ of \emph{objects} and \emph{vertical morphisms}, as well as \emph{horizontal morphisms} $M\colon A\proarrow B$ between objects $A,B$ of $\mathbb V$, and \emph{multicells}. For an integer $n\geq0$, objects $A_0,\ldots,A_n,B,C$ of $\mathbb V$, a horizontal path $M_j\colon A_{j-1}\proarrow A_j$ for $1\leq j\leq n$, a horizontal morphism $H\colon B\proarrow C$, and vertical morphisms $f\colon A_0\to B$, $g\colon A_n\to C$, we write
\[
\mathbb V_{f,g}(M_1,\ldots,M_n;H)
\]
for the set of multicells from the path $(M_1,\ldots,M_n)$ to $H$ with vertical boundaries $f,g$. A multicell $\phi$ has the following shapes for positive arity and arity zero, respectively. When $n=1$, the upper path in the left diagram consists of a single arrow $M_1\colon A_0\proarrow A_1$.
\begin{equation}\label{eq:multicell-diagram}
\begin{gathered}
\begin{tikzcd}[multicell,column sep=2.5em]
A_0 \arrow[r,proarrow,"M_1"] \arrow[dd,"f"'] &
A_1 \arrow[r,proarrow] & \cdots \arrow[r,proarrow] &
A_{n-1} \arrow[r,proarrow,"M_n"] & A_n \arrow[dd,"g"]\\
& & \Downarrow\phi & &\\
B \arrow[rrrr,proarrow,"H"] & & & & C
\end{tikzcd}\\[3pt]
n\geq1
\end{gathered}
\qquad
\begin{gathered}
\begin{tikzcd}[multicell,column sep=1.5em]
& A_0 \arrow[ddl,"f"'] \arrow[ddr,"g"] &\\
& \Downarrow\phi &\\
B \arrow[rr,proarrow,"H"] & & C
\end{tikzcd}\\[3pt]
n=0
\end{gathered}
\end{equation}
For $n=0$, the horizontal source is the empty path at $A_0$, so both vertical boundaries $f\colon A_0\to B$ and $g\colon A_0\to C$ have domain $A_0$. We omit $f,g$ when both are identities. In particular, $\mathbb V(M;H)$ is the set of unary multicells from $M$ to $H$ with identity boundaries. For objects $A,B$ of $\mathbb V$, we write $\mathbb V_{A,B}$ for the category whose objects are horizontal morphisms from $A$ to $B$ and whose morphisms are unary multicells with identity vertical boundaries.

Multicells can be combined by \emph{substitution}, which is associative and unital. Unlike a double category, a virtual double category need not have horizontal composites.
For detailed definitions of virtual double categories, see \cite[Definition~2.1]{cruttwell-shulman} and \cite[Section~5.1]{leinster}; in the latter reference they are called {\em fc-multicategories.}

When $T$ is the category monad on the category of directed graphs, the $T$-categories are precisely the (small) virtual double categories
\cite[Section~5.1]{leinster}: vertices and edges of $X_0$ give objects and horizontal morphisms, and those of $X_1$ give vertical morphisms and multicells. The structure maps encode their boundaries, identities, composition of vertical morphisms, and substitution of multicells.

The restriction and collage arguments use cartesian unary multicells, whose factorization property is recalled here~\cite[Definition~7.1]{cruttwell-shulman}.
\begin{definition}\label{def:cartesian-cell}
Let $\mathbb V$ be a virtual double category. A unary multicell in $\mathbb V$ of the form
\begin{equation*}
\begin{tikzcd}[unary cell]
A \arrow[r,proarrow,"M"] \arrow[d,"f"']
  \arrow[dr,phantom,"\Downarrow\psi"{description}] & D \arrow[d,"g"]\\
B \arrow[r,proarrow,"H"] & C
\end{tikzcd}
\end{equation*}
is \emph{cartesian} if, for every integer $n\geq0$, objects $E_0,\ldots,E_n$ of $\mathbb V$, horizontal path $L_j\colon E_{j-1}\proarrow E_j$ for $1\leq j\leq n$, and vertical morphisms $h\colon E_0\to A$, $k\colon E_n\to D$, substitution into $\psi$ gives a bijection
\[
\mathbb V_{h,k}(L_1,\ldots,L_n;M)
\xrightarrow[\ \cong\ ]{\ \psi\circ(-)\ }
\mathbb V_{fh,gk}(L_1,\ldots,L_n;H).
\]
\end{definition}

We say that a cartesian multicell as in Definition~\ref{def:cartesian-cell} exhibits $M$ as a \emph{restriction} of $H$ along $f,g$. In the usual way such a restriction is unique up to isomorphism, and we denote it by $H(f,g)$; Cruttwell and Shulman denote this restriction by $H(g,f)$~\cite[Definition~7.1]{cruttwell-shulman}.

Opcartesian multicells, on the other hand, express when a horizontal path can be replaced by one horizontal morphism within a longer horizontal path~\cite[Definition~5.1 and Remark~5.8]{cruttwell-shulman}.
\begin{definition}\label{def:opcartesian-cell}
Let $\mathbb V$ be a virtual double category, $n\geq0$ be an integer, $M_j\colon A_{j-1}\proarrow A_j$ for $1\leq j\leq n$ be a horizontal path, and $H\colon A_0\proarrow A_n$ be a horizontal morphism. Consider a multicell 
\begin{equation}\label{eq:opcartesian-multicell}
\begin{tikzcd}[multicell,column sep=2.5em]
A_0 \arrow[r,proarrow,"M_1"] \arrow[dd,equal] &
A_1 \arrow[r,proarrow] & \cdots \arrow[r,proarrow] &
A_{n-1} \arrow[r,proarrow,"M_n"] & A_n \arrow[dd,equal]\\
& & \Downarrow\phi & &\\
A_0 \arrow[rrrr,proarrow,"H"] & & & & A_n
\end{tikzcd}
\end{equation}
in $\mathbb V$ with identity vertical boundaries. 
The multicell $\phi$ is \emph{opcartesian} if, for every finite horizontal path $\mathbf L$ ending at $A_0$, every finite horizontal path $\mathbf R$ starting at $A_n$, every horizontal morphism $K$, and every pair of vertical morphisms $f,g$ from the endpoints of the extended path to the endpoints of $K$, substitution with $\phi$ gives a bijection
\[
\mathbb V_{f,g}(\mathbf L,H,\mathbf R;K)
\to
\mathbb V_{f,g}(\mathbf L,M_1,\ldots,M_n,\mathbf R;K).
\]
The paths $\mathbf L,\mathbf R$ may be empty; requiring this bijection only when both are empty defines a \emph{weakly opcartesian} multicell.

If the multicell $\phi$ in~\eqref{eq:opcartesian-multicell} is opcartesian, we call $H$ a \emph{composite} of the path $(M_1,\ldots,M_n)$ and denote it by $M_1\odot\cdots\odot M_n$~\cite[Definition~5.1]{cruttwell-shulman}. 
\end{definition}

The nullary case gives horizontal units. A \emph{horizontal unit} at an object $A$ of a virtual double category $\mathbb V$ is a horizontal morphism $U_A\colon A\proarrow A$ equipped with a nullary opcartesian multicell
\[
\begin{tikzcd}[multicell,column sep=1.5em]
& A \arrow[ddl,equal] \arrow[ddr,equal] &\\
& \Downarrow\eta_A &\\
A \arrow[rr,proarrow,"U_A"] & & A.
\end{tikzcd}
\]
Definition~\ref{def:opcartesian-cell} says that substituting $\eta_A$ removes an occurrence of $U_A$ at any position in the horizontal source path, bijectively on multicells. A virtual double category is \emph{unital} if it has a horizontal unit at every object, and it is a \emph{virtual equipment} if it has all horizontal units and all restrictions~\cite[Definitions~5.1 and~7.6]{cruttwell-shulman}.

A pseudo double category can be described as a virtual double category with a chosen opcartesian multicell for each finite horizontal path, including the empty path at each object.
The horizontal targets of these opcartesian multicells give the horizontal composites and units, and their universal properties give the coherence isomorphisms.

We recall the construction of horizontal monads and bimodules in a virtual double category. The following is an outline; the full axioms are given in~\cite[Definition~2.8]{cruttwell-shulman} and~\cite[Definition~5.3.1]{leinster}.
\begin{definition}\label{def:mod-construction}
Let $\mathbb V$ be a virtual double category. The virtual double category $\mathbb{M}\mathbf{od}(\mathbb V)$ has the following data.

Its objects are \emph{horizontal monads}. A horizontal monad at an object $A$ of $\mathbb V$ consists of a horizontal morphism $S\colon A\proarrow A$ and two multicells
\[
\begin{tikzcd}[multicell,column sep=2.5em]
A \arrow[r,proarrow,"S"] \arrow[dd,equal] &
A \arrow[r,proarrow,"S"] & A \arrow[dd,equal]\\
& \Downarrow\mu &\\
A \arrow[rr,proarrow,"S"] & & A
\end{tikzcd}
\qquad
\begin{tikzcd}[multicell,column sep=1.5em]
& A \arrow[ddl,equal] \arrow[ddr,equal] &\\
& \Downarrow\eta &\\
A \arrow[rr,proarrow,"S"] & & A
\end{tikzcd}
\]
with identity vertical boundaries.
The multicells $\mu$ and $\eta$ are the multiplication and unit, respectively, and satisfy the associativity and identity laws.

Its vertical morphisms are morphisms of horizontal monads. A morphism $(f,\overline f)\colon(A,S)\to(B,R)$ consists of a vertical morphism $f\colon A\to B$ in $\mathbb V$ and a unary multicell $\overline f\in\mathbb V_{f,f}(S;R)$ preserving multiplication and unit.

Its horizontal morphisms are \emph{bimodules}. A bimodule from $(A,S)$ to $(B,R)$ consists of a horizontal morphism $M\colon A\proarrow B$ and two multicells
\[
\begin{tikzcd}[multicell,column sep=2.5em]
A \arrow[r,proarrow,"S"] \arrow[dd,equal] &
A \arrow[r,proarrow,"M"] & B \arrow[dd,equal]\\
& \Downarrow\lambda_M &\\
A \arrow[rr,proarrow,"M"] & & B
\end{tikzcd}
\qquad
\begin{tikzcd}[multicell,column sep=2.5em]
A \arrow[r,proarrow,"M"] \arrow[dd,equal] &
B \arrow[r,proarrow,"R"] & B \arrow[dd,equal]\\
& \Downarrow\rho_M &\\
A \arrow[rr,proarrow,"M"] & & B
\end{tikzcd}
\]
with identity vertical boundaries.
The multicells $\lambda_M$ and $\rho_M$ are the left $S$-action and right $R$-action, respectively. Both actions are unital and associative, and they commute.

Multicells in $\mathbb{M}\mathbf{od}(\mathbb V)$ are multicells in $\mathbb V$ compatible with the bimodule actions. We describe these conditions first for a binary multicell:
\[
\begin{tikzcd}[multicell,column sep=2.5em]
(A_0,S_0) \arrow[r,proarrow,"M_1"] \arrow[dd,"{(f,\overline f)}"'] &
(A_1,S_1) \arrow[r,proarrow,"M_2"] & (A_2,S_2) \arrow[dd,"{(g,\overline g)}"]\\
& \Downarrow\alpha &\\
(B,R) \arrow[rr,proarrow,"H"] & & (C,Q).
\end{tikzcd}
\]
The underlying multicell $\alpha\in\mathbb V_{f,g}(M_1,M_2;H)$ must respect the two outer actions:
\begin{equation}\label{eq:mod-external-actions}
\alpha\circ(\lambda_{M_1},1_{M_2})
=\lambda_H\circ(\overline f,\alpha),
\qquad
\alpha\circ(1_{M_1},\rho_{M_2})
=\rho_H\circ(\alpha,\overline g).
\end{equation}
It must also be compatible with the two actions of the intermediate horizontal monad $S_1$:
\begin{equation}\label{eq:mod-binary-compatibility}
\alpha\circ(\rho_{M_1},1_{M_2})
=\alpha\circ(1_{M_1},\lambda_{M_2}).
\end{equation}
For a nonempty horizontal path $(M_1,\ldots,M_n)$, impose the outer action equations at $M_1$ and $M_n$ and the intermediate action equation for each adjacent pair $M_j,M_{j+1}$, using identity multicells at the remaining positions.
For a unary multicell this leaves just the two outer action equations. For a nullary multicell at $(A_0,S_0)$ with boundaries $(f,\overline f)$ and $(g,\overline g)$, the required equation is
\begin{equation}\label{eq:mod-nullary-compatibility}
\lambda_H\circ(\overline f,\alpha)
=\rho_H\circ(\alpha,\overline g).
\end{equation}
Both sides of this equation are unary multicells in $\mathbb V_{f,g}(S_0;H)$. Identity multicells and substitution in $\mathbb{M}\mathbf{od}(\mathbb V)$ are inherited from $\mathbb V$.
\end{definition}

A virtual double functor consists of a functor on the vertical categories and maps on horizontal morphisms and multicells preserving boundaries, identity multicells, and substitution.

The following facts provide the units, restrictions, and discrete objects used in our application.
\begin{proposition}[{\cite[Propositions~5.5, 5.14, and~7.4]{cruttwell-shulman}}]\label{prop:mod-structure}
Let $\mathbb V$ be a virtual double category. Then $\mathbb{M}\mathbf{od}(\mathbb V)$ is unital: for a horizontal monad $(A,S)$, its horizontal unit is $S$ with both actions given by multiplication, and its nullary opcartesian multicell is the unit of the horizontal monad $(A,S)$. If $\mathbb V$ has restrictions, then so does $\mathbb{M}\mathbf{od}(\mathbb V)$. If $\mathbb V$ is unital, then there is a virtual double functor
\[
D\colon\mathbb V\to\mathbb{M}\mathbf{od}(\mathbb V)
\]
sending an object $A$ to the horizontal monad $U_A$ and equipping a horizontal morphism $M\colon A\proarrow B$ with its unique $U_A$- and $U_B$-actions.
\end{proposition}

\subsection{\texorpdfstring{$T$}{T}-spans and \texorpdfstring{$T$}{T}-profunctors}\label{subsec:modules}
Throughout this subsection, let $\E$ be a category with pullbacks and $T$ be a cartesian monad on $\E$.
The $T$-spans of Subsection~\ref{subsec:tcat} form a virtual double category, denoted by $\VSpan_T(\E)$. Its objects are objects of $\E$, its vertical morphisms are morphisms of $\E$, and its horizontal morphisms are $T$-spans. 
$\VSpan_T(\E)$ is a pseudo double category whose horizontal bicategory is $\Span_T(\E)$, the bicategory used in Definition~\ref{def:tcat}. When it seems important to make the distinction, we write $\lvert M\rvert$ for the apex in $\E$ of a $T$-span $M$; we use the same notation for ordinary spans and for the $T$-profunctors and internal profunctors introduced below.

A multicell $\phi$ of arity $n\geq0$ in $\VSpan_T(\E)$ of the form
\[
\begin{tikzcd}[multicell,column sep=2.5em]
A_0 \arrow[r,proarrow,"M_1"] \arrow[dd,"f"'] &
A_1 \arrow[r,proarrow] & \cdots \arrow[r,proarrow] &
A_{n-1} \arrow[r,proarrow,"M_n"] & A_n \arrow[dd,"g"]\\
& & \Downarrow\phi & &\\
B \arrow[rrrr,proarrow,"H"] & & & & C
\end{tikzcd}
\]
is a morphism $\phi$ in $\E$ as in the following commutative diagram:
\[
\begin{tikzcd}[column sep=normal,row sep=normal]
TA_0 \arrow[d,"Tf"'] & \lvert P\rvert \arrow[l,"s_P"'] \arrow[r,"t_P"] \arrow[d,"\phi"] & A_n \arrow[d,"g"]\\
TB & \lvert H\rvert \arrow[l,"s_H"'] \arrow[r,"t_H"] & C,
\end{tikzcd}
\]
where $P=M_1\odot_T \cdots\odot_T M_n$ is the composite of the upper path. For $n=0$, this composite is the identity $T$-span $I_{A_0}=(TA_0\xleftarrow{iA_0}A_0\xrightarrow{1_{A_0}}A_0)$.

For substitution of multicells in $\VSpan_T(\E)$, we refer to the horizontal Kleisli construction of Cruttwell and Shulman~\cite[Definition~4.1]{cruttwell-shulman}, with the horizontal direction reversed: in their construction for the monad on $\VSpan(\E)$ induced by $T$~\cite[Example~A.10]{cruttwell-shulman}, a horizontal morphism from $A$ to $B$ is a span $A\leftarrow |M|\to TB$, whereas in our convention it is a span $TA\leftarrow |M|\to B$. The horizontal unit at an object $A$ of $\E$ is $I_A$.

Applying Definition~\ref{def:mod-construction} gives
\[
\Prof_T(\E)=\mathbb{M}\mathbf{od}(\VSpan_T(\E)),
\]
whose objects and vertical morphisms are $T$-categories and $T$-functors. We now describe its horizontal morphisms explicitly. The structure maps of $T$-categories retain the notation of Subsection~\ref{subsec:tcat}; superscripts specify the $T$-category in question when necessary.

We use the same arrow notation $\proarrow$ for $T$-spans and $T$-profunctors.
For $T$-categories $A,B$, a \emph{$T$-profunctor} $M\colon A\proarrow B$ consists of a $T$-span $M\colon A_0\proarrow B_0$ with actions
\[
\lambda_M\colon A_1\odot_T M\to M,\qquad
\rho_M\colon M\odot_T B_1\to M,
\]
which are maps of $T$-spans and satisfy the identity laws, are associative, and commute:
\begin{gather*}
\lambda_M(s_0^A\odot_T 1)=1,\qquad\rho_M(1\odot_T s_0^B)=1,\\
\lambda_M(1\odot_T \lambda_M)=\lambda_M(d_1^A\odot_T 1),\qquad
\rho_M(1\odot_T d_1^B)=\rho_M(\rho_M\odot_T 1),\\
\lambda_M(1\odot_T \rho_M)=\rho_M(\lambda_M\odot_T 1).
\end{gather*}
For $T$-profunctors $M,N\colon A\proarrow B$, a \emph{$T$-profunctor map} $\theta\colon M\to N$ is given by a morphism $\theta\colon\lvert M\rvert\to\lvert N\rvert$ in $\E$ preserving the endpoint maps and both actions. These are the unary multicells with identity boundaries, and hence the morphisms of $\Prof_T(\E)_{A,B}$ in the notation of Subsection~\ref{subsec:virtual-double-categories}.

The notation $\odot_T$ always refers to the composition of $T$-spans.
Composites of $T$-profunctors are not assumed to exist, and when they do exist they are not in general given by composition of the underlying $T$-spans.

Proposition~\ref{prop:mod-structure} supplies the horizontal units in $\Prof_T(\E)$. For a $T$-category $A$, the unit $U_A\colon A\proarrow A$ has underlying $T$-span $A_1\colon A_0\proarrow A_0$, with both actions given by $d_1\colon A_2\to A_1$ and nullary opcartesian multicell $s_0\colon A_0\to A_1$.

The unit-assignment virtual double functor $D\colon\VSpan_T(\E)\to\Prof_T(\E)$ of Proposition~\ref{prop:mod-structure} gives the \emph{discrete $T$-category} $DE$ on an object $E$ of $\E$: its object of objects and object of morphisms are both $E$, its source is $iE$, and its target and identity are $1_E$. Its composition is the unitor $I_E\odot_T I_E\cong I_E$.

The virtual double category $\VSpan_T(\E)$ has restrictions: given vertical morphisms $u,v$ into the source and target objects of a $T$-span, respectively, pulling back its legs along $Tu$ and $v$ gives a cartesian multicell in the sense of Definition~\ref{def:cartesian-cell}. By Proposition~\ref{prop:mod-structure}, $\Prof_T(\E)$ therefore also has restrictions.

To compute such a restriction, let $H\colon B\proarrow C$ be a $T$-profunctor and $f\colon A\to B$, $g\colon D\to C$ be $T$-functors. The apex of the restriction $H(f,g)\colon A\proarrow D$ is the limit of the diagram
\begin{equation}\label{eq:tprofunctor-restriction}
\begin{tikzcd}[column sep=normal]
TA_0 \arrow[r,"Tf_0"] & TB_0 & \lvert H\rvert \arrow[l,"s_H"'] \arrow[r,"t_H"] & C_0 & D_0 \arrow[l,"g_0"']
\end{tikzcd}
\end{equation}
in $\E$. The projections to $TA_0$ and $D_0$ are the source and target maps of $H(f,g)$, respectively. The actions are induced by those of $H$ via $f$ and $g$. The cartesian multicell exhibiting this restriction has vertical boundaries $f,g$ and is given by the projection $\pi_H\colon\lvert H(f,g)\rvert\to\lvert H\rvert$. Indeed, given a multicell with target $H$ and vertical boundaries $fh,gk$, the limit property gives a unique factorization of its underlying morphism through $\pi_H$ with boundaries $h,k$. The induced actions ensure that this factor satisfies the action equations \eqref{eq:mod-external-actions}--\eqref{eq:mod-nullary-compatibility}, including the nullary condition. In particular, for any $T$-profunctor $M\colon A\proarrow D$,
\[
\Prof_T(\E)_{A,D}(M,H(f,g))\cong\Prof_T(\E)_{f,g}(M;H).
\]
These restrictions and horizontal units make $\Prof_T(\E)$ a virtual equipment.

An important case is the restriction of the horizontal unit $U_K\colon K\proarrow K$ at a $T$-category $K$ along a $T$-functor $j\colon B\to K$. We call $U_K(1_K,j)\colon K\proarrow B$ the \emph{representable $T$-profunctor associated with $j$}. It restricts the target of $U_K$ along $j$, and its underlying object is given by the pullback square
\[
\begin{tikzcd}[column sep=normal,row sep=normal]
\lvert U_K(1_K,j)\rvert \arrow[d] \arrow[r] \arrow[rd,phantom,"\lrcorner"{description},very near start] & B_0 \arrow[d,"j_0"] \\
K_1 \arrow[r,"d_0"] & K_0.
\end{tikzcd}
\]
Its actions are induced by composition in $K$ and the $T$-functor $j$.

\subsection{The unary part and its associated internal profunctor}\label{subsec:unary}
Throughout this subsection, let $\E$ be a category with pullbacks and $T$ be a cartesian monad on $\E$.
For the identity monad, Definition~\ref{def:mod-construction} gives $\Prof(\E)$, the virtual equipment of internal categories and internal profunctors in $\E$. Composition of ordinary spans in $\E$ is denoted by $\odot$. To interpret composition in a $T$-category $X$ as a multicell of $\Prof(\E)$, we first form its \emph{unary part} $X^u$. 
\begin{lemma}\label{lem:unary}
Let $\E$ be a category with pullbacks, $T$ be a cartesian monad on $\E$, and $X$ be a $T$-category. Then the object $X_1^u$ and projections in the pullback
\begin{equation}\label{eq:unary-pullback}
\begin{tikzcd}[column sep=normal,row sep=normal]
X_1^u \arrow[d,"j"'] \arrow[r,"d_1^u"] \arrow[rd,phantom,"\lrcorner"{description},very near start] & X_0 \arrow[d,"iX_0"] \\
X_1 \arrow[r,"d_1"] & TX_0
\end{tikzcd}
\end{equation}
define an internal category $X^u$ in $\E$ with object of objects $X_0$, object of morphisms $X_1^u$, source $d_1^u$, and target $d_0^u=d_0j$.
\end{lemma}
\begin{proof}
Apply the change-of-shape construction of Leinster~\cite[Section~6.7]{leinster} to the cartesian lax map of monads $(1_\E,i)\colon(\E,T)\to(\E,1_\E)$. The resulting internal category has the object of morphisms, source, and target specified in the statement.
\end{proof}
We call a $T$-category $X$ \emph{unary} if its source $d_1\colon X_1\to TX_0$ factors through $iX_0\colon X_0\to TX_0$. The cartesian naturality square of $i$ at $iX_0$ exhibits $iX_0$ as a pullback of the split monomorphism $iTX_0$, so $iX_0$ is monic. Consequently, $X$ is unary if and only if the projection $j\colon X_1^u\to X_1$ is an isomorphism. Taking unary parts and regarding internal categories as $T$-categories via $i$ are mutually inverse constructions up to isomorphism, so we may identify unary $T$-categories with internal categories in $\E$; see \cite[Propositions~6.1 and~7.6]{bourn}.

Since $T$ preserves pullbacks, it acts on internal categories and internal profunctors by applying $T$ to their objects and structure maps; in particular it sends the unary part $X^u$ of a $T$-category $X$ to an internal category $TX^u$.
The object of morphisms $X_1$ of a $T$-category $X$ defines an internal profunctor
$M_X\colon TX^u\proarrow X^u$
with source map $d_1\colon X_1\to TX_0$ and target map $d_0\colon X_1\to X_0$. Its left and right actions are the vertical composites in the first and second diagrams below, respectively. The maps into $X_2$ are induced by its defining pullback \eqref{eq:tcat-composition-pullback}:
\begin{equation}\label{eq:unary-profunctor-actions}
\begin{gathered}
\begin{tikzcd}[column sep=1.1em,row sep=normal]
& \lvert TX_1^u\odot M_X\rvert \arrow[d,equal] & \\[-1.1em]
TX_1^u \arrow[d,"Tj"'] & TX_1^u\times_{Td_0^u,TX_0,d_1}X_1 \arrow[l,"\pi_1"'] \arrow[r,"\pi_2"] \arrow[d,dashed] & X_1 \arrow[d,equal]\\
TX_1 & X_2 \arrow[l,"d_2"'] \arrow[r,"d_0"] \arrow[d,"d_1"] & X_1\\
& X_1 &
\end{tikzcd}
\qquad
\begin{tikzcd}[column sep=1.1em,row sep=normal]
& \lvert M_X\odot X_1^u\rvert \arrow[d,equal] & \\[-1.1em]
X_1 \arrow[d,"iX_1"'] & X_1\times_{d_0,X_0,d_1^u}X_1^u \arrow[l,"\pi_1"'] \arrow[r,"\pi_2"] \arrow[d,dashed] & X_1^u \arrow[d,"j"]\\
TX_1 & X_2 \arrow[l,"d_2"'] \arrow[r,"d_0"] \arrow[d,"d_1"] & X_1\\
& X_1. &
\end{tikzcd}
\end{gathered}
\end{equation}
The first induced map uses $d_0^u=d_0j$; the second uses $d_1j=iX_0.d_1^u$ and naturality of $i$.
The $T$-category laws of $X$ give the internal profunctor action laws.
Applying $T$ to this construction gives the internal profunctor $TM_X\colon T^2X^u\proarrow TX^u$ used below.

The natural transformation $m$ gives an internal functor $mX^u\colon T^2X^u\to TX^u$. Put
\[
Q_X=M_X(mX^u,1_{X^u})\colon T^2X^u\proarrow X^u.
\]
The underlying object of $Q_X$ is
\[
\lvert Q_X\rvert=X_1\times_{d_1,TX_0,mX_0}T^2X_0.
\]
Since $a_1=d_1\colon X_1\to TX_0$, this is the last object of the GC cofork~\eqref{eq:gc-without-terminal}. Composition in $X$ determines the binary multicell
\begin{equation}\label{eq:alpha}
\begin{tikzcd}[multicell]
T^2X^u \arrow[r,proarrow,"TM_X"] \arrow[dd,equal] &
TX^u \arrow[r,proarrow,"M_X"] & X^u \arrow[dd,equal]\\
& \Downarrow\alpha_X &\\
T^2X^u \arrow[rr,proarrow,"Q_X"] & & X^u
\end{tikzcd}
\end{equation}
with identity boundaries. Note that the underlying ordinary span composite $TM_X\odot M_X$ has apex $X_2$. The underlying map of $\alpha_X$ is $\langle d_1,a_2\rangle$ in \eqref{eq:gc-without-terminal}, where $d_1\colon X_2\to X_1$ is composition. Equations~\eqref{eq:mod-external-actions} and~\eqref{eq:mod-binary-compatibility} for $\alpha_X$ follow by restricting associativity of $d_1$ to the unary factors.\footnote{The construction above is the specialization of \cite[Theorem~8.7]{cruttwell-shulman} to the virtual double monad on $\VSpan(\E)$ induced by $T$, with horizontal directions reversed. In their terminology, $X$ corresponds to a normalized $T$-monoid on $X^u$ in $\Prof(\E)$, whose underlying internal profunctor is $M_X$. The normalization condition says that its unit multicell is cartesian, which here is expressed by the pullback~\eqref{eq:unary-pullback}.}
In particular, \eqref{eq:mod-binary-compatibility} says that $\alpha_X$ equalizes the maps induced by the right $TX^u$-action on $TM_X$ and the left $TX^u$-action on $M_X$. The following lemma identifies the resulting cofork with the GC cofork~\eqref{eq:gc-without-terminal}.

\begin{lemma}\label{lem:action-fork}
Let $\E$ be a category with pullbacks, $T$ be a cartesian monad on $\E$, and $X$ be a $T$-category. The $TX^u$-actions on $TM_X$ and $M_X$ induce the following cofork in $\E$:
\[
\begin{tikzcd}[cofork]
\lvert TM_X\odot U_{TX^u}\odot M_X\rvert
\arrow[r,cofork upper,"{\rho_{TM_X}\odot 1_{M_X}}"]
\arrow[r,cofork lower,"{1_{TM_X}\odot \lambda_{M_X}}"']
& \lvert TM_X\odot M_X\rvert\arrow[r,"\alpha_X"]&\lvert Q_X\rvert
\end{tikzcd}
\]
which is isomorphic to the GC cofork~\eqref{eq:gc-without-terminal}.
\end{lemma}
\begin{proof}
  The identifications $\lvert TM_X\odot M_X\rvert\cong X_2$ and $\lvert Q_X\rvert\cong X_1\x_{a_1,TX_0,mX_0}T^2X_0$, under which $\alpha_X$ corresponds to $\langle d_1,a_2\rangle$, were established above. It remains to identify the two parallel morphisms and their domain.

  Since $i$ is cartesian and $T$ preserves pullbacks, $Ti$ is cartesian. Thus $\lvert TM_X\odot U_{TX^u}\odot M_X\rvert$ is given by the limit of the diagram
  \[
    \begin{tikzcd}
      & T^2X_1 \ar[dl,"T^2d_1" '] \ar[dr,"T^2d_0" '] && TX^u_1 \ar[dl,"{(TiX_0)Td^u_1}" '] \ar[dr,"Td^u_0"] && X_1 \ar[dl,"d_1" '] \ar[dr,"d_0"] \\
      T^3X_0 && T^2X_0 && TX_0 && X_0.
    \end{tikzcd}
    \]
    If we were to replace the middle span involving $TX^u_1$ with $T^2X_0\xleftarrow{Td_1}TX_1\xrightarrow{Td_0}TX_0$, the resulting diagram would have limit $X_3=\lvert X_1\odot_T X_1\odot_T X_1\rvert$, and the projection to $TX_1$ would be given by the composite $d_2d_0\colon X_3\to TX_1$.
    Thus the limit can equally be calculated as that of the first diagram below, in which  the square is a pullback by~\eqref{eq:unary-pullback} and preservation of pullbacks by $T$.
  \[
    \begin{gathered}
      \begin{tikzcd}
        & & TX^u_1 \dar["Tj"'] \rar["Td^u_1"] \arrow[rd,phantom,"\lrcorner"{description},very near start] & TX_0 \dar["TiX_0"] \\
        X_3 \rar["d_0"] & X_2 \rar["d_2"] & TX_1 \rar["Td_1"] & T^2X_0
      \end{tikzcd}
      \quad
      \begin{tikzcd}
        X_3 \dar["d_0"'] \rar["d_3"'] \ar[rrr,bend left=20,"a_3"'] &
        TX_2 \rar["Td_2"'] \dar["Td_0"] &
        T^2X_1 \rar["T^2d_1"'] \dar["T^2d_0"] & T^3X_0 \\
        X_2 \rar["d_2"] & TX_1 \rar["Td_1"] & T^2X_0 &
      \end{tikzcd}
    \end{gathered}
  \]
  Since the second diagram commutes and $Ti$ is cartesian with respect to $d_0\colon X_1\to X_0$ and $d_1\colon X_1\to TX_0$, this limit is the pullback $X_3\times_{a_3,T^3X_0,TiTX_0}T^2X_0$ in the GC cofork~\eqref{eq:gc-without-terminal}. Under this identification, the action maps in \eqref{eq:unary-profunctor-actions} and the partial compositions in \eqref{eq:partial-compositions} give $\rho_{TM_X}\odot 1_{M_X}=d_1\pi_1$ and $1_{TM_X}\odot \lambda_{M_X}=d_2\pi_1$.
\end{proof}

\begin{definition}\label{def:opc}
Let $\E$ be a category with pullbacks, $T$ be a cartesian monad on $\E$, and $X$ be a $T$-category. The condition $\Opc(X)$ asserts that $\alpha_X$ in \eqref{eq:alpha} is opcartesian in $\Prof(\E)$ in the sense of Definition~\ref{def:opcartesian-cell}.
\end{definition}
In other words, $\Opc(X)$ says that $\alpha_X$ exhibits $Q_X$ as a composite of the path $(TM_X,M_X)$ in $\Prof(\E)$.\footnote{Under the representability hypothesis on $M_X$ in condition~(i) of \cite[Corollary~9.4]{cruttwell-shulman}, $\Opc(X)$ is equivalent to condition~(ii), the invertibility of the induced multiplication $2$-cell.}

For the next lemma, we recall a monadic description of bimodules in a pseudo double category.

\begin{remark}\label{rem:bimodule-action-monad}
Suppose that $\mathbb V$ is a pseudo double category, that is, a virtual double category with composites for all finite horizontal paths. Let $S\colon A\proarrow A$ and $R\colon B\proarrow B$ be horizontal monads. In this remark, $\odot$ denotes horizontal composition in $\mathbb V$. These horizontal monads define an endofunctor
\[
K\colon\mathbb V_{A,B}\to\mathbb V_{A,B},\qquad K(M)=S\odot M\odot R.
\]
$K$ has a monad structure given by
\[
\begin{aligned}
M&\cong U_A\odot M\odot U_B
\xrightarrow{\eta_S\odot 1_M\odot \eta_R}S\odot M\odot R=K(M),\\
K^2(M)&\cong(S\odot S)\odot M\odot (R\odot R)
\xrightarrow{\mu_S\odot 1_M\odot \mu_R}S\odot M\odot R=K(M).
\end{aligned}
\]
The Eilenberg--Moore algebras of $K$ are precisely the bimodules from $(A,S)$ to $(B,R)$, with actions
\[
\lambda_M\colon S\odot M\to M,\qquad
\rho_M\colon M\odot R\to M.
\]
Indeed, the algebra structure map $K(M)\to M$ is the common composite
\[
\rho_M(\lambda_M\odot 1_R)
=\lambda_M(1_S\odot \rho_M).
\]
The individual actions are recovered by inserting the unit of the unused horizontal monad. The algebra laws are equivalent to the two action laws and their commutation, and algebra morphisms are exactly bimodule maps with identity vertical boundaries.
\end{remark}

The following lemma will be used in Subsection~\ref{subsec:gc-opc} and Section~\ref{sec:necessity}.
\begin{lemma}\label{lem:cofree-forgetful}
Let $\E$ be a locally cartesian closed category, $T$ be a cartesian monad on $\E$, and $A,C$ be $T$-categories with $C$ unary. The functor $U\colon \Prof_T(\E)_{A,C} \to \E/(TA_0\times C_0)$,
mapping each $T$-profunctor $M\colon A\proarrow C$ to $\langle s_M,t_M\rangle\colon |M| \to TA_0\times C_0$, has a right adjoint.
Consequently, the composite functor
\[
\Prof_T(\E)_{A,C}\xrightarrow{U}\E/(TA_0\times C_0)\xrightarrow{\operatorname{dom}}\E
\]
mapping $M\colon A\proarrow C$ to $|M|$
also has a right adjoint, and hence preserves existing coequalizers.
\end{lemma}
\begin{proof}
The virtual double category $\VSpan_T(\E)$ has composites for all finite horizontal paths, thus is a pseudo double category. Applying Remark~\ref{rem:bimodule-action-monad} to its horizontal monads $A$ and $C$ gives a monad $K$ on
$\VSpan_T(\E)_{A_0,C_0}\simeq\E/(TA_0\times C_0)$,
whose Eilenberg--Moore algebras are precisely the $T$-profunctors from $A$ to $C$, with $U$ as the monadic forgetful functor.
We construct a right adjoint $G$ to the underlying functor of $K$. The mates of the unit and multiplication of $K$ give $G$ a comonad structure by \cite[Proposition~3.1]{EilenbergMoore-Triples} whose category of coalgebras is the category of algebras of $K$, and so $U$ is also comonadic and in particular has a right adjoint by \cite[Proposition~3.3]{EilenbergMoore-Triples}.

Let $\langle s,t\rangle\colon Z\to TA_0\times C_0$ be an object of $\E/(TA_0\times C_0)$. Regard $Z$ as a $T$-span from $A_0$ to $C_0$. Since $C$ is unary, write $d_1^C=iC_0.d'_1$ with $d'_1\colon C_1\to C_0$. By the definition of composition of $T$-spans and preservation of pullbacks by $T$, the apex of $KZ=A_1\odot_T Z\odot_T C_1$ is the limit of the solid part of the diagram
\[
  \begin{tikzcd}[column sep=normal]
    &&& C_1 \ar[d,"d'_1" '] \ar[dd,bend left=30,"d_1"] \\
    && Z \rar[dashed,"t"] \ar[dl,dashed,"s" '] \dar[dashed,"iZ"'] & C_0 \dar["iC_0" '] \\
    TA_1 \rar[dashed,"Td_0"] \dar[dashed,"iTA_1"'] & TA_0 \ar[dr,dashed,"iTA_0"] & TZ \rar["Tt"] \dar["Ts"] & TC_0  \\
    T^2A_1 \ar[rr,"T^2d_0"] && T^2A_0.
  \end{tikzcd}
\]
The cartesian naturality squares of $i$ at $t$ and $Td_0$ identify this limit with the limit of
\[
TA_1\xrightarrow{Td_0}TA_0\xleftarrow{s}Z\xrightarrow{t}C_0\xleftarrow{d'_1}C_1.
\]
Thus the functor part of the monad $K$ is given by the composite
\[
  \begin{tikzcd}[column sep=2cm]
    \ce/(TA_0\x C_0) \rar["{(Td_0\x d'_1)^{*}}"] & \ce/(TA_1\x C_1) \rar["\Sigma_{mA_0.Td_1\x d_0}"]  & \ce/(TA_0\x C_0)
  \end{tikzcd}
\]
which has a right adjoint $\Pi_{Td_0\x d'_1}(mA_0.Td_1\x d_0)^{*}$ since $\ce$ is locally cartesian closed.
Finally, $\operatorname{dom}\colon\E/(TA_0\times C_0)\to\E$ has the right adjoint
$(TA_0\times C_0)\times(-)\colon\E\to\E/(TA_0\times C_0)$.
\end{proof}

\subsection{The GC condition as opcartesian composition}\label{subsec:gc-opc}
Throughout this subsection, let $\E$ be a locally cartesian closed category and $T$ be a cartesian monad on $\E$.
We prove $\GC(X)\iff\Opc(X)$ for a $T$-category $X$ by applying the following lemma to $\alpha_X$. The forward implication uses stability of coequalizers under pullback in $\E$. For the converse, we apply Lemma~\ref{lem:cofree-forgetful} to the identity monad to pass from a coequalizer of internal profunctors to a coequalizer in $\E$. Recall that $\odot$ denotes composition of ordinary spans in $\E$.

\begin{lemma}\label{lem:selected-opcartesian}
Let $\E$ be a locally cartesian closed category and
\[
\begin{tikzcd}[multicell]
A \arrow[r,proarrow,"M"] \arrow[dd,equal] & B \arrow[r,proarrow,"N"] & C \arrow[dd,equal]\\
& \Downarrow\alpha &\\
A \arrow[rr,proarrow,"Q"] & & C
\end{tikzcd}
\]
be a binary multicell with identity boundaries in $\Prof(\E)$.
Write $\alpha\colon\lvert M\odot N\rvert\to\lvert Q\rvert$ also for its underlying map. Consider the diagram
\begin{equation}\label{eq:selected-stable-cofork}
\begin{tikzcd}[cofork]
\lvert M\odot U_B\odot N\rvert\arrow[r,cofork upper,"\rho_M\odot 1_N"]\arrow[r,cofork lower,"1_M\odot \lambda_N"']&
\lvert M\odot N\rvert\arrow[r,"\alpha"]&\lvert Q\rvert,
\end{tikzcd}
\end{equation}
which is a cofork by~\eqref{eq:mod-binary-compatibility}.
Then the following are equivalent:
\begin{enumerate}\renewcommand{\labelenumi}{\textup{(\arabic{enumi})}}
\item the cofork \eqref{eq:selected-stable-cofork} is a coequalizer in $\E$;
\item $\alpha$ is opcartesian in $\Prof(\E)$;
\item $\alpha$ is weakly opcartesian in $\Prof(\E)$.
\end{enumerate}
\end{lemma}
\begin{proof}
Suppose first that \eqref{eq:selected-stable-cofork} is a coequalizer in $\E$. 
Fix finite profunctor strings $\mathbf L$ before $(M,N)$ and $\mathbf R$ after it. Let $L,R$ denote their underlying composite spans; an empty string contributes an identity span. For a span $V\colon A_0\proarrow C_0$ with the same endpoints as $Q$, put $F(V)=L\odot V\odot R$. For every morphism of spans $V\to Q$, the pullback universal property gives
\begin{equation}\label{eq:contextual-pullback}
\lvert F(V)\rvert\cong\lvert V\rvert\times_{\lvert Q\rvert}\lvert F(Q)\rvert.
\end{equation}
Indeed, the pullbacks composing $V$ with $L$ and $R$ use only the endpoints of $V$, which the map $V\to Q$ preserves. Consequently
\[
\begin{tikzcd}[cofork]
\lvert F(M\odot U_B\odot N)\rvert\arrow[r,cofork upper,"F(\rho_M\odot 1_N)"]\arrow[r,cofork lower,"F(1_M\odot \lambda_N)"']&
\lvert F(M\odot N)\rvert\arrow[r,"F(\alpha)"]&\lvert F(Q)\rvert
\end{tikzcd}
\]
is a coequalizer in $\E$ since $\E$ is locally cartesian closed.

Let $\beta$ be a multicell from the path $(\mathbf L,M,N,\mathbf R)$ to $H$ with arbitrary vertical boundaries $f,g$. Factor it through the restriction $H(f,g)$, to obtain a multicell with identity vertical boundaries. The underlying map $b\colon\lvert F(M\odot N)\rvert\to\lvert H(f,g)\rvert$ equalizes $F(\rho_M\odot 1_N)$ and $F(1_M\odot \lambda_N)$ by compatibility of $\beta$ with the intermediate internal category $B$, as in \eqref{eq:mod-binary-compatibility}. Hence there is a unique morphism $\overline b\colon\lvert F(Q)\rvert\to\lvert H(f,g)\rvert$ with $\overline bF(\alpha)=b$. Its endpoint equations follow by cancelling the epimorphism $F(\alpha)$.

For each remaining compatibility equation, insert the relevant internal category's horizontal unit into the context. Formula \eqref{eq:contextual-pullback} again supplies an epimorphism induced by $\alpha$. After precomposition, outer action equations reduce to equivariance of $\beta$ and compatibility equations within $\mathbf L,\mathbf R$ reduce to the corresponding equations for $\beta$. Finally for an action at $A$ or $C$, equivariance of $\alpha$ first moves the action through $\alpha$, and compatibility of $\beta$ with the intermediate actions identifies the results. Cancellation proves all these equations. The compatibility condition at $B$ was exactly the coequalizer relation. Thus $\overline b$ is the unique multicell factor; composing with the restriction multicell restores $f,g$. This proves (1)$\implies$(2), and empty contexts give (2)$\implies$(3).

For the converse, regard \eqref{eq:selected-stable-cofork} as a cofork in $\Prof(\E)_{A,C}$. On both $M\odot U_B\odot N$ and $M\odot N$, let $A$ act on the $M$ factor and $C$ on the $N$ factor. These actions make both spans into internal profunctors from $A$ to $C$, and all three maps in the cofork preserve the actions.
Weak opcartesianness says that $\alpha$ is their coequalizer in $\Prof(\E)_{A,C}$: a map $M\odot N\to S$ of internal profunctors satisfies the specialization of \eqref{eq:mod-binary-compatibility} at $B$ exactly when it equalizes $\rho_M\odot 1_N$ and $1_M\odot \lambda_N$.
Now apply Lemma~\ref{lem:cofree-forgetful} to the identity monad on $\E$ and note that every internal category is unary; thus
the underlying-object functor $\Prof(\E)_{A,C}\to\E$ preserves the specified coequalizer. This proves (3)$\implies$(1).
\end{proof}

\begin{proposition}\label{prop:gc-opc}
For a cartesian monad $T$ on a locally cartesian closed category $\E$ and a $T$-category $X$, the GC condition $\GC(X)$ is equivalent to $\Opc(X)$.
\end{proposition}
\begin{proof}
  Apply Lemma~\ref{lem:selected-opcartesian} to $\alpha_X$.
  Lemma~\ref{lem:action-fork} identifies its underlying cofork, including both parallel maps, with the GC cofork \eqref{eq:gc-without-terminal}.
\end{proof}

\section{Collages of $T$-profunctors}\label{sec:collages}
To prove $\Pow(X)\implies\GC(X)$ when the coproduct $1+1$ exists in $\E$, we will use the pushout of a $T$-functor along a collage inclusion. A collage incorporates a $T$-profunctor and its two endpoint $T$-categories into a single $T$-category. We first give the universal property of a collage, then construct the collages needed for the pushout and describe their products with a fixed $T$-category.

\subsection{Ordinary and cartesian collages}\label{subsec:two-step}
We introduce the notions of collage and cartesian collage for horizontal morphisms in a unital virtual double category. Throughout this subsection, let $\mathbb V$ be a unital virtual double category, with a chosen horizontal unit $U_Y$ at each object $Y$, and write $\mathbb V_{\mathrm v}$ for its category of objects and vertical morphisms. For $\mathbb V=\Prof_T(\E)$, the resulting $\mathbb V_{\mathrm v}$ is $\Cat_T(\E)$. We use the notation for multicells recalled in Subsection~\ref{subsec:virtual-double-categories}.
\begin{definition}\label{def:one-coll}
For a horizontal morphism $M\colon A\proarrow B$ in $\mathbb V$, a \emph{collage} consists of an object $\Coll(M)$ of $\mathbb V$, vertical morphisms $j_A\colon A\to\Coll(M)$ and $j_B\colon B\to\Coll(M)$ in $\mathbb V$, and a unary multicell in $\mathbb V$
\[
\begin{tikzcd}[unary cell]
A\arrow[r,proarrow,"M"]\arrow[d,"j_A"']\arrow[dr,phantom,"\Downarrow\gamma_M"{description}]&B\arrow[d,"j_B"]\\
\Coll(M)\arrow[r,proarrow,"U_{\Coll(M)}"]&\Coll(M)
\end{tikzcd}
\]
such that the assignment $h\mapsto(hj_A,hj_B,U_h\circ\gamma_M)$ gives bijections, natural in $Y\in\mathbb V_{\mathrm v}$,
\begin{equation}\label{eq:one-coll}
\mathbb V_{\mathrm v}(\Coll(M),Y)\cong
\coprod_{p\colon A\to Y,\ r\colon B\to Y}\mathbb V_{p,r}(M;U_Y),
\end{equation}
where $U_h\in\mathbb V_{h,h}(U_{\Coll(M)};U_Y)$ is the multicell induced by $h$. The collage is \emph{cartesian} if $\gamma_M$ is cartesian, in which case it exhibits $M$ as the restriction
\begin{equation}\label{eq:cartesian-collage}
M\cong U_{\Coll(M)}(j_A,j_B).
\end{equation}
\end{definition}
\begin{remark}\label{rem:collage-cotabulator}
We compare this definition with related notions in the literature. In an equipment, collages and cartesian collages are, respectively, the collages and \emph{normal} collages of Schultz et al.~\cite[Definitions~2.16 and~2.18]{schultz-algebraic-databases}. In a double category with companions and conjoints, they are Niefield's \emph{cotabulators} and \emph{strong cotabulators}~\cite[Section~6]{niefield-cartesian-closed-double}, after interchanging horizontal and vertical conventions. Here the companion--conjoint composite represents the restriction in \eqref{eq:cartesian-collage}. Koudenburg's \emph{cotabulations}~\cite[Definition~3.5]{koudenburg-formal-category-theory} are defined in augmented virtual double categories and require an additional two-dimensional universal property. Our definition requires only the one-dimensional property \eqref{eq:one-coll}.

The cartesian condition is independent of the choice of collage: the unique isomorphism between collages is compatible with their universal multicells.
\end{remark}

The following consequence converts unary multicells into maps between collages.
\begin{lemma}\label{lem:cells-via-collages}
Let $M\colon A\proarrow B$ and $N\colon C\proarrow D$ be horizontal morphisms in $\mathbb V$. Suppose that $M$ has a collage and that $N$ has a cartesian collage. For fixed vertical morphisms $f\colon A\to C$ and $g\colon B\to D$, there is a bijective correspondence between unary multicells $\alpha$ on the left and vertical morphisms $h$ making the two squares on the right commute in $\mathbb V_{\mathrm v}$:
\[
\begin{gathered}
\begin{tikzcd}[unary cell,row sep={3.6em,between origins}]
A \arrow[r,proarrow,"M"] \arrow[d,"f"']
 \arrow[dr,phantom,"\Downarrow\alpha"{description}] & B \arrow[d,"g"]\\
C \arrow[r,proarrow,"N"] & D
\end{tikzcd}
\end{gathered}
\quad\longleftrightarrow\quad
\begin{gathered}
\begin{tikzcd}[column sep=2em,row sep={3.6em,between origins}]
A \arrow[r,"j_A^M"] \arrow[d,"f"'] &
\Coll(M) \arrow[d,"h"] &
B \arrow[l,"j_B^M"'] \arrow[d,"g"]\\
C \arrow[r,"j_C^N"] & \Coll(N) & D \arrow[l,"j_D^N"'].
\end{tikzcd}
\end{gathered}
\]
\end{lemma}
\begin{proof}
Cartesian factorization through $\gamma_N$ identifies a multicell $\alpha\in \mathbb V_{f,g}(M;N)$ with a multicell in
$\mathbb V_{j_C^Nf,j_D^Ng}(M;U_{\Coll(N)})$. The collage property of $M$ identifies the latter with the displayed $h$. The correspondence is characterized by $\gamma_N\circ\alpha=U_h\circ\gamma_M$; it uses only cartesianness of $\gamma_N$ on the target side.
\end{proof}

\subsection{Collages over an extensive base}\label{subsec:extensive-collages}
Let $T$ be a cartesian monad on a category $\E$. To construct cartesian collages of $T$-profunctors, we assume that $\E$ has finite limits and is extensive. In Section~\ref{sec:necessity}, the $T$-profunctors to which we apply the construction have unary targets. For compatibility with products, Lemma~\ref{lem:extensive-collage-products} also assumes that $\E$ is locally cartesian closed.

\begin{proposition}\label{prop:matched-coll}
Let $\E$ be an extensive category with finite limits and $T$ be a cartesian monad on $\E$; let $A,C$ be $T$-categories and $Q\colon A\proarrow C$ be a $T$-profunctor. Suppose either that $C$ is unary or that $T$ preserves finite coproducts. Then $Q$ has a cartesian collage with
\begin{equation}\label{eq:extensive-collage-components}
\Coll(Q)_0=A_0+C_0,\qquad
\Coll(Q)_1=A_1+\lvert Q\rvert+C_1.
\end{equation}
\end{proposition}
\begin{proof}
  The source and target maps are as in the diagram
  \[
    \begin{tikzcd}
      T(A_0+C_0) & TA_0+TC_0 \lar & A_1+|Q|+C_1 \lar["(d_1~s)+d_1" '] \rar["d_0+(t~d_0)"] & A_0+C_0
    \end{tikzcd}
  \]
  in which the unnamed map is the canonical comparison. The identity is induced by the identities $A_0\to A_1$ and $C_0\to C_1$ for $A$ and $C$. In order to describe the composition, we use extensivity and the fact that $T$ preserves pullbacks to compute
  \[ \Coll(Q)_2 = A_2 + |A_1\odot_TQ| + T(|Q|+C_1)\x_{T(t~d_0),TC_0,d_1}C_1. \]
  To make further progress, we need to analyze the last term using one of the two additional hypotheses in the proposition. If $C$ is unary, write $d_1^C=iC_0.d'_1$ with $d'_1\colon C_1\to C_0$. Then there are pullbacks as in the diagram on the left in
  \[
    \begin{tikzcd}
      {|Q\odot_T C_1|}+C_2 \rar \dar & C_1 \dar["d'_1"] \\
      {|Q|+C_1} \rar["(t~d_0)"] \dar["i"] & C_0 \dar["i"] \\
      T(|Q|+C_1) \rar["T(t~d_0)"] & TC_0
    \end{tikzcd} \quad
    \begin{tikzcd}
      {|Q\odot_T C_1|}+C_2 \ar[rr] \dar && C_1 \dar["d_1"] \\
      T|Q|+TC_1 \rar["\cong"] & T(|Q|+C_1) \rar["T(t~d_0)"] & TC_0
    \end{tikzcd}
  \]
  while if $T$ preserves finite coproducts there are pullbacks as in the diagram on the right. Thus in either case we obtain a decomposition
  \[ \Coll(Q)_2 = A_2+|A_1\odot_T Q| +|Q\odot_T C_1|+C_2. \]

Using composition in $A,C$ and the actions on $Q$, define $d_1^{\Coll(Q)}\colon\Coll(Q)_2\to\Coll(Q)_1$ on the four summands by $\iota_{A_1}d_1^A,\iota_{\lvert Q\rvert}\lambda_Q,\iota_{\lvert Q\rvert}\rho_Q,\iota_{C_1}d_1^C$, respectively.

The remaining $T$-category axioms are checked directly. For associativity, a similar pullback calculation decomposes $\Coll(Q)_3$ into the apices of the following five $T$-spans:
\[
\begin{gathered}
A_1\odot_T A_1\odot_T A_1,\qquad
A_1\odot_T A_1\odot_T Q,\qquad
A_1\odot_T Q\odot_T C_1,\\
Q\odot_T C_1\odot_T C_1,\qquad
C_1\odot_T C_1\odot_T C_1.
\end{gathered}
\]
Associativity of $\Coll(Q)$ then reduces to a condition for each of these summands:
associativity in $A$, left-action associativity, commutation of the actions, right-action associativity, and associativity in $C$, respectively. The identity laws similarly reduce to those of the $T$-categories and actions. This constructs $\Coll(Q)$ as a $T$-category with inclusion $T$-functors $j_A\colon A\to\Coll(Q)$ and $j_C\colon C\to\Coll(Q)$.

For the collage universal property, fix a $T$-category $Y$ and $T$-functors $f\colon A\to Y$ and $g\colon C\to Y$. A $T$-functor $h\colon\Coll(Q)\to Y$ satisfying $hj_A=f$ and $hj_C=g$ has components $h_0=(f_0~g_0)$ and $h_1=(f_1~\theta~g_1)$ for a unique morphism $\theta\colon\lvert Q\rvert\to Y_1$. Conversely, these formulas define such a $T$-functor exactly when $\theta$ underlies a unary multicell
\[
\begin{tikzcd}[unary cell]
A\arrow[r,proarrow,"Q"]\arrow[d,"f"']\arrow[dr,phantom,"\Downarrow\theta"{description}]&C\arrow[d,"g"]\\
Y\arrow[r,proarrow,"U_Y"]&Y.
\end{tikzcd}
\]
Indeed, the endpoint equations give a map to $U_Y(f,g)$, and the two mixed composition equations give its action equations.
This proves that the assignment in \eqref{eq:one-coll} is bijective, and it is natural in $Y$ by construction.

Finally, cartesianness says that the dashed part of the diagram
\[
  \begin{tikzcd}
    TA_0 \dar["T\iota_{A_0}"] && {|Q|} \ar[ll,dashed,"s" '] \dar[dashed,"\iota_{\lvert Q\rvert}"]  \rar[dashed,"t"] & C_0 \dar["\iota_{C_0}"] \\
    T(A_0+C_0) & TA_0+TC_0 \lar & A_1+|Q|+C_1 \lar["(d_1~s)+d_1" '] \rar["d_0+(t~d_0)"] & A_0+C_0
  \end{tikzcd}
\]
exhibits $|Q|$ as the limit of the solid part. This follows easily by extensivity, the fact that $T$ preserves pullbacks,  and the fact that $i$ is cartesian.
\end{proof}

To recognize a product of collages in the pushout argument, we record the product of a $T$-profunctor $M\colon A\proarrow C$ with the horizontal unit $U_X$ of a $T$-category $X$. The product $U_X\times M\colon X\times A\proarrow X\times C$ has apex given by the pullback
\begin{equation}\label{eq:product-profunctor}
\begin{tikzcd}
\lvert U_X\times M\rvert\arrow[d]\arrow[r]\arrow[rd,phantom,"\lrcorner",very near start] & \lvert M\rvert\arrow[d,"{(T{!}_{A_0})s_M}"] \\
X_1\arrow[r,"\mathrm{ar}_1^X"] & T1.
\end{tikzcd}
\end{equation}
Its target is the pair of target maps. Its source is determined by the two source maps under $T(X_0\times A_0)\cong TX_0\times_{T1}TA_0$. The actions are induced by those of $U_X$ and $M$ on the two projections, so their laws follow from the corresponding action laws. For $M=U_A$ this recovers the horizontal unit of $X\times A$ by Lemma~\ref{lem:terminal-products}.

\begin{lemma}\label{lem:extensive-collage-products}
Under the hypotheses of Proposition~\ref{prop:matched-coll}, suppose in addition that $\E$ is locally cartesian closed. For every $T$-category $X$, taking products with $X$ sends the collage of $Q$ constructed in Proposition~\ref{prop:matched-coll} to a cartesian collage of $U_X\times Q$, with collage object $X\times \Coll(Q)$.
\end{lemma}
\begin{proof}
Products and pullbacks preserve coproducts in $\E$. The product formula of Lemma~\ref{lem:terminal-products} therefore gives
\[
\begin{aligned}
(X\times \Coll(Q))_0&\cong(X\times A)_0+(X\times C)_0,\\
(X\times \Coll(Q))_1&\cong(X\times A)_1+\lvert U_X\times Q\rvert+(X\times C)_1.
\end{aligned}
\]
If $C$ is unary, then $X\times C$ is unary as well: equality of arities in the product forces the $X$ coordinate to have unit arity. Thus Proposition~\ref{prop:matched-coll} applies to $U_X\times Q$ in either case. As in the proof of Proposition~\ref{prop:matched-coll}, these identifications respect the $T$-category structures and the collage data.
\end{proof}

\section{Powerfulness and the GC condition when \texorpdfstring{$1+1$}{1+1} exists}\label{sec:necessity}
Let $\E$ be a locally cartesian closed category with $1+1$ and $T$ be a cartesian monad on $\E$. We prove $\Pow(X)\implies\GC(X)$ using the fact that taking the product with $X$ preserves a certain pushout along a collage inclusion. The collage construction of Subsection~\ref{subsec:extensive-collages} requires an extensive base, whereas existence of $1+1$ alone gives neither an initial object nor disjoint coproduct injections. We first prove the implication under the assumption that $\ce$ is extensive, then deduce the general result by restricting to a suitable subcategory of $\ce$ which is extensive. 

\subsection[From a collage pushout to a coequalizer of \texorpdfstring{$T$}{T}-profunctors]{From a collage pushout to a coequalizer of $T$-profunctors}\label{subsec:representable-pushout}

In Subsection~\ref{subsec:pushout-gc} we recover the GC condition from a pushout preserved by taking products with a powerful $T$-category. To compute the product using Lemma~\ref{lem:extensive-collage-products}, we describe the pushout itself as a collage.

Let $\E$ be an extensive category with finite limits and $T$ be a cartesian monad on $\E$. Let $A,B,C$ be $T$-categories, with $B$ discrete and $C$ unary. Given a $T$-functor $h\colon B\to A$ and a $T$-profunctor $N\colon B\proarrow C$, we shall construct the pushout of $h$ along the collage inclusion $j_B\colon B\to\Coll(N)$. Write $M=A(1,h)=U_A(1_A,h)\colon A\proarrow B$ for the $T$-profunctor obtained by restricting the target of $U_A$ along $h$.
Since $B$ is discrete, the horizontal composite of $T$-profunctors
\[
  \begin{tikzcd}
    A \rar[proarrow,"M"] & B \rar[proarrow,"N"] & C
  \end{tikzcd}
\]
exists and is calculated as a composite of $T$-spans; the composite $M\odot_T N$ inherits its left $A$-action from $M$ and its right $C$-action from $N$. Since $C$ is unary, both $N$ and $M\odot_T N$ have cartesian collages by Proposition~\ref{prop:matched-coll}.

We shall show that $\Coll(M\odot_T N)$ is the desired pushout. The inclusion of $A$ into this collage gives one leg of the cocone. To obtain the other leg from $\Coll(N)$, we first paste the multicells shown in \eqref{eq:representable-pushout-pasting} below. The upper left cell is obtained by factoring $U_h\colon U_B\Rightarrow U_A$ through the restriction $M=U_A(1_A,h)$. The upper right cell is the identity of $N$, and the lower cell is the opcartesian multicell defining the composite of $M$ and $N$.
\begin{equation}\label{eq:representable-pushout-pasting}
  \begin{tikzcd}[column sep=3.5em,row sep=2.8em]
    B \rar[proarrow,"U_B"] \dar["h"'] \ar[dr,phantom,"\Downarrow"{description}]
      & B \rar[proarrow,"N"] \dar[equals] \ar[dr,phantom,"\Downarrow 1_N"{description}] & C \dar[equals] \\
    A \rar[proarrow,"M"] \dar[equals] \ar[drr,phantom,"\Downarrow"{description}]
      & B \rar[proarrow,"N"] & C \dar[equals] \\
    A \ar[rr,proarrow,"M\odot_T N"] && C
  \end{tikzcd}
\end{equation}
Identifying $U_B\odot_T N$ with $N$ gives a unary multicell $N\Rightarrow M\odot_T N$ with boundaries $h,1_C$.
By Lemma~\ref{lem:cells-via-collages} and the fact that $\Coll(M\odot_T N)$ is cartesian, this multicell determines a 
$T$-functor $h'$ as in the commutative diagram
\begin{equation}\label{eq:representable-collage-square}
  \begin{tikzcd}[column sep=3em]
    B \rar["j_B"] \dar["h"'] & \Coll(N) \dar["h'"] & C \lar["j_C"'] \dar[equals] \\
    A \rar["i_A"] & \Coll(M\odot_T N) & C \lar["i_C"'] .
  \end{tikzcd}
\end{equation}

\begin{proposition}\label{prop:universal-push}
  Under the assumptions of this subsection, the left-hand square of~\eqref{eq:representable-collage-square} is a pushout in $\Cat_T(\E)$.
\end{proposition}

\begin{proof}
  Fix a $T$-category $Y$. A cocone from the span $A\xleftarrow{h}B\xrightarrow{j_B}\Coll(N)$ to $Y$ consists of $T$-functors $f\colon A\to Y$ and $g\colon\Coll(N)\to Y$ such that $fh=gj_B$. We must show that each such pair determines a unique $T$-functor $u\colon\Coll(M\odot_T N)\to Y$ with $ui_A=f$ and $uh'=g$.

Fix a $T$-functor $f\colon A\to Y$. By the universal property of the collage $\Coll(N)$, to give such a $g$ is to give a $T$-functor $k\colon C\to Y$ and a unary multicell as on the left of~\eqref{eq:representable-pushout-cells}.
\begin{equation}\label{eq:representable-pushout-cells}
  \begin{tikzcd}[black]
    B \ar[rr,proarrow,"N"] \dar["h"'] && C \ar[dd,"k"] \\
    A \dar["f"'] & {\Downarrow} \\
    Y \ar[rr,proarrow,"U_Y"] && Y
  \end{tikzcd} \qquad
  \begin{tikzcd}[black]
    A \ar[r,proarrow,"M"] \ar[d,"f"'] \arrow[drr,phantom,"\Downarrow"{description}] & B \rar[proarrow,"N"] & C \ar[d,"k"] \\
    Y \ar[rr,proarrow,"U_Y"] && Y
  \end{tikzcd}
\end{equation}
By \cite[Corollary~7.21]{cruttwell-shulman} and the fact that $M=U_A(1_A,h)$ this is equivalent to giving a binary multicell as on the right of~\eqref{eq:representable-pushout-cells}; one obtains a map as on the left from one as on the right by pasting with the upper two cells of~\eqref{eq:representable-pushout-pasting} and using the fact that $U_B$ is a horizontal unit.
By the universal properties of the composite and its collage, these data correspond naturally to $T$-functors $u\colon\Coll(M\odot_T N)\to Y$ with $ui_A=f$ and $ui_C=k=gj_C$.

It remains to show that $uh'=g$. Both $uh'$ and $g$ restrict to $fh$ on $B$ and to $k$ on $C$. By the universal property of $\Coll(N)$, it therefore suffices to compare the corresponding unary multicells in $\Prof_T(\E)_{fh,k}(N;U_Y)$. The unary multicell corresponding to $g$ is the one on the left of~\eqref{eq:representable-pushout-cells}. By construction of $h'$, the unary multicell corresponding to $uh'$ is obtained from the binary multicell on the right by the map just described. Hence the two unary multicells coincide, and $uh'=g$.
\end{proof}

Taking the product with a powerful $T$-category $X$ preserves the pushout of Proposition~\ref{prop:universal-push}. We use the resulting pushout to obtain the following coequalizer of $T$-profunctors.

\begin{proposition}\label{prop:span-coeq}
In the setting of Proposition~\ref{prop:universal-push}, suppose in addition that $\E$ is locally cartesian closed and let $X$ be a powerful $T$-category. For a $T$-profunctor $H$, write $X\times H$ for $U_X\times H$ as in~\eqref{eq:product-profunctor}. There is a coequalizer in $\Prof_T(\E)_{X\times A,X\times C}$
  \begin{equation}
    \label{eq:span-coeq}
    \begin{tikzcd}[cofork, column sep=3.8em, font=\small]
(X\x M)\odot_T (X\x B)_1\odot_T (X\x N)
  \rar[cofork upper,"\rho_{X\x M}\odot_T {1_{X\x N}}"]
  \rar[cofork lower,"{1_{X\x M}\odot_T \lambda_{X\x N}}"']
  &  (X\x M)\odot_T (X\x N) \rar["q"] & X\x (M\odot_T N),
    \end{tikzcd}
  \end{equation}
where the first two terms are composites of underlying $T$-spans with the left action of $X\x M$ and the right action of $X\x N$, and $(X\x B)_1$ is the $T$-span corresponding to the underlying $T$-graph of $X\x B$. Here $q$ is induced by composition in $X$ and the projections $X\x M\to M$ and $X\x N\to N$.
\end{proposition}

\begin{proof}
Let $S\colon X\x A\proarrow X\x C$ be a $T$-profunctor. Since $X\x C$ is unary, Proposition~\ref{prop:matched-coll} gives a cartesian collage of $S$
  \[ 
    \begin{tikzcd}
      X\x A \rar["k_{X\x A}"] & \Coll(S) & X\x C \lar["k_{X\x C}" '],
    \end{tikzcd}
  \]
while by Lemma~\ref{lem:extensive-collage-products} the collage of $X\x(M\odot_T N)$ is $X\x\Coll(M\odot_T N)$. We shall give a series of bijections all of which are natural in $S$. By Lemma~\ref{lem:cells-via-collages} there is a natural bijection between morphisms of $T$-profunctors $X\x(M\odot_T N)\to S$ and $T$-functors $f$ making the following diagram commute:
  \[ 
    \begin{tikzcd}
      X\x B\dar["X\x h"'] \rar["X\x j_B"] & X\x\Coll(N) \dar["X\x h'"] & X\x C \ar[ddl,out=-90,in=0,"k_{X\x C}"] \ar[l,"X\x j_C" '] \\
      X\x A \rar["X\x i_A"] \ar[dr,"k_{X\x A}" '] & X\x\Coll(M\odot_T N) \dar["f"]  \\
      & \Coll(S).
    \end{tikzcd}
  \]
  Since the square in the upper left is a pushout, specifying $f$ is equivalent to specifying $g$ in the following commutative diagram
  \[
    \begin{tikzcd}
      X\x B \dar["X\x h"'] \rar["X\x j_B"] & X\x\Coll(N) \ar[dd,"g"] & X\x C \ar[ddl,"k_{X\x C}"] \ar[l,"X\x j_C" '] \\
      X\x A \ar[dr,"k_{X\x A}" '] & \\
      & \Coll(S).
    \end{tikzcd}
  \]
in which $X\times\Coll(N)$ is the collage of $X\x N$. By Lemma~\ref{lem:cells-via-collages}, specifying $g$ is equivalent to giving a unary multicell of the following form.
  \begin{equation}\label{eq:product-pushout-unary}
    \begin{tikzcd}
      X\x B \ar[r,proarrow,"X\x N"] \ar[d,"X\x h"'] \arrow[dr,phantom,"\Downarrow"{description}] & { X\x C} \dar[equals] \\
      X\x A \ar[r,proarrow,"S"] & { X\x C}
    \end{tikzcd}
  \end{equation}
By the pullback formula~\eqref{eq:product-profunctor}, $X\x M$ is isomorphic to the restriction $U_{X\x A}(1_{X\x A},X\x h)$. Hence, by \cite[Theorem~7.20]{cruttwell-shulman}, the unary multicells in~\eqref{eq:product-pushout-unary} are in bijection with the binary multicells in~\eqref{eq:product-pushout-binary}.
  \begin{equation}\label{eq:product-pushout-binary}
    \begin{tikzcd}
      X\x A \ar[d,equals] \ar[r,proarrow,"X\x M"] \arrow[drr,phantom,"{\Downarrow}"{description}] & X\x B \ar[r,proarrow,"X\x N"] & X\x C \dar[equals] \\
      X\x A \ar[rr,proarrow,"S"] && X\x C
    \end{tikzcd}
  \end{equation}

The binary multicells in~\eqref{eq:product-pushout-binary} are precisely maps from the middle term of \eqref{eq:span-coeq} to $S$ that respect the two outer actions and equalize the two actions at $X\x B$ (Definition~\ref{def:mod-construction}). 

To identify the coequalizing map in~\eqref{eq:span-coeq}, take $S=X\times(M\odot_T N)$. Under the collage identifications above, $1_S$ gives $f=1_{\Coll(S)}$ and hence $g=X\times h'$. To pass from the binary multicell with underlying map $q$ in~\eqref{eq:product-pushout-binary} to a unary multicell in~\eqref{eq:product-pushout-unary}, we insert the identities of $X\x A$ along $X\x h$ in the $X\x M$-input. By the identity laws in $X$, this leaves the $X$-component unchanged, while in the other component it gives the pasting~\eqref{eq:representable-pushout-pasting} defining $h'$. The resulting unary multicell is therefore the $X\x N$-component of $g$, so $1_S$ corresponds to $q$. By naturality, the bijection for arbitrary $S$ is precomposition with $q$, as required.
\end{proof}

\subsection{Recovering the GC condition}\label{subsec:pushout-gc}

We continue to assume that $\E$ is extensive. Let $D1$ denote the discrete $T$-category on the terminal object. For any $T$-category $X$, the product $X\times D1$ is canonically isomorphic to the unary part $X^u$ of $X$. This allows us to choose a single pair of $T$-profunctors for which the underlying cofork of~\eqref{eq:span-coeq} is the GC cofork of $X$ for every powerful $T$-category $X$.

\begin{proposition}\label{prop:converse-extensive}
  If $\ce$ is locally cartesian closed and extensive and $T$ is a cartesian monad on $\ce$, then any powerful $T$-category satisfies the GC condition.
\end{proposition}

\begin{proof}
In Proposition~\ref{prop:span-coeq} take $A$ to be the terminal $T$-category $\mathbf1_T$ of Lemma~\ref{lem:terminal-category} and take $B$ and $C$ to be $D1$. Take  $h\colon D1\to A$ to be the unique $T$-functor, and consider the $T$-profunctors
\[
  \begin{tikzcd}[column sep=7em]
    A \rar[proarrow,"{M=U_A(1_A,h)}"] & D1 \rar[proarrow,"{N=U_A(h,h)}"] & D1.
  \end{tikzcd}
\]
Since $h_0=1_1$, it follows from~\eqref{eq:tprofunctor-restriction} that both $T$-profunctors have the underlying $T$-span
\[
  T1\xleftarrow{1_{T1}}T1\xrightarrow{{!}_{T1}}1.
\]
In particular, $M\odot_T N$ has apex $T^21$ and source map $m1$ by~\eqref{eq:tspan-composition}.

Now let $X$ be a powerful $T$-category. Since $D1$ is discrete (and so unary), Proposition~\ref{prop:span-coeq} gives the coequalizer~\eqref{eq:span-coeq}. We have $X\times D1\cong X^u$, regarding the unary part as a $T$-category. Indeed, the object of objects is $X_0$, and Lemma~\ref{lem:terminal-products} gives
\[
  (X\times D1)_1\cong X_1\times_{\mathrm{ar}_1^X,T1,i1}1\cong X_1^u
\]
by cartesianness of $i$ at $\mathord{!}_{X_0}$ and~\eqref{eq:unary-pullback}. In particular, $X\times D1$ is unary, and so Lemma~\ref{lem:cofree-forgetful} implies that the underlying cofork of~\eqref{eq:span-coeq} is a coequalizer in $\E$.

We identify this cofork with~\eqref{eq:arity-fork}. By~\eqref{eq:product-profunctor}, $X\x M$ and $X\x N$ both have underlying $T$-span $TX_0\xleftarrow{d_1}X_1\xrightarrow{d_0}X_0$, and the projections to $|M|$ and $|N|$ are both $\mathrm{ar}_1^X$. Hence
\[
  | (X\x M)\odot_T (X\x N)|\cong X_2,\qquad
  |X\times(M\odot_T N)|\cong X_1\times_{\mathrm{ar}_1^X,T1,m1}T^21.
\]
By the description of $q$ in Proposition~\ref{prop:span-coeq}, its two components are composition $d_1\colon X_2\to X_1$ and $(T\mathrm{ar}_1^X)d_2=\mathrm{ar}_2^X$.

It remains to identify the parallel maps and their common domain. Since the source map of $X^u$ as a $T$-category is $(iX_0)d_1^u$, cartesianness of $i$ at $d_0\colon X_1\to X_0$ gives
\[
  | (X\x M)\odot_T X_1^u|\cong X_1\times_{d_0,X_0,d_1^u}X_1^u.
\]
Applying $T$ and composing with $X\x N$ therefore gives
\[
  |(X\x M)\odot_T X_1^u\odot_T (X\x N)|
  \cong TX_1\times_{Td_0,TX_0,Td_1^u}TX_1^u
       \times_{Td_0^u,TX_0,d_1}X_1.
\]
Under the projections to $X_1$, the right action on $X\x M$ and the left action on $X\x N$ are given by composition with unary morphisms in $X$, as in~\eqref{eq:unary-profunctor-actions}. The two parallel maps in~\eqref{eq:span-coeq} are therefore induced by these actions, with $T$ applied to the right action. Lemma~\ref{lem:action-fork} and Proposition~\ref{prop:gc-without-terminal} identify them with $d_1\pi_1$ and $d_2\pi_1$ in~\eqref{eq:arity-fork}. Hence~\eqref{eq:arity-fork} is a coequalizer in $\E$, so $\GC(X)$ holds.
\end{proof}

\subsection{Extensive fibres of a locally cartesian closed category}\label{subsec:extensive-reduction}

So far in this section we have been assuming that $\ce$ is extensive. We now look at how to remove this assumption. We do this by passing from $\ce$ to a full subcategory $\ce_P$ of $\ce$ which is extensive (and locally cartesian closed). 

An object $P$ of $\E$ is \emph{preinitial} if $\E(P,Z)$ has at most one element for every $Z$; an object $S$ is \emph{preterminal} (or {\em subterminal}) if $\E(Z,S)$ has at most one element for every $Z$, equivalently if $S\to1$ is monic.
Write $\mathbf2=1+1$, with injections $j_0,j_1$, and form their intersection
\[
\begin{tikzcd}
\O \arrow[r,"{!}"] \arrow[d,"{!}"'] \arrow[dr,phantom,"\lrcorner",very near start] & 1 \arrow[d,"j_1"]\\
1 \arrow[r,"j_0"] & \mathbf2.
\end{tikzcd}
\]
The injections are monic because their domain is terminal, so $\O$ is preterminal. When $\O$ is initial, we say that the coproduct $1+1$ is {\em disjoint}; we do not assume this.

\begin{lemma}\label{lem:preinitial-overlap}
  Let $\E$ be a locally cartesian closed category with the coproduct $1+1$ of its terminal object $1$ with itself, and $\O$ be the pullback of its two injections. The domain functor $\ce/\O\to\ce$ is fully faithful with image consisting of the preinitial objects. Every preinitial object is preterminal, and $\ce/\O$ is a preorder.
\end{lemma}
\begin{proof}
Since $\O$ is preterminal, the domain functor $\ce/\O\to\ce$ is fully faithful.  
If $P\to \O$ exists, then $j_0{!}_P=j_1{!}_P$. Cartesian closedness makes $P\times\mathbf2$ a coproduct of two copies of $P$ with equal injections. It follows that $P$ is preinitial. Conversely if $P$ is preinitial then the two maps $j_0{!}_P,j_1{!}_P$ are equal, and so there is an induced map $P\to \O$.

Every object over $\O$ therefore has preinitial domain, so $\ce/\O$ is a preorder. If an object $A$ admits a map to a preinitial object $P$, it also admits the composite $A\to P\to\O$ and is itself preinitial. Thus any two maps $A\to P$ agree, and $P$ is preterminal.
\end{proof}

Define the \emph{preinitial part} of $A\in\E$ by its image under the functor
\[
\sigma\colon\E\to\E/\O,\qquad \sigma A=(\O\times A\xrightarrow{\pi_1}\O)
\]
and say that objects have the {\em same preinitial part} when their images under $\sigma$ are isomorphic.

For a given preinitial object $P$, we write $\ce_P$ for the full subcategory of $\ce$ consisting of all those objects with preinitial part (isomorphic to) $P$.

\begin{example}\label{ex:noninitial-overlap}
When a Heyting algebra is seen as a category it is always locally cartesian closed, with terminal object the top element and initial object the bottom element. The coproduct $1+1$ is just $1$ and the injections are of course equal and so $\O$ is also just $1$; this is an example where coproducts are not disjoint. Since $\O=1$, two objects have the same preinitial part just when they are equal.
\end{example}

\begin{example}
  On the other hand if $\ce$ is extensive, then the only preinitial is $0$ itself, and $\ce_0$ is just $\ce$.
\end{example}

\begin{proposition}\label{prop:preinitial-part-fibration}
  The functor $\sigma\colon\ce\to\ce/\O$ preserves finite products and is (up to equivalence) a fibration. Thus the induced map from $\ce$ to the poset reflection of $\ce/\O$ is a fibration.
\end{proposition}

\begin{proof}
Since $\sigma$ has a left adjoint it certainly preserves finite products.
  Let $A\in\ce$ and $P\to \O\x A$ be given. Form the pullback
  \begin{equation}\label{eq:preinitial-part-cartesian-lift}
    \begin{tikzcd}
      B \rar["g"] \dar \arrow[rd,phantom,"\lrcorner"{description},very near start] & A \dar \\
       { [\O,P] } \rar & { [ \O, \O\x A] }
    \end{tikzcd}
  \end{equation}
  and observe that there are maps  $P\to A$ and $P\to[\O,P]$ and so $P\to B$; also a map $\O\x B\to P$; and so $B\in\ce_P$. We claim that $g\colon B\to A$ is a cartesian lift.

  Let $h\colon C\to A$ with $\O\x C\le \O\x B\cong P$. Then $h$ and the transpose $C\to[\O,P]$ induce the required map $C\to B$.
\end{proof}

\begin{proposition}\label{prop:powerful-in-fibre}
  Let $\cc$ and $\cx$ be categories with finite products, with $\cx$ a poset, and $Q\colon\cc\to\cx$ be a finite-product-preserving fibration. Each fibre has finite products, with binary products inherited from $\cc$. If an object $X\in\cc$ is powerful, then it is powerful in its fibre.
\end{proposition}

\begin{proof}
  Since $Q$ preserves products and $b\times b=b$ in the poset $\cx$, the product of two objects over $b$ is again over $b$. The cartesian lift of $b\to Q1$ at the terminal object $1$ of $\cc$ is terminal in the fibre over $b$.
  Let $b$ be an object of $\cx$, $\cc_b$ be the fibre over $b$,
  and $X,Y$ be objects of $\cc$ with $QX=QY=b$. Suppose that the internal hom $[X,Y]$ exists in $\cc$.
  Consider the transpose $\Delta\colon Y\to[X,Y]$ of the projection $X\times Y\to Y$ and the induced $Q\Delta\colon b=QY\to Q[X,Y]$ and form its cartesian lift $[X,Y]_b\to [X,Y]$. For $W\in\cc_b$ there are now bijections between maps $W\to[X,Y]_b$, maps $W\to [X,Y]$, and maps $X\x W\to Y$, and so $[X,Y]_b$ is the internal hom in the fibre.
\end{proof}

\begin{proposition}\label{prop:preinitial-fibre-properties}
  Let $\ce$ be a locally cartesian closed category with the coproduct $1+1$, $T$ be a cartesian monad on $\ce$, and $P$ be a preinitial object of $\ce$. Then $\ce_P$ is locally cartesian closed and extensive, $T$ restricts to a cartesian monad on $\ce_P$, and the inclusion $\ce_P\to\ce$ preserves pullbacks, binary products, and binary coproducts, as well as any existing coequalizers.
\end{proposition}

\begin{proof}
  An object $A\in\ce$ lies in $\ce_P$ if and only if there exist maps $\O\x A\to P$ and $P\to A$ in $\ce$.

  Thus for any $A\in\ce_P$ there is a map $P\to A$, unique because $P$ is preinitial, and so $P$ is initial in $\ce_P$.
  The terminal object of $\ce_P$ is the cartesian lift of $P\to \O$ to the terminal object $1$ of $\ce$ (which lives over $\O$).
  
  The fibre $\ce_P$ is closed under binary products and cartesian closed by Proposition~\ref{prop:powerful-in-fibre}.

  If $C\in\ce_P$ then $\ce/C$ is locally cartesian closed and has $C\x(1+1)$ as the coproduct of the terminal object with itself, and $C\x\O$ as the intersection of the injections. Thus $\ce_P/C\simeq(\ce/C)_{C\x\O}$ which is therefore also cartesian closed and closed in $\ce/C$ under binary products. Thus  $\ce_P$ is locally cartesian closed and closed in $\ce$ under pullbacks.

  For the coproduct, let $A,B\in\ce_P$ and take
  \[
  H=\Pi_{j_0}A\times_{1+1}\Pi_{j_1}B
  \]
  in $\ce/(1+1)$, regarding $A$ and $B$ as objects over $1$. We first show that the following squares are pullbacks:
  \[
    \begin{tikzcd}
      A \rar \dar & H \dar & B \lar \dar \\ 1 \rar["j_0"] & 1+1 & 1 \lar["j_1" '].
    \end{tikzcd}
  \]

  We have $\O\x(-)\cong j^{*}_1\Sigma_{j_0}\dashv j^{*}_0\Pi_{j_1}\cong[\O,-]$ and similarly $j^{*}_1\Pi_{j_0}\cong[\O,-]$.  This implies commutativity of the diagram
  \[
    \begin{tikzcd}
      \ce\x\ce \dar[equals] & \ce\x\ce \dar["\Pi_{j_0}\x \Pi_{j_1}"]
      \lar["{1\x [\overline{0},-]}" '] 
      \rar["{[\overline{0},-]\x1}"] 
      & \ce\x\ce \dar[equals] \\
      \ce\x \ce \dar["\x"'] & \ce/(1+1) \x \ce/(1+1) \dar["\x_{1+1}"] \lar["j^{*}_0\x j^{*}_0"
      '] \rar["j^{*}_1\x j^{*}_1"] & \ce\x \ce \dar["\x"] \\
    \ce   & \ce/(1+1) \lar["j^{*}_0" '] \rar["j^{*}_1"] & \ce.
    \end{tikzcd}
  \]
  Thus $j_0^*H\cong A\times[\O,B]$ and $j_1^*H\cong[\O,A]\times B$. By symmetry it suffices to prove $A\x
  [\overline{0},B]\cong A$. Since $\overline{0}\x C$ is preinitial for
  every $C$, it follows that $[\overline{0},B]$ is preterminal, and
  so it will suffice to show that there exists a map $A\to
  [\overline{0},B]$, or equivalently a map $\overline{0}\x A\to B$,
  but since $A,B\in\ce_P$ there are maps $\overline{0}\x A\to P\to B$.

  Pullback along $H\to1+1$ preserves the coproduct of $j_0$ and $j_1$ in $\ce/(1+1)$, since this pullback functor has a right adjoint. The two squares therefore exhibit $1_H$ as the coproduct of $A\to H$ and $B\to H$ in $\ce/H$. Applying the domain functor, which is a left adjoint, gives $H\cong A+B$ in $\ce$. Product with $\O$ preserves this coproduct, so
  \[
  \sigma H=\O\times H\cong(\O\times A)+(\O\times B)\cong P+P\cong P.
  \]
  The last isomorphism holds because preinitiality makes $P$, with both injections $1_P$, a coproduct of $P$ with itself. Thus $H$ belongs to $\ce_P$ and gives the coproduct there as well.

  As far as extensivity goes, it remains only to observe that coproducts are disjoint, or equivalently that the coproduct of the terminal object with itself is disjoint. But the coproduct of any $C\in\ce_P$ with itself is $C\x(1+1)$ and the intersection of the injections is $C\x\O\cong P$.

To see that the inclusion preserves coequalizers, consider a coequalizer in $\ce_P$ and an equalizing map to any $Z\in\ce$. Applying $\sigma$ gives a map $P\to\sigma Z$, so the equalizing map factors uniquely through the cartesian lift $Z_P\to Z$. The coequalizer property in $\ce_P$ now gives the required unique factorization in $\ce$.
  
Finally we should observe that $TA$ and $A$ have the same preinitial part. But there are maps $TA\to T^2A$ and $T^2A\to TA$ and so $TA$ and $T^2A$ lie in the same $\ce_P$.
The naturality square of $i$ at $iA$ is a pullback, so the pullback-closure property above gives $A\in\ce_P$.
\end{proof}

\begin{remark}\label{rmk:1neq1}
Although the inclusions $\ce_P\to\ce$ preserve binary products and binary coproducts they do not generally preserve the terminal object or initial object.  
\end{remark}

When $P$ is preinitial, write $T_P$ for the restriction of the monad $T$ to $\ce_P$. If $X$ is a $T$-category with $X_0\in\ce_P$ then because of the maps $d_0\colon X_1\to X_0$ and $s_0\colon X_0\to X_1$ all of the $T$-category structure of $X$ lives in $\ce_P$ and in fact $X$ can be seen as a $T_P$-category. Indeed $\Cat_{T_P}(\ce_P)$ sits inside $\Cat_T(\ce)$ as the full subcategory of those $T$-categories $X$ with $X_0\in\ce_P$.

\begin{proposition}\label{prop:fibre-reduction}
Let $\E$ be a locally cartesian closed category with $1+1$, $T$ be a cartesian monad on $\E$, and $X$ be a $T$-category, seen also as a $T_P$-category where $P=\sigma X_0$, and $T_P$ is the restriction of $T$ to $\ce_P$. If $X$ is powerful in $\Cat_T(\E)$, it is powerful in $\Cat_{T_P}(\E_P)$. If $X$ satisfies the GC condition in $\E_P$, it also satisfies the GC condition in $\E$.
\end{proposition}
\begin{proof}

Let $\mathcal P$ be the poset reflection of the preorder $\E/\O$ as in Proposition~\ref{prop:preinitial-part-fibration}, and write $[P]$ for the class of a preinitial object $P$. The functor $\tau\colon\Cat_T(\E)\to\mathcal P$, $Y\mapsto[\sigma Y_0]$, preserves finite limits because taking objects preserves finite limits, $\sigma$ is a right adjoint, and the projection $\E/\O\to\mathcal P$ is an equivalence. To see that $\tau$ is a fibration, lift $[P]\leq[\sigma Y_0]$ to $c\colon(Y_0)_P\to Y_0$ by \eqref{eq:preinitial-part-cartesian-lift}, and form the full $T$-category with morphism object
\begin{equation}\label{eq:full-fibre-category}
\begin{tikzcd}[column sep=normal,row sep=normal]
(Y_P)_1\arrow[d]\arrow[r]\arrow[rd,phantom,"\lrcorner",very near start] & T(Y_0)_P\times(Y_0)_P\arrow[d,"Tc\times c"] \\
Y_1\arrow[r,"{\langle d_1,d_0\rangle}"] & TY_0\times Y_0.
\end{tikzcd}
\end{equation}
Identities and composition lift uniquely, and their laws hold after projection to $Y$. Applying $\sigma$ gives $\sigma(Y_P)_1\cong P$. For any $Z\to Y$ with $\tau Z\leq[P]$, the cartesian object factorization and this pullback give a unique $T$-functor $Z\to Y_P$, proving the assertion about $\tau$.

The fibre of $\tau$ over $[P]$ is $\Cat_{T_P}(\ce_P)$. Proposition~\ref{prop:powerful-in-fibre} therefore gives the asserted powerfulness of $X$ in that fibre.

For the GC assertion, Definition~\ref{def:gc} identifies $\GC(X)$ in $\E_P$ with the assertion that~\eqref{eq:gc-without-terminal} is a coequalizer there. The inclusion preserves the pullbacks defining this cofork and commutes with $T_P$ and $T$, so it sends the cofork in $\E_P$ to the corresponding cofork in $\E$. It also preserves the coequalizer by Proposition~\ref{prop:preinitial-fibre-properties}. Applying Definition~\ref{def:gc} in $\E$ now gives $\GC(X)$.
\end{proof}

\begin{theorem}\label{thm:converse}
  Let $\ce$ be a locally cartesian closed category in which the coproduct $1+1$ exists and $T$ be a cartesian monad on $\ce$. Every powerful $T$-category satisfies the GC condition.
\end{theorem}

\begin{proof}
 This follows from Propositions~\ref{prop:converse-extensive} and~\ref{prop:fibre-reduction}.
\end{proof}

Theorem~\ref{thm:sufficient} gives $\GC(X)\implies\Pow(X)$, and Proposition~\ref{prop:gc-opc} identifies $\GC(X)$ with $\Opc(X)$. Theorem~\ref{thm:converse} gives $\Pow(X)\implies\GC(X)$ when $1+1$ exists. Together these prove Theorem~\ref{thm:main}.

\section{Powerful \texorpdfstring{$T$}{T}-functors}\label{sec:consequences}
We prove Theorem~\ref{thm:functors} by regarding a $T$-functor $f\colon X\to Y$ as a $T_Y$-category. Powerfulness of $f$ will correspond to powerfulness of this $T_Y$-category. We then identify its GC condition and apply Theorem~\ref{thm:main}.

\subsection{The cartesian monad associated with a target \texorpdfstring{$T$}{T}-category}\label{subsec:slicing}
Let $\E$ be a category with pullbacks, $T$ be a cartesian monad on $\E$, and $Y$ be a $T$-category. We recall the construction of a cartesian monad $T_Y$ on $\E/Y_0$ with the property that
\begin{equation}\label{eq:slicing-equivalence}
\Cat_{T_Y}(\E/Y_0)\simeq\Cat_T(\E)/Y,
\end{equation}
following~\cite[Section~6.2]{leinster}. Write $U=\operatorname{dom}\colon\E/Y_0\to\E$. The functor part of $T_Y$ sends an object $(A,a\colon A\to Y_0)$ of $\E/Y_0$ to the composite $d_0\pi_2\colon UT_Y(A,a)\to Y_0$ in the following diagram:
\begin{equation}\label{eq:slice-monad}
\begin{tikzcd}[column sep={1.0cm,between origins},row sep={1.0cm,between origins}]
& UT_Y(A,a) \arrow[dl,"\pi_1"'] \arrow[dr,"\pi_2"]
\arrow[dd,phantom,"\lrcorner"{description,rotate=-45},very near start] & & \\
TA \arrow[dr,"Ta"'] & & Y_1 \arrow[dl,"d_1"] \arrow[dr,"d_0"] & \\
& TY_0 & & Y_0 .
\end{tikzcd}
\end{equation}
This diagram has the form of the right-hand part of \eqref{eq:tspan-composition}.
The unit and multiplication of $T_Y$ are induced by the identities and composition of $Y$ and the unit and multiplication of $T$; see~\cite[Proposition~6.2.1]{leinster}.

\subsection{Transport of the Giraud--Conduch\'e condition}\label{subsec:gc-transport}
We first recall the following standard fact.

\begin{lemma}\label{lem:powerful-slice}
Let $\mathcal C$ be a category with pullbacks and $f\colon A\to B$ be a morphism. Then $f^*\colon \mathcal C/B\to\mathcal C/A$ has a right adjoint if and only if the object $(A,f)$ is powerful in $\mathcal C/B$.
\end{lemma}
\begin{proof}
The product functor $(A,f)\times(-)$ on $\mathcal C/B$ is naturally isomorphic to $\Sigma_f f^*$. Since $\Sigma_f\dashv f^*$, a right adjoint to $f^*$ gives one to this product functor.
Conversely, apply the pullback construction of~\cite[Proposition~1.34]{freyd} in $\mathcal C/B$, which requires only that $(A,f)$ be powerful and that $\mathcal C/B$ have pullbacks.
\end{proof}

Let $f\colon X\to Y$ be a $T$-functor in the setting of Subsection~\ref{subsec:slicing}. Write $\widetilde X$ for the $T_Y$-category corresponding to $f$ under the equivalence $\Cat_{T_Y}(\ce/Y_0)\simeq\Cat_T(\ce)/Y$ of \eqref{eq:slicing-equivalence}. Lemma~\ref{lem:powerful-slice} gives
\begin{equation}\label{eq:pow-slicing}
\Pow(f)\iff\Pow_{T_Y}(\widetilde X).
\end{equation}

Write $\widetilde Y$ for the terminal $T_Y$-category corresponding to $1_Y\colon Y\to Y$ under \eqref{eq:slicing-equivalence}. 
In degree $n\geq 0$, we identify $\widetilde X_n$ with $X_n$ over $Y_0$ via $f_0(d_0^X)^n$, where $(d_0^X)^n$ is the $n$-fold composite of zeroth face maps. Under these identifications, the face maps other than the last in each degree and all degeneracy maps have the same underlying maps as in $X$. The unique $T_Y$-functor $\widetilde X\to\widetilde Y$ has underlying map $f_n\colon X_n\to Y_n$ in degree $n$.
By Proposition~\ref{prop:gc-without-terminal} in the slice $\E/Y_0$, the GC condition for $\widetilde X$ is therefore expressed by the cofork with underlying diagram
\[
\begin{tikzcd}[cofork]
X_3\times_{f_3,Y_3,s_1^Y}Y_2
  \arrow[r,cofork upper,"d_1^X\pi_1"]
  \arrow[r,cofork lower,"d_2^X\pi_1"']
& X_2 \arrow[r,"{\langle d_1^X,f_2\rangle}"]
& X_1\times_{f_1,Y_1,d_1^Y}Y_2.
\end{tikzcd}
\]
Here the parallel arrows use the faces $d_1^X,d_2^X\colon X_3\to X_2$, and the cofork map uses composition $d_1^X\colon X_2\to X_1$. The structure maps to $Y_0$, from left to right, are $f_0d_0^Xd_1^Xd_1^X\pi_1$, $f_0d_0^Xd_1^X$, and $f_0d_0^X\pi_1$. This identifies the cofork in the slice with \eqref{eq:relative-fork-slice}, so the two coequalizer conditions agree:
\begin{equation}\label{eq:gc-slicing}
\GC(f)\iff\GC_{T_Y}(\widetilde X).
\end{equation}

Apply the construction \eqref{eq:alpha} to the $T_Y$-category $\widetilde X$ in $\E/Y_0$. Denote the resulting binary multicell in $\Prof(\E/Y_0)$ by $\alpha_f$, and write $\Opc(f)$ for its opcartesianness. Thus
\begin{equation}\label{eq:opc-slicing}
\Opc(f)\iff\Opc_{T_Y}(\widetilde X).
\end{equation}

\begin{proof}[Proof of Theorem~\ref{thm:functors}]
Since $\E$ is semi-locally cartesian closed, $\E/Y_0$ is locally cartesian closed. Apply Theorem~\ref{thm:main} to $T_Y$ and $\widetilde X$ in this slice, using \eqref{eq:pow-slicing}--\eqref{eq:opc-slicing}. The converse applies whenever the coproduct of $1_{Y_0}$ with itself exists in $\E/Y_0$. In particular, if $\E$ has a terminal object $1$ and its self-coproduct $1+1$, the pullback functor $({!}_{Y_0})^*\colon\E\to\E/Y_0$ preserves this coproduct, since it has a right adjoint. Hence $Y_0\times(1+1)\to Y_0$ is the required coproduct in the slice.
\end{proof}

\section{Examples and consequences}\label{sec:examples}
We apply the criteria to lifting conditions, algebras, and familiar instances of $T$-categories. Discrete Conduch\'e fibrations provide powerful morphisms; the examples then distinguish discrete $T$-categories from $T$-algebras and explain the role of the hypotheses.

\subsection{Discrete Conduch\'e fibrations}\label{subsec:discrete-conduche}
The following unique-lifting condition is Bowler's \emph{unwirability}~\cite[Proposition~3.1.6]{bowler}. Compare his exponential-lifting argument~\cite[Section~2.3]{bowler} and the virtual-double category specialization~\cite[Section~5]{fujii-lack-families}.

\begin{definition}\label{def:discrete-conduche}
Let $\E$ be a category with pullbacks, $T$ be a cartesian monad on $\E$, and $f\colon X\to Y$ be a $T$-functor. We call $f$ a \emph{discrete Conduch\'e fibration} if its composition square
\[
\begin{tikzcd}
X_2 \arrow[d,"d_1"'] \arrow[r,"f_2"] & Y_2 \arrow[d,"d_1"] \\
X_1 \arrow[r,"f_1"] & Y_1
\end{tikzcd}
\]
is a pullback in $\E$.
\end{definition}

\begin{proposition}\label{prop:discrete-conduche}
Let $\E$ be a category with pullbacks, $T$ be a cartesian monad on $\E$, and $f\colon X\to Y$ be a discrete Conduch\'e fibration of $T$-categories. Then $\GC(f)$ holds. If $\E$ is semi-locally cartesian closed, then $f$ is powerful.
\end{proposition}
\begin{proof}
The pullback condition makes $\langle d_1,f_2\rangle\colon X_2\to X_1\times_{f_1,Y_1,d_1}Y_2$ invertible. The parallel maps in \eqref{eq:relative-fork} are equal because $\langle d_1,f_2\rangle$ is monic, and the cofork is a coequalizer in $\E/Y_0$. Thus $\GC(f)$ holds, and Theorem~\ref{thm:functors} gives powerfulness under semi-local cartesian closedness.
\end{proof}

Two further lifting conditions supply examples~\cite[Propositions~3.1.7--3.1.8]{bowler}. Our opfibration convention agrees with~\cite[Remark~5.2]{fujii-lack-families}.
\begin{definition}\label{def:discrete-fibrations}
Let $\E$ be a category with pullbacks, $T$ be a cartesian monad on $\E$, and $f\colon X\to Y$ be a $T$-functor. We call $f$ a \emph{discrete opfibration} if the left square below is a pullback in $\E$, and a \emph{discrete fibration} if the right square is a pullback in $\E$:
\[
\begin{tikzcd}[column sep=normal]
X_1 \arrow[d,"d_1" '] \arrow[r,"f_1"] & Y_1 \arrow[d,"d_1"] &
X_1 \arrow[d,"d_0" '] \arrow[r,"f_1"] & Y_1 \arrow[d,"d_0"] \\
TX_0 \arrow[r,"Tf_0"]  & TY_0 &
 X_0 \arrow[r,"f_0"] & Y_0.
\end{tikzcd}
\]
For the identity monad, these are the usual discrete opfibrations and discrete fibrations of internal categories.
\end{definition}

\begin{proposition}\label{prop:discrete-fibrations}
Let $\E$ be a category with pullbacks, $T$ be a cartesian monad on $\E$, and $f\colon X\to Y$ be a $T$-functor. If $f$ is a discrete opfibration or a discrete fibration, then $f$ is a discrete Conduch\'e fibration. Consequently, if $\E$ is semi-locally cartesian closed, then every discrete opfibration and every discrete fibration of $T$-categories is powerful.
\end{proposition}
\begin{proof}
  We prove the discrete opfibration case; the discrete fibration case is similar but easier. Suppose that $f$ is a discrete opfibration. In the two diagrams on the left
  \[
    \begin{tikzcd}
      X_2 \rar["f_2"] \dar["d_1"] & Y_2 \dar["d_1"] \\
      X_1 \rar["f_1"] \dar["d_1"] & Y_1 \dar["d_1"] \\
      TX_0 \rar["Tf_0"] & TY_0 \\
      \phantom{TX_0}
    \end{tikzcd} \quad
    \begin{tikzcd}
      X_2 \rar["f_2"] \dar["d_2"] & Y_2 \dar["d_2"] \\
      TX_1 \rar["Tf_1"] \dar["Td_1"] & TY_1 \dar["Td_1"] \\
      T^2X_0 \rar["T^2f_0"] \dar["mX_0"] & T^2Y_0 \dar["mY_0"] \\
      TX_0 \rar["Tf_0"] & TY_0
    \end{tikzcd} \quad
    \begin{tikzcd}
      X_2 \rar["f_2"] \dar["d_2"] & Y_2 \dar["d_2"] \rar["d_0"] & Y_1 \dar["d_1"] \\
      TX_1 \rar["Tf_1"] & TY_1 \rar["Td_0"] & TY_0 \\
      X_2 \rar["d_0"] \dar["d_2"] & X_1 \rar["f_1"] \dar["d_1"] & Y_1 \dar["d_1"] \\
      TX_1 \rar["Td_0"] & TX_0 \rar["Tf_0"] & TY_0
    \end{tikzcd}
  \]
  the lower squares are pullbacks and the composite rectangles agree, thus one upper square is a pullback if and only if the other one is so. Thus it will suffice to show that the upper square in the middle diagram is a pullback.

  Similarly in the two diagrams on the right, the right squares are pullbacks and the composite rectangles agree. Since the left square in the lower diagram is a pullback, so is the left square in the upper diagram. Thus $f$ is indeed a discrete Conduch\'e fibration.

Proposition~\ref{prop:discrete-conduche} gives the final assertion.
\end{proof}

For virtual double categories, the stronger assertion that pullback along a discrete opfibration has a right $2$-adjoint is proved in~\cite[Proposition~5.5]{fujii-lack-families}. The results above concern right adjoints between ordinary categories.

\subsection{Powerful domains and \texorpdfstring{$T$}{T}-algebras}\label{subsec:powerful-algebras}

The following result is well-known.
\begin{lemma}\label{lem:powerful-domains}
Let $\mathcal C$ be a category with pullbacks. Powerful morphisms in $\mathcal C$ are closed under composition. If $\mathcal C$ also has a terminal object, $f\colon A\to B$ is a powerful morphism, and $B$ is a powerful object, then $A$ is a powerful object.
\end{lemma}
\begin{proof}
If $f^*\dashv\Pi_f$ and $g^*\dashv\Pi_g$, then $(gf)^*\cong f^*g^*\dashv\Pi_g\Pi_f$. For the second assertion, Lemma~\ref{lem:powerful-slice} identifies powerfulness of an object $B$ with that of its terminal map. Apply the first assertion to ${!}_A={!}_Bf$.
\end{proof}

Lemma~\ref{lem:powerful-domains} now gives object-level consequences.
\begin{proposition}\label{prop:powerful-domains}
Let $\E$ be a category with finite limits, $T$ be a cartesian monad on $\E$, and $f\colon X\to Y$ be a powerful $T$-functor. If $Y$ is a powerful $T$-category, then $X$ is powerful. In particular, if $\E$ is locally cartesian closed and $Y$ is powerful, then the domain of every discrete Conduch\'e fibration, discrete opfibration, or discrete fibration into $Y$ is powerful.
\end{proposition}
\begin{proof}
Apply Lemma~\ref{lem:powerful-domains} in $\Cat_T(\E)$, which has finite limits. The final assertion follows from Propositions~\ref{prop:discrete-conduche} and~\ref{prop:discrete-fibrations}.
\end{proof}

The algebra construction preceding Lemma~\ref{lem:terminal-category} gives the following instance.

\begin{proposition}\label{prop:powerful-algebras}
Let $\E$ be a locally cartesian closed category, $T$ be a cartesian monad on $\E$, and $a\colon TA\to A$ be a $T$-algebra. The associated $T$-category $X_a$ has object of objects $A$, object of morphisms $TA$, source $1_{TA}$, target $a$, identity $iA$, and composition $mA$. Then $X_a$ is a powerful object of $\Cat_T(\E)$.
\end{proposition}
\begin{proof}
The unique $T$-functor $X_a\to\mathbf1_T$ has components ${!}_A,T{!}_A$. Both source maps are identities, so its source square is a pullback. It is therefore a discrete opfibration and is powerful by Proposition~\ref{prop:discrete-fibrations}. The terminal $T$-category is powerful, since product with it is the identity up to isomorphism. Proposition~\ref{prop:powerful-domains} gives the result.
\end{proof}

\subsection{Discrete \texorpdfstring{$T$}{T}-categories need not be powerful}\label{subsec:discrete-boundary}
Let $\E$ be a category with pullbacks, $T$ be a cartesian monad on $\E$, and $A$ be an object of $\E$. We compute the cofork \eqref{eq:gc-without-terminal} for the discrete $T$-category $DA$.

For $DA$, both $(DA)_2$ and $(DA)_3$ are just $A$, and the maps $d_1,d_2\colon (DA)_3\to(DA)_2$ are both $1_A$. The cofork \eqref{eq:gc-without-terminal} therefore has equal parallel maps and the GC condition says that the square
\[
  \begin{tikzcd}
    A \rar["iTA.iA"] \dar[equals] & T^2A \dar["mA"] \\
    A \rar["iA"] & TA
  \end{tikzcd}
\]
is a pullback. Under the hypotheses of the full equivalence in Theorem~\ref{thm:main}, this also characterizes powerfulness of $DA$.

\begin{example}\label{ex:discrete-not-powerful}
  Consider the case where $\E=\mathbf{Set}$ and $T$ is the monoid monad, and let $A$ be a singleton. Then we may identify $T1$ with $\bbn$ and $T^21$ with finite possibly empty lists of natural numbers. The pullback $1\x_{i1,T1,m1}T^21$ consists of all lists of natural numbers whose sum is $1$. Since there is more than one such list, the square above is not a pullback, and so 
$\GC(DA)$ fails. Since $\mathbf{Set}$ is locally cartesian closed and has $1+1$, Theorem~\ref{thm:main} implies that the discrete one-object multicategory is not powerful.
\end{example}

\subsection{Examples and the role of the hypotheses}
For $T=1_{\mathbf{Set}}$ and a functor $f\colon X\to Y$ between small categories, the fibre of \eqref{eq:relative-fork} over an arrow $u$ of $X$ and a factorization of $f(u)$ in $Y$ has the liftings of that factorization as objects and their intervening morphisms as the parallel-pair relation. The cofork \eqref{eq:relative-fork} is a coequalizer precisely when every such lifting category is nonempty and connected. Thus Theorem~\ref{thm:functors} recovers the classical Giraud--Conduch\'e characterization~\cite[Theorem~4.4]{giraud}.

For the identity monad on a locally cartesian closed $\E$, the object cofork is $X_3\rightrightarrows X_2\xrightarrow{d_1}X_1$, a split coequalizer by the simplicial identities. Hence our theorem implies that $\Cat(\E)$ is cartesian closed. (The classical result requires only finite limits and cartesian closedness of $\E$~\cite[Corollary to Proposition~30, p.~212]{bastiani-ehresmann}.)

For the monoid monad on sets, $T$-categories are ordinary nonsymmetric multicategories. The following comparison identifies $\Opc$ directly with the condition in Pisani's characterization~\cite[Proposition~2.8]{pisani}, using the formulation at all arities in~\cite[Section~3.4 and Proposition~3.12]{carlson-thompson}. In particular, promonoidality requires conditions involving multimorphisms of arbitrarily high arity; the binary and nullary tests quoted in Pisani's reference are insufficient, as explained in~\cite[p.~28, footnote~5]{carlson-thompson}.

Write $X(x_1,\ldots,x_m;z)$ for the set of multimorphisms with source list $(x_1,\ldots,x_m)$ and target $z$, including $X(;z)$ for nullary multimorphisms.

\begin{proposition}\label{prop:promonoidal}
Let $T$ be the monoid monad on $\mathbf{Set}$, $X$ be a small nonsymmetric multicategory, and $A=X^u$ be its category of unary multimorphisms. Then $\Opc(X)$ holds if and only if $X$ is promonoidal: for all integers $m\geq0$, $n\geq1$, and $1\leq i\leq n$, and all objects $x_1,\ldots,x_m,y_1,\ldots,y_{i-1},y_{i+1},\ldots,y_n,z$ of $X$, partial substitution induces a bijection
\begin{equation}\label{eq:partial-promonoidal}
\begin{aligned}
&\int^{a\in A} X(x_1,\ldots,x_m;a)\times
 X(y_1,\ldots,y_{i-1},a,y_{i+1},\ldots,y_n;z)
\\[-1mm]
&\to
 X(y_1,\ldots,y_{i-1},x_1,\ldots,x_m,y_{i+1},\ldots,y_n;z).
\end{aligned}
\end{equation}
\end{proposition}
\begin{proof}
  The categories $TA$ and $T^2A$ have finite lists and finite lists of finite lists as objects, respectively. Write $\otimes_B$ for composition of ordinary profunctors over a small category $B$, computed by a coend. By the universal property defining $\otimes$, the canonical comparison $TM_X\otimes_{TA}M_X\to Q_X$ is an isomorphism exactly when $\alpha_X$ is weakly opcartesian. By Lemma~\ref{lem:selected-opcartesian}, this binary multicell is weakly opcartesian if and only if it is opcartesian:
  invertibility of the comparison is equivalent to $\Opc(X)$. At a list of lists $(\mathbf x_1,\ldots,\mathbf x_n)$ and an object $z$, this comparison is
\begin{equation}\label{eq:simultaneous-promonoidal}
\int^{(a_1,\ldots,a_n)\in A^n}
 \left(\prod_{j=1}^n X(\mathbf x_j;a_j)\right)\times X(a_1,\ldots,a_n;z)
\to X(\mathbf x_1,\ldots,\mathbf x_n;z),
\end{equation}
where the target uses the concatenation of the lists, and $n\geq0$ and the lists $\mathbf x_j$ are arbitrary, including empty lists. Taking every list except $\mathbf x_i$ to be a singleton reduces \eqref{eq:simultaneous-promonoidal} to \eqref{eq:partial-promonoidal} by the Yoneda lemma. Conversely, for $n>0$, apply \eqref{eq:partial-promonoidal} successively at positions $j=n,n-1,\ldots,1$ of the outer multimorphism and use Fubini's theorem for coends. When $\mathbf x_j$ is substituted for $a_j$, each $a_k$ with $k<j$ is still in position $k$, even when a list already substituted is empty. Finite products of sets preserve colimits in each variable, so the other factors pass through each coend. Associativity identifies the resulting composite of bijections with \eqref{eq:simultaneous-promonoidal}. For $n=0$, the comparison is the identity on $X(;z)$. This proves both implications, including the nullary cases.
\end{proof}

Since $\Set$ is locally cartesian closed and has $1+1$, and the monoid monad on $\Set$ is cartesian, Theorem~\ref{thm:main} recovers Pisani's characterization.
Similarly the category $\Gph$ of directed graphs is locally cartesian closed and has $1+1$, and the category monad is cartesian, thus Theorem~\ref{thm:main}
recovers the characterization of powerful virtual double categories by decomposable multicells~\cite[Theorem~4.14]{carlson-thompson}. In that case the GC relation transfers unary multicells between adjacent decomposition layers. 

The related formulation by \emph{malleability} appears in Arkor~\cite[Section~8.1]{arkor-exponentiable-vdc}; Carlson and Thompson prove its equivalence with powerfulness~\cite[Proposition~5.10 and Theorem~5.11]{carlson-thompson}.

\begin{remark}
We do not know whether powerfulness implies the GC condition without the hypothesis of Theorem~\ref{thm:converse} that the terminal object has a coproduct with itself. In particular, we know of no example of a locally cartesian closed category $\E$ without $1+1$, a cartesian monad $T$ on $\E$, and a powerful $T$-category $X$ for which the GC condition fails.
\end{remark}

\appendix
\section{Calculations for the product-horn extensions}\label{app:horn}

This appendix gives the calculations used in the proof of Proposition~\ref{prop:gc-horn}, which shows that the GC condition implies the product-horn conditions in degrees two and three.

Throughout this appendix, let $\E$ be a locally cartesian closed category with finite coproducts, $T$ be a cartesian monad on $\E$, and $X$ be a $T$-category. We use the notation $D_\phi$ of Subsection~\ref{subsec:horns}.

\begin{proposition}\label{prop:the-coequalizer}
  Let $C$ be a length-two Kleisli chain. If $X$ satisfies the GC condition, then the diagram
  \[
    \begin{tikzcd}[cofork]
      D_{0112} \rar[cofork upper,"d_1"] \rar[cofork lower,"d_2"'] &
      D_{012} \rar["d_1"] & D_{02} 
    \end{tikzcd}
  \]
  is a coequalizer.
\end{proposition}

\begin{proof}
We shall pull back the GC coequalizer using $\mathrm{ar}_{012}^C\colon C_2\to T^21$. By \eqref{eq:chain-word-arity}, composing the two arrows of $C$ gives $\mathrm{ar}_{02}^C=(m1)\mathrm{ar}_{012}^C$, and inserting the Kleisli identity at $C_1$ gives $\mathrm{ar}_{0112}^C=(TiT1)\mathrm{ar}_{012}^C$.

  In the diagram
  \[
    \begin{tikzcd}
      D_{012} \dar \rar["d_1"] & D_{02} \dar \rar & C_2 \dar["\mathrm{ar}_{012}^C"] \\
      X_2 \rar["{\langle d_1,\mathrm{ar}_2^X\rangle}"] & X_1\x_{T1}T^21 \rar \dar & T^21 \dar["m1"] \\
       & X_1 \rar["\mathrm{ar}_1^X"] & T1
    \end{tikzcd}
  \]
  the lower right square and the right vertical composite rectangle
  are pullbacks by definition, thus the upper right square is one
  too. Similarly the upper horizontal composite is a pullback by
  definition and so the left square is a pullback.

  Once again, the lower square and the composite rectangle in
  \[
    \begin{tikzcd}
      D_{0112} \dar \rar & C_2 \dar["\mathrm{ar}_{012}^C"] \\
      X_3\x_{T^31}T^21 \dar \rar & T^21 \dar["TiT1"] \\
      X_3 \rar["\mathrm{ar}_3^X"] & T^31
    \end{tikzcd}
  \]
  are pullbacks, hence so is the upper square. This upper square is the outer rectangle for either choice of parallel arrows in the following diagram.
  \[
    \begin{tikzcd}[cofork]
       D_{0112} \rar[cofork lower,"d_2"'] \rar[cofork upper,"d_1"] \dar & D_{012} \dar \rar["d_1"] & D_{02} \dar \rar & C_2 \dar["\mathrm{ar}_{012}^C"] \\
       X_3\x_{T^31}T^21 \rar[cofork lower,"d_2\pi_1"'] \rar[cofork upper,"d_1\pi_1"] & X_2 \rar["{\langle d_1,\mathrm{ar}_2^X\rangle}"] & X_1\x_{T1}T^21 \rar["\pi_2"] & T^21
    \end{tikzcd}
  \]
  Since the two squares on the right are pullbacks, so is the square on the left for each parallel arrow. Thus the top row through $D_{02}$ is obtained by pulling back the GC coequalizer along $D_{02}\to X_1\x_{T1}T^21$, and so is itself a coequalizer. 
\end{proof}

The words $0122$ and $022$ in the next proposition both end in a repeated vertex. We use the following factorization of the last face for such words.

\begin{lemma}\label{lemma:nn-case}
  Let $C$ be a length-$n$ Kleisli chain with $n\in\{2,3\}$. For a word $\phi\colon[m]\to[n]$ with $1\leq m\leq3$ and $\phi(m-1)=\phi(m)$, write $\theta=\phi\delta_m\colon[m-1]\to[n]$ for the word obtained by deleting its last vertex. For the summands $D_\phi$ and $D_\theta$ of $\N_3X\times\Delta_C[n]$, the last face map $d_m\colon D_\phi\to TD_\theta$ factors through the unit $iD_\theta\colon D_\theta\to TD_\theta$ via a unique morphism $d'_m\colon D_\phi\to D_\theta$.
\end{lemma}

\begin{proof}
  Put $k=\phi(m-1)=\phi(m)$, and write $p_\phi\colon D_\phi\to C_k$ and $p_\theta\colon D_\theta\to C_k$ for the projections. Since the Kleisli arrow $c_{k,k}$ is $iC_k$, the definition of the last face in Subsection~\ref{subsec:horns} gives $(Tp_\theta)d_m=(iC_k)p_\phi$. The naturality square of $i$ at $p_\theta$ is a pullback, so it gives a morphism $d'_m\colon D_\phi\to D_\theta$ with $(iD_\theta)d'_m=d_m$ and $p_\theta d'_m=p_\phi$. The first equality alone determines $d'_m$ since $iD_\theta$ is monic.
\end{proof}

\begin{proposition}\label{prop:D0012-D0122}
  Let $C$ be a length-two Kleisli chain. The squares
  \[
    \begin{tikzcd}
      D_{0012} \dar["d_0"'] \rar["d_2"] & D_{002} \dar["d_0"] \\
      D_{012} \rar["d_1"] & D_{02} \\
      \phantom{D}
    \end{tikzcd}\quad
    \begin{tikzcd}
      D_{0122} \dar["d'_3"'] \rar["d_1"] & D_{022} \dar["d'_2"] \\
      D_{012} \rar["d_1"] \dar["iD_{012}"'] & D_{02} \dar["iD_{02}"] \\
      TD_{012} \rar["Td_1"] & TD_{02}
    \end{tikzcd}\quad
  \]
  are pullbacks, where $d'_2$ and $d'_3$ are the factorizations of the last faces from Lemma~\ref{lemma:nn-case}.
\end{proposition}

\begin{proof}
First we show that the square on the left in the proposition is a pullback. To give a cone is to give maps $a,b\colon E\to X_2$ and $c\colon E\to C_2$ making the following diagrams commute.
\[  \begin{tikzcd}
    E \rar["a"] \dar["c"'] & X_2 \dar["\mathrm{ar}_2^X"] \\ C_2 \rar["\mathrm{ar}_{012}^C"] & T^21
  \end{tikzcd}\quad
  \begin{tikzcd}
    E \rar["b"] \dar["c"'] & X_2 \dar["\mathrm{ar}_2^X"] \\ C_2 \rar["\mathrm{ar}_{002}^C"] & T^21
  \end{tikzcd}\quad
  \begin{tikzcd}
    E \rar["a"] \dar["b"'] & X_2 \dar["d_1"] \\ X_2 \rar["d_0"] & X_1
  \end{tikzcd}
\]
By Proposition~\ref{prop:otherSegal} there is a unique $e\colon E\to X_3$ with $d_0e=a$ and $d_2e=b$.
To check that $e$ has the arity of $0012$, use the first two squares. They give the commutativity of the exterior rectangles in
\[
  \begin{tikzcd}
    E \rar["e"] \dar["c"'] & X_3 \rar["d_2"] \dar["\mathrm{ar}_3^X"] & X_2 \dar["\mathrm{ar}_2^X"] \\
    C_2 \rar["\mathrm{ar}_{0012}^C"] \ar[rr,bend right=20,"\mathrm{ar}_{002}^C" '] & T^31 \rar["mT1"] & T^21
   \end{tikzcd} \quad
  \begin{tikzcd}
    E \rar["e"] \dar["c"'] & X_3 \rar["d_0"] \dar["\mathrm{ar}_3^X"] & X_2 \dar["\mathrm{ar}_2^X"] \\
    C_2 \rar["\mathrm{ar}_{0012}^C"] \ar[rr,bend right=20,"\mathrm{ar}_{012}^C" '] & T^31 \rar["T^2{!}_{T1}"] & T^21
   \end{tikzcd}
 \]
 in which the common left square is not yet known to commute. Since $m$ is cartesian, commutativity of the two exterior rectangles implies commutativity of that square and so that the first square in the proposition is a pullback.

 In the second diagram the lower square is a pullback by cartesianness of $i$, so it suffices to check the composite rectangle. To give a cone is to give maps $a,b,c$ making the diagrams
\[
  \begin{tikzcd}
    E \ar[rr,"a"] \dar["c" '] && TX_2 \dar["T\mathrm{ar}_2"] \\
    C_2 \rar["iC_2"] & TC_2 \rar["T\mathrm{ar}_{012}"] & T^31
  \end{tikzcd}\quad
  \begin{tikzcd}
    E \rar["b"] \dar["c" '] & X_2 \dar["\mathrm{ar}_2"] \\
    C_2 \rar["\mathrm{ar}_{022}"] & T^21
  \end{tikzcd} \quad
  \begin{tikzcd}
    E \rar["b"] \dar["a" '] & X_2 \dar["d_2"] \\
    TX_2 \rar["Td_1"] & TX_{1}
  \end{tikzcd}
\]
commute. By Proposition~\ref{prop:otherSegal} again there is a unique $e\colon E\to X_3$ satisfying $d_1e=b$ and $d_3e=a$. Then $\mathrm{ar}_3e=T\mathrm{ar}_2.d_3e=T\mathrm{ar}_2.a=T\mathrm{ar}_{012}.iC_2.c=\mathrm{ar}_{0122}c$, giving the required universal property.
\end{proof}

\begin{proposition}\label{prop:D0123D013}
  Let $C$ be a length-three Kleisli chain. If $X$ satisfies the GC condition, then $d_2\colon D_{0123}\to D_{013}$ is an epimorphism.
\end{proposition}

\begin{proof}
  This is given by
  the upper left horizontal arrow in the diagram of pullbacks
\[
  \begin{tikzcd}
    D_{0123} \dar \rar["d_2"] & D_{013} \dar \rar & C_3 \dar["\mathrm{ar}_{0123}^C"] \\
    X_3 \rar["{\langle d_2,\mathrm{ar}_3^X\rangle}"] & X_2\x_{T^21}T^31 \dar \rar & T^31 \dar["mT1"] \\
     & X_2 \rar["\mathrm{ar}_2^X"] & T^21,
  \end{tikzcd}
\]
and so it will suffice to show that $\langle d_2,\mathrm{ar}_3^X\rangle$ is an
epimorphism, which we do by showing that it is a pullback of the (regular) epimorphism $\langle d_1,\mathrm{ar}^X_2\rangle\colon X_2\to X_1\x_{\mathrm{ar}_1^X,T1,m1}T^21$ appearing in the GC coequalizer.

The required pullback is the upper left square of the diagram on the left in 
\[
\begin{tikzcd}[column sep=normal,row sep=normal]
X_3 \arrow[r,"{\langle d_2,\mathrm{ar}_3^X\rangle}"] \arrow[d,"d_0"'] &
X_2\times_{\mathrm{ar}_2^X,T^21,mT1}T^31
    \arrow[d,"{\langle d_0\pi_1,(T^2{!}).\pi_2\rangle}"] \rar["\pi_1"] & X_2 \dar["d_0"] \\
X_2 \arrow[r,"{\langle d_1,\mathrm{ar}_2^X\rangle}"] &
X_1\times_{\mathrm{ar}_1^X,T1,m1}T^21 \rar["\pi_1"] \dar["\pi_2"] & X_1 \dar["\mathrm{ar}_1"] \\
& T^21 \rar["m1"] & T1
\end{tikzcd}\quad
\begin{tikzcd}[column sep=normal, row sep=normal]
  X_2\times_{\mathrm{ar}_2^X,T^21,mT1}T^31 \rar["\pi_1"] \dar["\pi_2"] & X_2 \dar["\mathrm{ar}_2"] \\
  T^31 \rar["mT1"] \dar["T^2!"] & T^21 \dar["T!"] \\
  T^21 \rar["m1"] & T1
\end{tikzcd}  
\]
in which the upper composite is a pullback by Proposition~\ref{prop:otherSegal} and the lower right square a pullback by definition. Since the squares in the diagram on the right are pullbacks by definition and by the fact that $m$ is cartesian, the result follows.
\end{proof}


\begin{thebibliography}{99}
\setlength{\itemsep}{3pt plus 1pt minus 1pt}

\bibitem{arkor-exponentiable-vdc}
Nathanael Arkor.
\newblock Exponentiable Virtual Double Categories and Presheaves for Double Categories.
\newblock \emph{Applied Categorical Structures} \textbf{34} (2026), Article 40.
\newblock \url{https://doi.org/10.1007/s10485-026-09869-9}.

\bibitem{bastiani-ehresmann}
Andr\'ee Bastiani and Charles Ehresmann.
\newblock Categories of sketched structures.
\newblock \emph{Cahiers de topologie et g\'eom\'etrie diff\'erentielle} \textbf{13}(2) (1972), 104--214.
\newblock \url{https://www.numdam.org/item/CTGDC_1972__13_2_104_0/}.

\bibitem{benabou}
Jean B\'enabou.
\newblock Introduction to bicategories.
\newblock In \emph{Reports of the Midwest Category Seminar}, Lecture Notes in Mathematics, vol.~47, pp.~1--77.
\newblock Springer, Berlin, Heidelberg, 1967.
\newblock \url{https://doi.org/10.1007/BFb0074299}.

\bibitem{bourn}
Dominique Bourn.
\newblock Kleisli categories, $T$-categories and internal categories.
\newblock \emph{Theory and Applications of Categories} \textbf{41}(34) (2024), 1108--1159.
\newblock \url{https://tac.mta.ca/tac/volumes/41/34/41-34abs.html}.

\bibitem{bowler}
Nathan James Bowler.
\newblock \emph{A unified approach to the construction of categories of games}.
\newblock PhD thesis, University of Cambridge, 2011.
\newblock \url{https://www.repository.cam.ac.uk/handle/1810/252240}.

\bibitem{burroni}
Albert Burroni.
\newblock $T$-cat\'egories (cat\'egories dans un triple).
\newblock \emph{Cahiers de topologie et g\'eom\'etrie diff\'erentielle} \textbf{12}(3) (1971), 215--321.
\newblock \url{https://www.numdam.org/item/CTGDC_1971__12_3_215_0/}.

\bibitem{ext}
Aurelio Carboni, Stephen Lack, and R.~F.~C. Walters.
\newblock Introduction to extensive and distributive categories.
\newblock {\em J. Pure Appl. Algebra}, 84(2):145--158, 1993.

\bibitem{carlson-thompson}
Kevin D. Carlson and Ea E Thompson.
\newblock Exponentiable Virtual Double Categories and Representability of Exponentials.
\newblock Preprint, arXiv:2605.20586v1, 2026.
\newblock \url{https://arxiv.org/abs/2605.20586v1}.

\bibitem{conduche}
Fran\c{c}ois Conduch\'e.
\newblock Au sujet de l'existence d'adjoints \`a droite aux foncteurs ``image r\'eciproque'' dans la cat\'egorie des cat\'egories.
\newblock \emph{C. R. Acad. Sci. Paris S\'er. A--B} \textbf{275} (1972), A891--A894.

\bibitem{cruttwell-shulman}
G. S. H. Cruttwell and Michael A. Shulman.
\newblock A unified framework for generalized multicategories.
\newblock \emph{Theory and Applications of Categories} \textbf{24}(21) (2010), 580--655; revised 12 September 2016.
\newblock \url{https://tac.mta.ca/tac/volumes/24/21/24-21abs.html}.

\bibitem{EilenbergMoore-Triples}
Samuel Eilenberg and John~C. Moore.
\newblock Adjoint functors and triples.
\newblock {\em Illinois J. Math.}, 9:381--398, 1965.

\bibitem{freyd}
Peter Freyd.
\newblock Aspects of topoi.
\newblock \emph{Bulletin of the Australian Mathematical Society} \textbf{7} (1972), 1--76.

\bibitem{fujii-lack-nerves}
Soichiro Fujii and Stephen Lack.
\newblock Nerves of generalized multicategories.
\newblock \emph{Advances in Mathematics} \textbf{491} (2026), Article 110862.
\newblock \url{https://doi.org/10.1016/j.aim.2026.110862}.

\bibitem{fujii-lack-families}
Soichiro Fujii and Stephen Lack.
\newblock The familial nature of enrichment over virtual double categories.
\newblock Preprint, arXiv:2507.05529v1, 2025.
\newblock \url{https://arxiv.org/abs/2507.05529v1}.

\bibitem{giraud}
Jean Giraud.
\newblock M\'ethode de la descente.
\newblock \emph{Bulletin de la Soci\'et\'e math\'ematique de France. M\'emoire} \textbf{2} (1964).
\newblock \url{https://doi.org/10.24033/msmf.2}.

\bibitem{elephant1}
Peter~T. Johnstone.
\newblock {\em Sketches of an elephant: a topos theory compendium. {V}ol. 1},
  volume~43 of {\em Oxford Logic Guides}.
\newblock The Clarendon Press Oxford University Press, New York, 2002.

\bibitem{koudenburg-formal-category-theory}
Seerp Roald Koudenburg.
\newblock Formal category theory in augmented virtual double categories.
\newblock \emph{Theory and Applications of Categories} \textbf{41}(10) (2024), 288--413.
\newblock \url{https://tac.mta.ca/tac/volumes/41/10/41-10abs.html}.

\bibitem{leinster}
Tom Leinster.
\newblock \emph{Higher Operads, Higher Categories}.
\newblock London Mathematical Society Lecture Note Series, vol.~298.
\newblock Cambridge University Press, 2004.
\newblock \url{https://doi.org/10.1017/CBO9780511525896}.

\bibitem{niefield-cartesian-closed-double}
Susan Niefield.
\newblock Cartesian Closed Double Categories.
\newblock \emph{Theory and Applications of Categories} \textbf{40}(3) (2024), 63--79.
\newblock \url{https://tac.mta.ca/tac/volumes/40/3/40-03abs.html}.

\bibitem{pisani}
Claudio Pisani.
\newblock Sequential multicategories.
\newblock \emph{Theory and Applications of Categories} \textbf{29}(19) (2014), 496--541.
\newblock \url{https://tac.mta.ca/tac/volumes/29/19/29-19abs.html}.

\bibitem{schultz-algebraic-databases}
Patrick Schultz, David I. Spivak, Christina Vasilakopoulou, and Ryan Wisnesky.
\newblock Algebraic databases.
\newblock \emph{Theory and Applications of Categories} \textbf{32}(16) (2017), 547--619.
\newblock \url{https://tac.mta.ca/tac/volumes/32/16/32-16abs.html}.

\bibitem{tholen-yeganeh}
Walter Tholen and Leila Yeganeh.
\newblock The comprehensive factorization of Burroni's $T$-functors.
\newblock \emph{Theory and Applications of Categories} \textbf{36}(8) (2021), 206--249.
\newblock \url{https://tac.mta.ca/tac/volumes/36/8/36-08abs.html}.

\end{thebibliography}
\end{document}